\documentclass[11pt]{article}
\usepackage[a4paper,left=26mm,right=26mm,top=25mm,bottom=25mm,headheight=14pt]{geometry}
\usepackage[T1]{fontenc}
\usepackage{lmodern,microtype,amsmath,amssymb,amsthm,mathtools,booktabs,array}
\usepackage{enumitem,xcolor,needspace,caption,placeins,etoolbox}
\usepackage{tikz}
\usetikzlibrary{arrows.meta,positioning,calc}
\definecolor{linkblue}{rgb}{0.08,0.18,0.48}
\definecolor{softgray}{gray}{0.945}
\definecolor{rulegray}{gray}{0.35}
\usepackage[colorlinks=true,linkcolor=linkblue,citecolor=linkblue,urlcolor=linkblue]{hyperref}
\usepackage{fancyhdr}
\renewcommand{\sectionmark}[1]{\markboth{\thesection\quad #1}{}}
\fancypagestyle{plain}{\fancyhf{}\fancyfoot[C]{\small\thepage}}

\theoremstyle{plain}
\newtheorem{theorem}{Theorem}[section]
\newtheorem{lemma}[theorem]{Lemma}
\newtheorem{proposition}[theorem]{Proposition}
\newtheorem{corollary}[theorem]{Corollary}
\newtheorem{maintheorem}{Theorem}

\newtheorem{classical}{Theorem}

\theoremstyle{definition}
\newtheorem{definition}[theorem]{Definition}
\newtheorem{examplex}[theorem]{Example}
\newenvironment{example}{\pushQED{\qed}\examplex}{\popQED\endexamplex}
\newtheorem{problem}{Problem}
\theoremstyle{remark}
\newtheorem{remark}[theorem]{Remark}

\setlist[enumerate,1]{label=\textup{(\arabic*)},leftmargin=2.4em,itemsep=2pt,topsep=4pt,beginpenalty=10000,midpenalty=0}
\setlist[itemize]{leftmargin=1.7em,itemsep=2pt,topsep=4pt}

\newcommand{\R}{\mathbb R}\newcommand{\T}{\mathbb T}\newcommand{\N}{\mathbb N}
\newcommand{\calL}{\mathcal L}\newcommand{\Ran}{\operatorname{Ran}}\newcommand{\Dom}{D}
\newcommand{\sgn}{\operatorname{sgn}}\newcommand{\E}{\mathbb E}
\newcommand{\norm}[1]{\left\|#1\right\|}
\newcommand{\pstep}[1]{\par\smallskip\noindent\textit{#1.}\enspace}
\newcommand{\yes}{\checkmark}
\newcommand{\no}{$\times$}

\newcommand{\keepstatement}{\needspace{5\baselineskip}\interlinepenalty=10000 }
\AtBeginEnvironment{theorem}{\keepstatement}\AtBeginEnvironment{lemma}{\keepstatement}
\AtBeginEnvironment{proposition}{\keepstatement}\AtBeginEnvironment{corollary}{\keepstatement}
\AtBeginEnvironment{maintheorem}{\keepstatement}\AtBeginEnvironment{classical}{\keepstatement}
\AtBeginEnvironment{definition}{\keepstatement}\AtBeginEnvironment{problem}{\keepstatement}

\allowdisplaybreaks[2]
\hypersetup{pdftitle={Banach Analogues of Fundamental Hilbert Space Theorems},pdfauthor={Veli Shakhmurov and Rishad Shahmurov}}

\title{\textbf{Banach Analogues of Fundamental Hilbert Space Theorems}}
\author{Veli Shakhmurov and Rishad Shahmurov}
\date{}
\begin{document}
\thispagestyle{plain}
\begin{center}
{\LARGE\bfseries Banach Analogues of Fundamental\\[2pt] Hilbert Space Theorems\par}
\vspace{10pt}
{\large Veli Shakhmurov\textsuperscript{1} and Rishad Shahmurov\textsuperscript{2}\par}
\vspace{6pt}
{\small
\textsuperscript{1}Department of Industrial Engineering, Antalya Bilim University,\\
Antalya 07190, Turkey\par
\textsuperscript{2}Cellular Products Research and Development,\\
595 East Crossville Road, Roswell, GA 30075, USA\par
\vspace{3pt}
\href{mailto:veli.sahmurov@antalya.edu.tr}{veli.sahmurov@antalya.edu.tr}\par
\href{mailto:rshahmurov@crimson.ua.edu}{rshahmurov@crimson.ua.edu}\par
}
\end{center}
\begin{abstract}
A Hilbert energy triple $V\hookrightarrow H\hookrightarrow V'$ delivers four theorems at once: the Lax--Milgram inversion of the weak operator, the Krein--Lions and Kato identification of the energy space with a square-root domain, the Lions--Magenes trace theorem with its energy identity, and Lions's solution of the weak parabolic problem. We determine what each of them requires when the functions take values in a Banach space~$Y$. The requirements are different from one another, and for the Sobolev triple $W^{1,p}(\R;Y)\hookrightarrow L^p(\R;Y)\hookrightarrow W^{-1,p}(\R;Y)$ each of them is exact. On the line, weak inversion of scalar divergence-form operators needs no geometry at all. Either inclusion in Kato's square-root identity, the complex midpoint identity $[W^{-1,p},W^{1,p}]_{1/2}=L^p$, and autonomous weak maximal regularity are each equivalent to the UMD property. In the quadratic case, continuity of energy solutions in the pivot space is equivalent to martingale type~$2$, and finiteness of the energy for every initial datum in the pivot space to martingale cotype~$2$; only Hilbert spaces have both. On the abstract side, every nuclear dense self-copy of a separable space $X$ is a square-root domain only if $X$ is Hilbertian, whereas Kato's paired representation of a form survives in Banach triples as a cancellation identity, and the Hilbert triples that admit a compatible generator with bounded imaginary powers are exactly those whose two embedding metrics are positively congruent. For time-dependent coefficients we prove weak maximal regularity at arbitrary contrast under relative spatial continuity, characterize uniform strong maximal regularity under arbitrary measurable switching by equality of the full operator domains, and show that for fully measurable coefficients the optimal constant is unchanged when the coefficients are restricted to two values.
\end{abstract}

{\small\setlength{\parskip}{0pt}\renewcommand{\addvspace}[1]{\vskip 3.2pt}\tableofcontents}

\section{Introduction}\label{sec:intro}
\subsection{One triple, four theorems}
Let $\Omega\subset\R^d$ be open. The Dirichlet problem
\begin{equation}\label{eq:introPDE}
 u_t+u-\operatorname{div}(a(t,x)\nabla u)=f,\qquad u|_{\partial\Omega}=0,\qquad u(0)=h,
\end{equation}
with a real, bounded, measurable coefficient $a\ge\lambda>0$, is studied in the \emph{energy triple}
\[
 V=H^1_0(\Omega)\hookrightarrow H=L^2(\Omega)\hookrightarrow V'=H^{-1}(\Omega).
\]
The coefficient defines a bounded coercive form $\mathfrak a_t(u,v)=\int_\Omega (u\overline v+a\nabla u\cdot\overline{\nabla v})$ and a weak operator $\mathcal A(t):V\to V'$, and it is never differentiated. The strength of this setting is that one Hilbert triple delivers four theorems at once. To state them, let $V\hookrightarrow H\hookrightarrow V'$ be Hilbert spaces with dense continuous inclusions, let $\mathfrak a$ be a bounded coercive sesquilinear form on $V$, let $\mathcal A:V\to V'$ be its weak operator, and let $A$ be the part of $\mathcal A$ in $H$.

\begin{classical}[Lax--Milgram \cite{LaxMilgram}]\label{cl:lax}
The weak operator $\mathcal A:V\to V'$ is an isomorphism.
\end{classical}

\begin{classical}[Krein--Lions realization]\label{cl:realize}
For a dense continuous Hilbert inclusion $j:V\to H$, there exists a positive self-adjoint $A\ge cI$ such that
\begin{equation}\label{eq:hilbert}
 A=(jj^*)^{-1},\qquad D(A^{1/2})=jV,\qquad \|A^{1/2}jv\|_H=\|v\|_V.
\end{equation}
\end{classical}
\begin{proof}
The polar decomposition $j=(jj^*)^{1/2}U$ has unitary $U:V\to H$ by density and injectivity. Inversion of the positive operator gives the assertions.
\end{proof}

\begin{classical}[Kato--Lions representation \cite{Kato,Lions}]\label{cl:kato}
If one of the domains $D(A^{1/2})$ and $D((A^*)^{1/2})$ equals the form domain $V$, then both do, and
\begin{equation}\label{eq:katohistory}
 \mathfrak a(u,v)=(A^{1/2}u,(A^*)^{1/2}v)_H\qquad(u,v\in V).
\end{equation}
\end{classical}

\begin{classical}[Lions--Magenes trace theorem and energy identity]\label{cl:trace}
For the dense Hilbert triple $V\hookrightarrow H\hookrightarrow V'$, the weak energy class $L^2(0,T;V)\cap H^1(0,T;V')$ embeds into $C([0,T];H)$ and evaluation at each time is onto $H$. Moreover $[V',V]_{1/2}=(V',V)_{1/2,2}=H$ and
\begin{equation}\label{eq:weakenergy}
 \tfrac12\|u(t)\|_H^2-\tfrac12\|u(s)\|_H^2=\int_s^t\operatorname{Re}\langle u'(r),u(r)\rangle\,dr.
\end{equation}
\end{classical}

Theorem~\ref{cl:lax} inverts the elliptic operator. Theorems~\ref{cl:realize} and~\ref{cl:kato} identify the energy space with a square-root domain, which makes the fractional scale $D(A^\theta)$ available. Theorem~\ref{cl:trace} gives a meaning to the initial condition and supplies the energy identity on which the parabolic theory rests.
The spectral scale of \eqref{eq:hilbert} and the trace theorem \cite{LionsPeetre,Amann} give the trace conclusions. The identity follows by time regularization. Lions's variational theorem \cite{Lions61,LionsMagenes} solves the weak problem with bounded uniformly coercive forms measurable in time. Strong maximal regularity, in which the time derivative and central operator lie in $L^2(0,T;H)$, is a different property \cite{KatoEvolution,Fackler}.

Two historical remarks.
The prescribed-domain question was posed by Lions in 1959 \cite[p.~390]{Lions59}, in the context of semigroup generators. Krein's normal scales \cite{Krein60}, Lions's interpolation lecture \cite{LionsBourbaki}, and the methods of Lions--Peetre and Calder\'on \cite{LionsPeetre,Calderon} supply the historical setting. We use Krein--Lions realization to refer to the square-root version of this question.
For symmetric forms the hypothesis of Theorem~\ref{cl:kato} is automatic: it is Theorem~\ref{cl:realize} for the norm $\mathfrak a(u,u)^{1/2}$.
For nonsymmetric forms this equality need not be automatic \cite{McIntosh72}; for scalar uniformly elliptic divergence operators on $L^2(\R^d)$ it is the celebrated elliptic Kato theorem \cite{AHLMT}. The first-order Banach-valued approach of Hyt\"onen, McIntosh and Portal \cite{HMP} is part of the background for our scalar differential model.

\subsection{The question, and the shape of the answer}
What becomes of Theorems~\ref{cl:lax}--\ref{cl:trace} when $H$ is no longer a Hilbert space---for instance when the unknown in \eqref{eq:introPDE} takes values in a Banach space $Y$, so that $H$ becomes $L^p(\Omega;Y)$? Three things change at once.
\begin{itemize}
\item \emph{There is no Riesz identification.} In a Banach triple $V\hookrightarrow X\hookrightarrow V_-$ the negative space $V_-$ is part of the data; it need not be $V^*$.
\item \emph{Theorems~\ref{cl:realize} and~\ref{cl:kato} separate.} For symmetric Hilbert forms they say the same thing. In general they are two questions. \emph{Realization}: is a prescribed inclusion $V\hookrightarrow X$ the square-root domain of \emph{some} sectorial operator? \emph{Recovery}: does a \emph{given} weak operator $\mathcal A:V\to V_-$ satisfy $D(A^{1/2})=V$?
\item \emph{Theorem~\ref{cl:trace} contains two statements.} Every energy function is continuous with values in the pivot space, and every element of the pivot space is the initial value of an energy function. In a Hilbert space they are proved together; logically they are independent.
\end{itemize}
Realization and recovery are treated for abstract triples in Sections~\ref{sec:realize}--\ref{sec:compatibletriples}. The remaining sections study recovery, traces and \emph{evolution} in the Sobolev model
\[
 X=L^p(\R;Y),\qquad V=W^{1,p}(\R;Y),\qquad V_-=W^{-1,p}(\R;Y),
\]
where $Y$ is an arbitrary complex Banach space and $W^{-1,p}$ carries the quotient norm of $f=f_0+\partial_x f_1$ with $f_0,f_1\in L^p$.

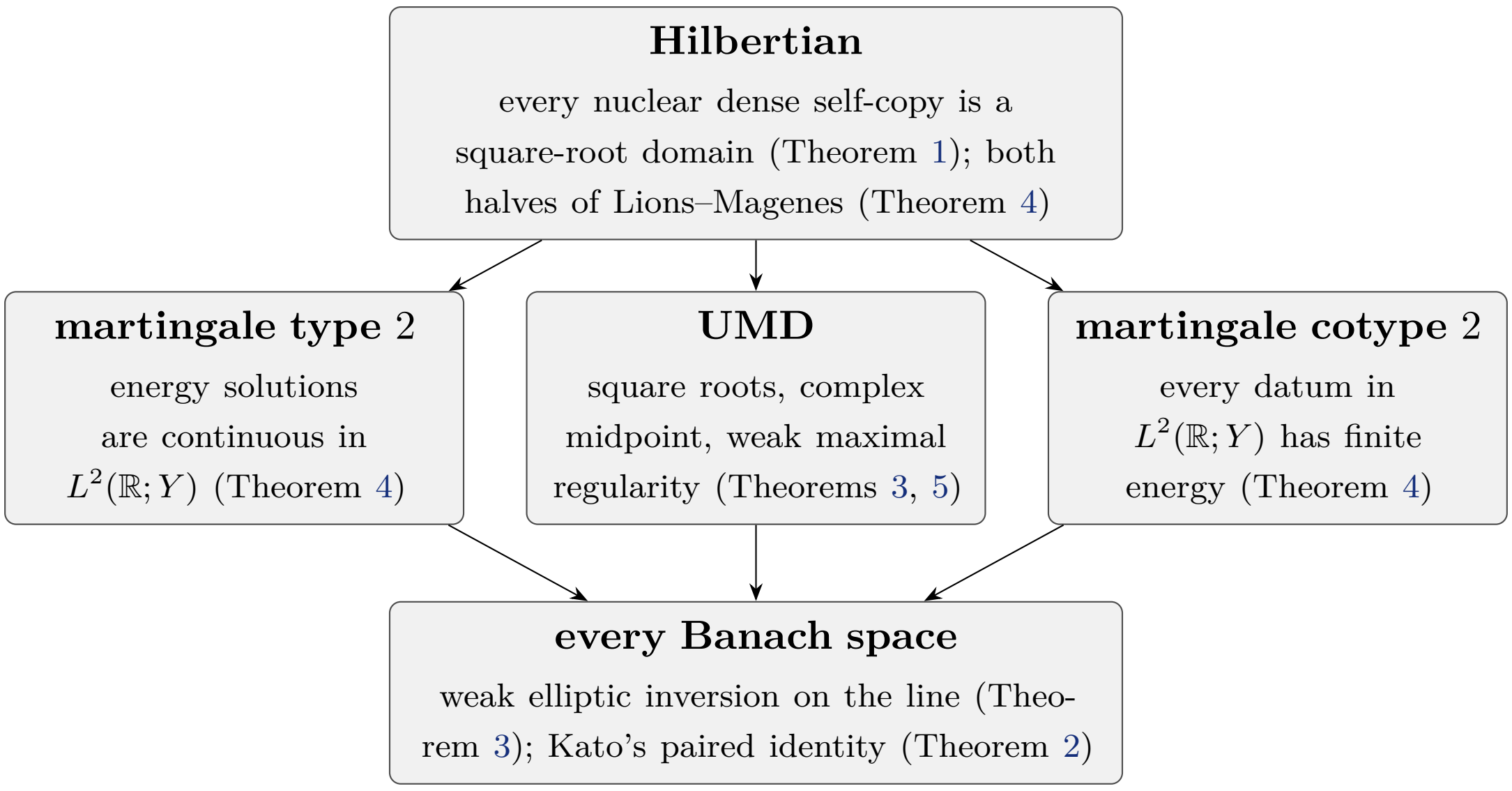
\begin{figure}[t]\centering
\begin{tikzpicture}[
  box/.style={draw=black!70,rounded corners=3pt,fill=softgray,align=center,inner sep=5pt,text width=#1},
  box/.default=40mm,>=Stealth]
\node[box=66mm] (H) at (0,3.55) {\textbf{Hilbertian}\\[2pt]\footnotesize every nuclear dense self-copy is a square-root domain (Theorem~\ref{thm:A}); both halves of Lions--Magenes (Theorem~\ref{thm:D})};
\node[box] (T) at (-4.95,0.85) {\textbf{martingale type~$2$}\\[2pt]\footnotesize energy solutions are continuous in $L^2(\R;Y)$ (Theorem~\ref{thm:D})};
\node[box] (U) at (0,0.85) {\textbf{UMD}\\[2pt]\footnotesize square roots, complex midpoint, weak maximal regularity (Theorems~\ref{thm:C},~\ref{thm:E})};
\node[box] (C) at (4.95,0.85) {\textbf{martingale cotype~$2$}\\[2pt]\footnotesize every datum in $L^2(\R;Y)$ has finite energy (Theorem~\ref{thm:D})};
\node[box=66mm] (B) at (0,-1.85) {\textbf{every Banach space}\\[2pt]\footnotesize weak elliptic inversion on the line (Theorem~\ref{thm:C}); Kato's paired identity (Theorem~\ref{thm:B})};
\draw[->] (H) -- (T); \draw[->] (H) -- (U); \draw[->] (H) -- (C);
\draw[->] (T) -- (B); \draw[->] (U) -- (B); \draw[->] (C) -- (B);
\end{tikzpicture}
\caption{The geometric thresholds. Arrows are implications between properties of the value space $Y$; each box lists the conclusions for which that property is exactly the right hypothesis. Martingale type~$2$ and cotype~$2$ together are equivalent to Hilbertianity, by Kwapie\'n's theorem.}\label{fig:hasse}
\end{figure}

The answer has a simple shape. Each of the four theorems survives under its own condition on the geometry of $Y$. The four conditions are different. And in the Sobolev model each of them is not only sufficient but necessary (Figure~\ref{fig:hasse}). Table~\ref{tab:fourspaces} shows the outcome for four familiar value spaces: no two columns agree, and only the Hilbert column is complete.

\begin{table}[t]\centering\small
\caption{What survives of Theorems~\ref{cl:lax}--\ref{cl:trace} for $u_t+u-\partial_x(a(x)\,\partial_xu)=f$ on $\R$ with values in $Y$, for any measurable coefficient $0<\lambda\le a\le\Lambda$. The last two rows are for $p=q=2$. The space $\ell^1$ has Rademacher cotype~$2$ but, not being superreflexive, has no martingale cotype.}\label{tab:fourspaces}
\begin{tabular}{@{}p{.47\linewidth}cccc@{\hspace{1.2em}}l@{}}\toprule
Conclusion & $\ell^2$ & $\ell^4$ & $\ell^{4/3}$ & $\ell^1$ & Exact condition on $Y$\\\midrule
Weak inversion $W^{1,p}\to W^{-1,p}$ & \yes & \yes & \yes & \yes & none\\[2pt]
$D(A_a^{1/2})=W^{1,p}$;\ \ $[W^{-1,p},W^{1,p}]_{1/2}=L^p$;\ \ weak maximal regularity & \yes & \yes & \yes & \no & UMD\\[2pt]
Energy solutions are continuous in $L^2(\R;Y)$ & \yes & \yes & \no & \no & martingale type~$2$\\[2pt]
Every datum in $L^2(\R;Y)$ has finite energy & \yes & \no & \yes & \no & martingale cotype~$2$\\\bottomrule
\end{tabular}
\end{table}

\subsection{Main results}
We use the following terminology; precise definitions are collected in Section~\ref{sec:dictionary}. A \emph{square-root realizer} of a dense continuous inclusion $V\hookrightarrow X$ is an invertible sectorial operator $A$ on $X$ with $D(A^{1/2})=V$ and equivalent norms. A Banach space is \emph{Hilbertian} if it is isomorphic to a Hilbert space. It is \emph{UMD} if martingale differences are unconditional in $L^p(Y)$ or, equivalently, if the Hilbert transform is bounded on $L^p(\R;Y)$, for one and then all $1<p<\infty$. \emph{Martingale type~$2$} and \emph{martingale cotype~$2$} are the two halves of the Pythagorean identity for martingale differences, $\|\sum d_j\|_{L^2(Y)}^2\lesssim\sum\|d_j\|_{L^2(Y)}^2$ and its converse.

\medskip\noindent\textbf{Realization.} In a Hilbert space every dense inclusion is a square-root domain (Theorem~\ref{cl:realize}). This property characterizes Hilbert spaces.

\begin{maintheorem}[Krein--Lions realization characterizes Hilbert space]\label{thm:A}
Let $X$ be a separable complex Banach space. The following are equivalent.
\begin{enumerate}[label=\textup{(\roman*)}]
\item $X$ is Hilbertian.
\item For every nuclear injective operator $J:X\to X$ with dense range, the dense self-copy $JX\hookrightarrow X$, normed by $\|Jx\|_{JX}=\|x\|_X$, has a square-root realizer.
\item Every such self-copy has a square-root realizer with a bounded $H^\infty$-calculus of angle zero.
\end{enumerate}
If $X$ is not Hilbertian, then for a residual set of nuclear operators $J$ the self-copy $JX$ is not even the domain of the generator of a $C_0$-semigroup. Such an operator $J$ exists explicitly on $X=\ell^4$.
\end{maintheorem}

This is Theorem~\ref{thm:universal} together with Proposition~\ref{prop:walshcopy}. The obstruction is not the isomorphism type of the domain, since $JX$ is isometric to $X$. It is a projection: if $V=D(B)$, a resolvent of $B$ balanced between the two norms yields a uniformly bounded projection of $X$ onto every finite-dimensional subspace $E\subset V$ on which the two norms are well conditioned relative to the accuracy with which the inclusion can be approximated by maps into $E$ (Lemma~\ref{lem:balanced}). In a non-Hilbertian space the Lindenstrauss--Tzafriri theorem supplies finite-dimensional subspaces with arbitrarily large projection constants, and a nuclear $J$ can be arranged to make them well conditioned. The example on $\ell^4$ shows that UMD, reflexivity and unconditionality do not help. A second universal obstruction, the nonlinearity of the derivative of the complex interpolation scale, is logically independent of the first and allows two different spaces $X$ and $V$ (Theorem~\ref{thm:generic-derivation}).

\medskip\noindent\textbf{Recovery.} Kato's representation \eqref{eq:katohistory} turns out not to depend on the inner product.

\begin{maintheorem}[Kato recovery is a cancellation]\label{thm:B}
Let $A$ be an invertible sectorial operator on a Banach space $X$, and suppose that $A^{-1}=jk$, where $j:E\to X$ and $k:X\to E$ are bounded and injective with dense ranges. Then, for every $0<\theta<1$,
\[
 D(A^\theta)=jE\quad\Longleftrightarrow\quad \Ran\,(A^{-(1-\theta)})^*=k^*E^*,
\]
and the two inclusions in the same direction already imply both equalities. In particular, let $X$ and $W$ be reflexive, let $V\hookrightarrow X$ and $W\hookrightarrow X^*$ be dense continuous inclusions, and let $\mathfrak a:V\times W\to\mathbb C$ be a bounded bilinear form whose weak operator $\mathcal A:V\to W^*$ is an isomorphism with sectorial part $A$ in $X$. Then
\[
 D(A^{1/2})=V\quad\Longleftrightarrow\quad D((A^*)^{1/2})=W,
\]
and in that case $\mathfrak a(v,w)=\langle A^{1/2}v,(A^*)^{1/2}w\rangle$ for all $v\in V$ and $w\in W$.
\end{maintheorem}

This is Theorem~\ref{thm:paired} with Corollaries~\ref{cor:paired} and~\ref{cor:form}: the identities $A^{-1}=A^{-\theta}A^{-(1-\theta)}=jk$ are two factorizations of the same operator, and the closed graph theorem cancels one against the other. What does not survive is the automatic validity of the hypothesis. Proposition~\ref{prop:badkato} gives a Hilbert energy triple and a coefficient arbitrarily close to the identity whose operator has a bounded $H^\infty$-calculus of angle zero and yet $D(A^{1/2})\ne V$. Recovery is in fact a statement about the negative level: $D(A^{1/2})=V$ if and only if $\|x\|_{V_-}\asymp\|A^{-1/2}x\|_X$ on $X$ (Theorem~\ref{thm:twolevel}).

When the whole triple $V\xrightarrow{j}X\xrightarrow{i}V_-$ is prescribed, one may ask whether \emph{any} weak operator recovers it. Theorem~\ref{thm:compatible} reduces this to the realization of one embedded couple. For Hilbert triples and generators with bounded imaginary powers the answer is complete: with the two embedding metrics $S=jj^*$ and $T=i^*i$ on the pivot, a compatible generator with bounded imaginary powers exists if and only if $S=WTW$ for a bounded, positive, boundedly invertible $W$ (Theorem~\ref{thm:congruence}). The two real-interpolation conditions satisfied by every compatible triple are sufficient when the metrics commute or have blocks of bounded dimension, but not in general, even when all singular values match (Theorem~\ref{thm:commuting}, Corollary~\ref{cor:finiteblocks}, Proposition~\ref{prop:metriccounter}).

\medskip\noindent\textbf{The Sobolev triple on the line.} For the model operator both questions have exact answers, and they are different.

\begin{maintheorem}[Lax--Milgram and Kato on the line]\label{thm:C}
Let $Y$ be a complex Banach space, let $1<p<\infty$, and let $a:\R\to\R$ be measurable with $0<\lambda\le a\le\Lambda$. Let $A_a=I-\partial_x(a\partial_x)$ on $L^p(\R;Y)$, with domain $\{u\in W^{1,p}:au'\in W^{1,p}\}$.
\begin{enumerate}[label=\textup{(\roman*)}]
\item \emph{No geometry.} The operator $A_a$ is invertible and sectorial of angle zero, and its weak operator is an isomorphism of $W^{1,p}(\R;Y)$ onto $W^{-1,p}(\R;Y)$.
\item \emph{Exactly UMD.} Each of the following five properties holds if and only if $Y$ is UMD: the inclusion $D(A_a^{1/2})\hookrightarrow W^{1,p}(\R;Y)$; the inclusion $W^{1,p}(\R;Y)\hookrightarrow D(A_a^{1/2})$; bounded imaginary powers of $A_a$; a bounded $H^\infty$-calculus of $A_a$; and the identity $[W^{-1,p}(\R;Y),W^{1,p}(\R;Y)]_{1/2}=L^p(\R;Y)$.
\end{enumerate}
\end{maintheorem}

This is Theorem~\ref{thm:rough} with Theorem~\ref{thm:midpoint} and Corollary~\ref{cor:triplecomplex}. Part~(i) is the counterpart of Theorem~\ref{cl:lax}; it holds on $\ell^1$ and on $c_0$. It is a one-dimensional phenomenon: $A_a$ is the square of a first-order system whose resolvent has a scalar, exponentially decaying kernel, so no singular integral occurs. In dimension $d\ge2$ already the a priori estimate behind weak inversion forces UMD (Proposition~\ref{prop:dimension}). Part~(ii) is the counterpart of Theorems~\ref{cl:realize}--\ref{cl:kato}. Either half of Kato's identity, for one coefficient and one exponent $p$, forces UMD, and then both halves hold for all coefficients and all $p$. Necessity is proved by freezing the coefficient at a Lebesgue point and blowing up, which transfers the estimate to the Hilbert transform. The interpolation identity does not mention $a$, and its necessity is proved from an arbitrary analytic strip selection, with no operator present.

\medskip\noindent\textbf{Traces.} Here the Hilbert theorem splits in two.

\begin{maintheorem}[Lions--Magenes]\label{thm:D}
Let $Y$ be a complex Banach space, $X=L^2(\R;Y)$, and
\[
 \mathcal E=L^2\bigl(0,T;W^{1,2}(\R;Y)\bigr)\cap W^{1,2}\bigl(0,T;W^{-1,2}(\R;Y)\bigr).
\]
\begin{enumerate}[label=\textup{(\roman*)}]
\item $\mathcal E\hookrightarrow C([0,T];X)$ if and only if $Y$ has martingale type~$2$.
\item Every $h\in X$ is the initial value $u(0)$ of some $u\in\mathcal E$ if and only if $Y$ has martingale cotype~$2$.
\item Both properties hold if and only if $Y$ is Hilbertian.
\end{enumerate}
Moreover, for every measurable $a(t,x)$ with $0<\lambda\le a\le\Lambda$, property \textup{(ii)} is equivalent to the energy bound $\|\partial_xu\|_{L^2(0,T;X)}\le C\|h\|_X$ for the solutions of $u_t+u-\partial_x(au_x)=0$, $u(0)=h$, and property \textup{(i)} is equivalent to the bound $\sup_{t\le T}\|u(t)\|_X\le C\|g\|_{L^2(0,T;X)}$ for the solutions of $u_t+u-\partial_x(au_x)=\partial_xg$, $u(0)=0$.
\end{maintheorem}

This is Theorem~\ref{thm:lm} with Theorem~\ref{thm:dualPDE}. For every $Y$ the trace space of $\mathcal E$ is the Besov space $B^0_{2,2}(\R;Y)$, and the theorem compares it with $L^2(\R;Y)$ through a dyadic martingale (Lemma~\ref{lem:haar}). The real midpoint identity $(W^{-1,p},W^{1,p})_{1/2,q}=L^p$ holds only for $p=q=2$ and Hilbertian $Y$ (Corollary~\ref{thm:real}). On a space of martingale type~$2$ the energy identity survives, with the duality map of a $2$-uniformly smooth norm replacing $u$ as the test function (Proposition~\ref{prop:energy}). What is lost is the quadratic lower bound for the dissipation, which is available only in Hilbertian spaces.

\medskip\noindent\textbf{Evolution.} Weak and strong maximal regularity have different thresholds as well.

\begin{maintheorem}[Weak maximal regularity]\label{thm:E}
Let $1<p,q<\infty$ and $Y\ne\{0\}$, and consider $u_t+u-\partial_x(a(t,x)u_x)=f$ on $(0,T)\times\R$ with a real measurable coefficient, $0<\lambda\le a\le\Lambda$.
\begin{enumerate}[label=\textup{(\roman*)}]
\item \emph{Necessity.} If, for one such coefficient, the estimate $\|u_x\|_{L^q_tL^p_x(Y)}\le C\|u_t+u-\partial_x(au_x)\|_{L^q(W^{-1,p}(Y))}$ holds for all compactly supported smooth finite tensors $u$, then $Y$ is UMD.
\item \emph{Sufficiency.} Let $Y$ be UMD and $a(t,x)=a_0(x)b(t,x)$, where $a_0$ is measurable and $b$ is bounded above and below with a spatial modulus of continuity that is uniform in $t$. Then for all $f\in L^q(0,T;W^{-1,p})$ and $h\in B^{1-2/q}_{p,q}$ there is a unique solution $u\in W^{1,q}(0,T;W^{-1,p})\cap L^q(0,T;W^{1,p})$ with $u(0)=h$. Neither continuity in time nor smallness of the contrast $\Lambda/\lambda$ is required.
\item \emph{Measurable coefficients.} The best constant $K$ in $\|v_{xx}\|_{L^q_tL^p_x(Y)}\le K\|v_t-av_{xx}\|_{L^q_tL^p_x(Y)}$ for compactly supported smooth finite tensors $v$ on $\R^2$, uniform over all measurable $\lambda\le a\le\Lambda$, is unchanged if $a$ is restricted to the two values $\lambda$ and $\Lambda$ on finite rectangular partitions. There is a single two-valued coefficient whose weak maximal regularity on a UMD space $Y$ is equivalent to weak maximal regularity, with uniform constants, for all measurable coefficients in the class.
\end{enumerate}
\end{maintheorem}

This is Theorems~\ref{thm:parabolic},~\ref{thm:relativeweak} and~\ref{thm:binary}. Part~(i) is a converse to the Dore--Venni theorem \cite{DV}, in the tradition of Coulhon and Lamberton \cite{CL}; here it holds for an arbitrary fixed measurable coefficient, and in particular autonomous weak maximal regularity is equivalent to UMD. Part~(ii) rests on a localization in which every spatial cell carries its own change of time. For coefficients that are merely measurable in both variables, the constant $K$ in part~(iii) is infinite at exponents $p=q$ sufficiently far from $2$, depending on the contrast, already when $Y=\mathbb C$; this follows from results of Krylov \cite{Krylov16} and of Dong and Li \cite{DongLi}. Part~(iii) shows that the admissible exponents are decided by two-valued coefficients (Section~\ref{sec:binary}).

\begin{maintheorem}[Strong maximal regularity under changes of coefficient]\label{thm:F}
Let $1<p,q<\infty$, let $Y\ne\{0\}$ and $0<\lambda<\Lambda$, and consider measurable coefficients $\lambda\le a\le\Lambda$ on $\R$.
\begin{enumerate}[label=\textup{(\roman*)}]
\item \emph{One switch.} Let $Y$ be UMD. Strong maximal $L^q$-regularity on $L^p(\R;Y)$ is preserved by every single switch, from an operator $A_{a_1}$ before some time to an operator $A_{a_2}$ after it, if and only if
\[
 q<2,\qquad\text{or}\qquad p=q=2\ \text{and $Y$ has type~$2$}.
\]
\item \emph{Arbitrary switching.} Let $\mathcal C$ be a family of such coefficients and $a_0\in\mathcal C$. Strong maximal $L^q(0,T;L^p(\R;Y))$-regularity holds with a common constant for every measurable selection $t\mapsto a(t,\cdot)\in\mathcal C$ if and only if $Y$ is UMD and the full domains $D(A_a)$, $a\in\mathcal C$, coincide with uniformly equivalent norms; equivalently, if and only if $Y$ is UMD and
\[
 \sup_{a\in\mathcal C}\ \sup_{r\in\R}\ \|(a/a_0)'\|_{L^p(r,r+1)}<\infty .
\]
\end{enumerate}
\end{maintheorem}

\begin{figure}[t]\centering
\begin{tikzpicture}[x=84mm,y=50mm,>=Stealth,font=\footnotesize]
 \fill[softgray] (0,0.5) rectangle (1,1);
 \draw[rulegray] (0,0) rectangle (1,1);
 \draw[->] (0,0) -- (1.06,0) node[right] {$1/p$};
 \draw[->] (0,0) -- (0,1.13) node[above] {$1/q$};
 \draw[thick] (0,0.5) -- (1,0.5);
 \fill (0.5,0.5) circle (1.6pt);
 \node[left] at (0,0.5) {$\tfrac12$};
 \node[left] at (0,1) {$1$};
 \node[below] at (0.5,0) {$\tfrac12$};
 \node[below] at (1,0) {$1$};
 \node[below left] at (0,0) {$0$};
 \node[align=center] at (0.5,0.765) {$\boldsymbol{q<2}$\\[2pt] every single switch is admissible;\\ every $L^p$ datum is a weak trace,\\ but energy functions need not be continuous in $L^p$};
 \node[align=center] at (0.5,0.245) {$\boldsymbol{q>2}$\\[2pt] some single switch fails;\\ energy functions are continuous in $L^p$,\\ but not every $L^p$ datum is a weak trace};
 \draw[<-] (0.515,0.51) -- (1.04,0.66) node[right,align=left] {$p=q=2$:\\ switch, continuity $\iff$ type~$2$\\ all data $\iff$ cotype~$2$};
 \draw[<-] (0.90,0.49) -- (1.04,0.33) node[right,align=left] {$q=2$, $p\ne2$:\\ some single switch fails};
\end{tikzpicture}
\caption{The role of the time exponent $q$. The weak energy class $W^{1,q}(0,T;W^{-1,p})\cap L^q(0,T;W^{1,p})$ has trace space $B^{1-2/q}_{p,q}(\R;Y)$ for every $Y$; the strong class has trace space of smoothness $2-2/q$, and a single switch $A_{a_1}\to A_{a_2}$ is admissible when the first trace space embeds into the second (Theorem~\ref{thm:F}, with $Y$ UMD). At the centre, continuity of energy functions is equivalent to martingale type~$2$ and admissibility of all data to martingale cotype~$2$ (Theorem~\ref{thm:D}).}\label{fig:exponents}
\end{figure}
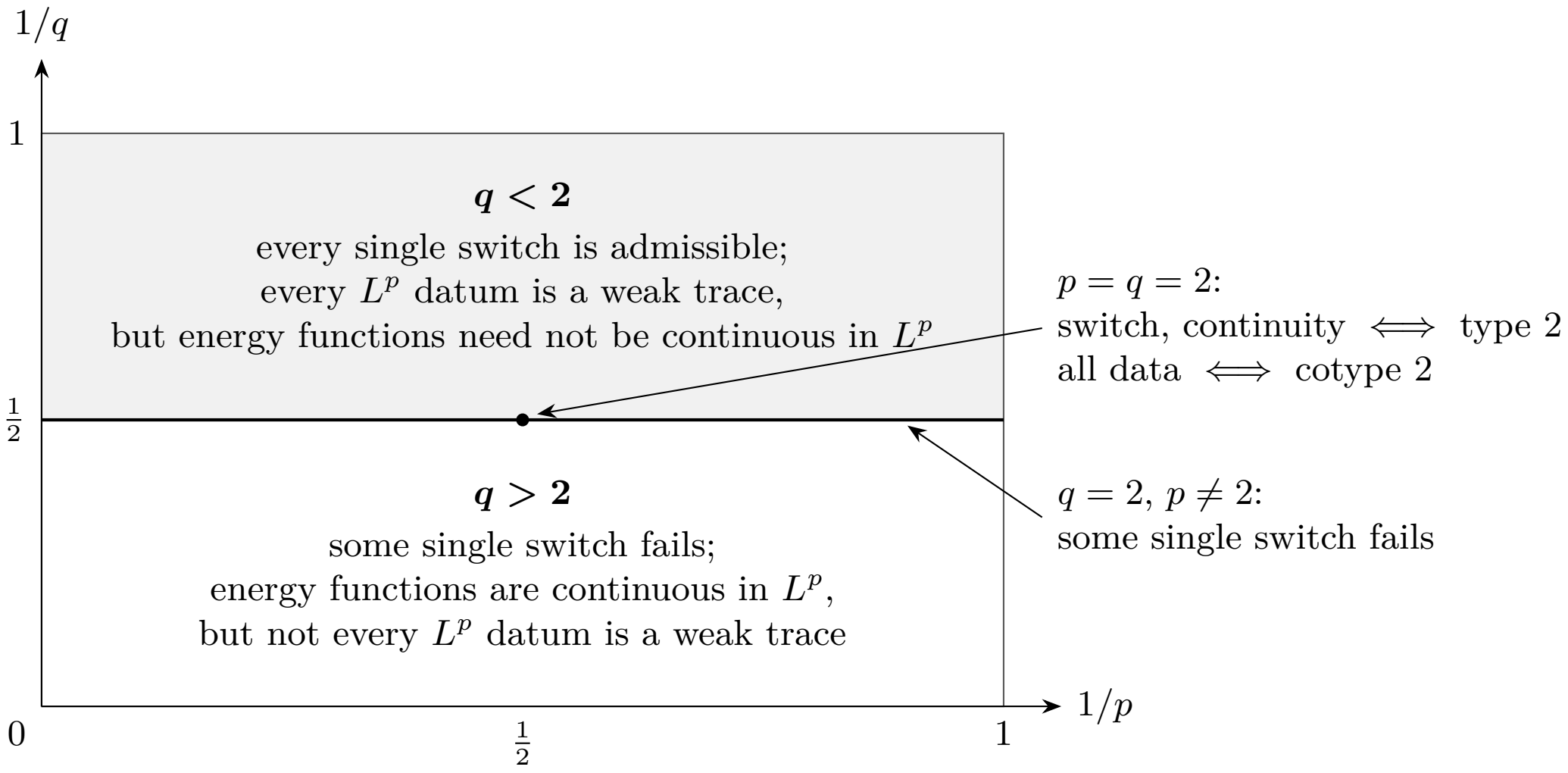

This is Theorems~\ref{thm:switch} and~\ref{thm:uniformstrong}. A single switch is admissible exactly when the trace space of the first operator embeds into that of the second. In harmonic coordinates this is the boundedness of composition with a bi-Lipschitz map on $B^{2-2/q}_{p,q}(\R;Y)$, which is automatic below smoothness one and, at smoothness exactly one, is again a martingale type~$2$ property (Theorem~\ref{thm:comp}). Figure~\ref{fig:exponents} summarizes the role of the time exponent. Under arbitrarily many switches what matters is the full domain. For a rough $a_0$ and $a_1=a_0(1+\delta\chi(x)|x|^\gamma)$ with $0<\gamma<1$ and a cutoff $\chi$, weak maximal regularity holds for all measurable selections from $\{a_0,a_1\}$ on every UMD space, by Theorem~\ref{thm:E}, whereas strong maximal regularity holds precisely when $\gamma>1-1/p$, at arbitrarily small contrast $\delta$.

\subsection{Further results}
The following results are proved along the way and may be of independent interest.
\begin{itemize}
\item \emph{Necessary conditions for compatibility.} Every compatible triple satisfies two moment inequalities, equivalently the sandwich $(V_-,V)_{1/2,1}\hookrightarrow X\hookrightarrow(V_-,V)_{1/2,\infty}$, and its two inclusions have comparable $s$-numbers and entropy numbers, with those of the composite comparable to their squares (Theorem~\ref{thm:balance}, Lemma~\ref{lem:sandwich}). Matching singular values alone do not detect compatibility (Proposition~\ref{prop:masked}).
\item \emph{Directional obstructions to the midpoint.} The forward Sobolev midpoint comparison costs at least $\log m$ on $\ell^\infty_m$ and the reverse one at least $\log m$ on $\ell^1_m$; there are superreflexive spaces on which the midpoint identity fails (Section~\ref{sec:midpointobstructions}).
\item \emph{The endpoint $p=1$.} For every $Y$ one has $[L^1(\R;Y),W^{2,1}(\R;Y)]_{1/2}\hookrightarrow C_0(\R;Y)$, but $W^{1,1}(\R)$ is not contained in $[L^1,W^{2,1}]_{1/2}$ (Proposition~\ref{prop:endpoint}).
\item \emph{Operator-valued coefficients.} There are norm-continuous, pairwise commuting coefficients $B(x)$ on a Hilbert space, arbitrarily close to the identity, for which neither Kato inclusion holds although the operator has a bounded $H^\infty$-calculus of angle zero (Proposition~\ref{prop:operatorvalued}).
\item \emph{Recovery without UMD.} On $\ell^r$-sums and $c_0$-sums of arbitrary Banach spaces, including $r=1$, operators $DCD$ with summable off-diagonal interaction and uniformly invertible normalized pencils recover the half domain (Theorem~\ref{thm:wiener}). On geometric block sums the half power is critical: recovery is automatic below it and is a tilted-domain condition above it (Theorem~\ref{thm:tilted}). On general unconditional decompositions recovery can hold exactly at the exponents $\alpha$ with $m\alpha\in\mathbb Z$ (Theorem~\ref{thm:arithmetic}).
\item \emph{One inclusion at a time.} An anchored resolvent test characterizes realizability of a single inclusion; compact square-root domains force approximation properties of the pivot; and uniformly stable finite sections reconstruct a realizer (Appendix~\ref{sec:realizationappendix}).
\item \emph{A semilinear application.} Weak maximal regularity and the complex midpoint give well-posedness of $u_t+\mathcal A(t)u=\partial_xF(u)+f$ for globally Lipschitz $F$ (Section~\ref{sec:semilinear}).
\end{itemize}
Boundary conditions, sharp coefficient moduli and quantitative switching estimates are treated in the accompanying supplementary notes.

\subsection{Background and related work}
The Hilbert-space theory recalled above is due to Lax and Milgram \cite{LaxMilgram}, Krein \cite{Krein60}, Lions \cite{Lions59,Lions61,Lions}, Kato \cite{Kato,KatoEvolution} and Lions and Magenes \cite{LionsMagenes}. The role of UMD in vector-valued harmonic analysis goes back to Burkholder and Bourgain \cite{Burkholder,Bourgain}; we refer to \cite{HNVW} for the theory and to \cite{Haase} for sectorial operators. Maximal regularity on UMD spaces from bounded imaginary powers is the Dore--Venni theorem \cite{DV}. In the converse direction, Coulhon and Lamberton \cite{CL} showed that maximal regularity of the Poisson semigroup on $L^p(\R;Y)$ forces UMD, and Kalton and Lancien \cite{KaltonLancien} showed that a Banach space with an unconditional basis on which every negative generator of a bounded analytic semigroup has maximal regularity is isomorphic to $\ell^2$. Theorem~\ref{thm:A} is a statement of the same universal kind for square-root domains. The characterization of martingale cotype by an embedding of $L^p(\R;Y)$ into a Besov space of order zero originates with Xu \cite{Xu}, Mart\'inez, Torrea and Xu \cite{MTX} and Hyt\"onen and Merikoski \cite{HM}, on the basis of Pisier's renorming theorem \cite{Pisier}; Theorem~\ref{thm:D} adds the type side and the interpretation through the weak parabolic problem.

For non-autonomous problems, Lions asked whether strong maximal regularity in $H$ holds when the forms depend continuously on time. Fackler \cite{Fackler} answered this negatively with symmetric forms that are H\"older continuous of order $1/2$; see the survey \cite{ADF}, and \cite{AuscherEgert,AchacheOuhabaz} for positive results at fractional regularity $1/2$ in time. Niebel \cite{Niebel} recently obtained the failure at the $1/2$-H\"older endpoint for divergence-form operators with real scalar coefficients, in every dimension. Gallarati and Veraar \cite{GallaratiVeraar} developed an $L^q(L^p)$ theory for coefficients that are measurable in time and continuous in space. Theorem~\ref{thm:F}(ii) is of a different nature: the time dependence is merely measurable, the spatial dependence may be rough, and the criterion is necessary as well as sufficient. For coefficients measurable in both variables, weak $L^q(H^{-1})$ regularity fails for $q\ne2$ in dimension $d\ge2$ with complex coefficients \cite{BMV}. In one space dimension, Krylov \cite{Krylov16} and Dong and Li \cite{DongLi} showed that the scalar $L^p$ estimates hold for exponents close to $2$ and fail at exponents further away, the admissible window depending on the ellipticity ratio; this is the background of Theorem~\ref{thm:E}(iii) and is discussed in Section~\ref{sec:binary}.

Several of our necessity arguments adapt classical transference and renorming techniques, which are credited where they are used. We do not claim priority for statements that may be known to specialists in a different form.

\subsection{Organization, and how to read this paper}
\begin{figure}[!htb]\centering
\begin{tikzpicture}[
  sec/.style={draw=black!70,rounded corners=2pt,fill=softgray,align=center,inner sep=4pt,font=\footnotesize,text width=35mm,minimum height=11mm},
  >=Stealth]
 \node[font=\footnotesize\itshape,anchor=west] at (-1.9,3.85) {abstract triples};
 \node[sec] (s3) at (0,3.0) {\S\ref{sec:realize}\ \ Realization\\ (App.~\ref{sec:realizationappendix},~\ref{sec:generic-derivation})};
 \node[sec] (s4) at (4.75,3.0) {\S\ref{sec:paired}\ \ Recovery\\ (App.~\ref{sec:recoveryappendix})};
 \node[sec] (s5) at (9.5,3.0) {\S\ref{sec:compatibletriples}\ \ Compatible triples\\ (App.~\ref{sec:realizationappendix})};
 \node[font=\footnotesize\itshape,anchor=west] at (-1.9,-0.5) {the Sobolev triple on the line};
 \node[sec] (s6) at (0,0.45) {\S\ref{sec:midpoint}\ \ Elliptic theory\\ (App.~\ref{sec:furtherappendix})};
 \node[sec] (s7) at (4.75,1.25) {\S\ref{sec:trace}\ \ Traces};
 \node[sec] (s8) at (9.5,1.25) {\S\ref{sec:weakpde}\ \ Energy estimates};
 \node[sec] (s9) at (4.75,-0.35) {\S\ref{sec:parabolic}\ \ Weak evolution};
 \node[sec] (s10) at (9.5,-0.35) {\S\ref{sec:evolution}\ \ Strong evolution};
 \draw[->] (s4) -- (s5);
 \draw[->] (s4.south west) -- (s6.north east);
 \draw[->] (s6.east) -- (s7.west);
 \draw[->] (s7) -- (s8);
 \draw[->] (s6.east) -- (s9.west);
 \draw[->] (s9) -- (s10);
 \draw[->] (s7.south east) -- (s10.north west);
\end{tikzpicture}
\caption{Dependence of the sections. The two parts can be read independently, apart from the use of Theorem~\ref{thm:twolevel} in the second.}\label{fig:leitfaden}
\end{figure}
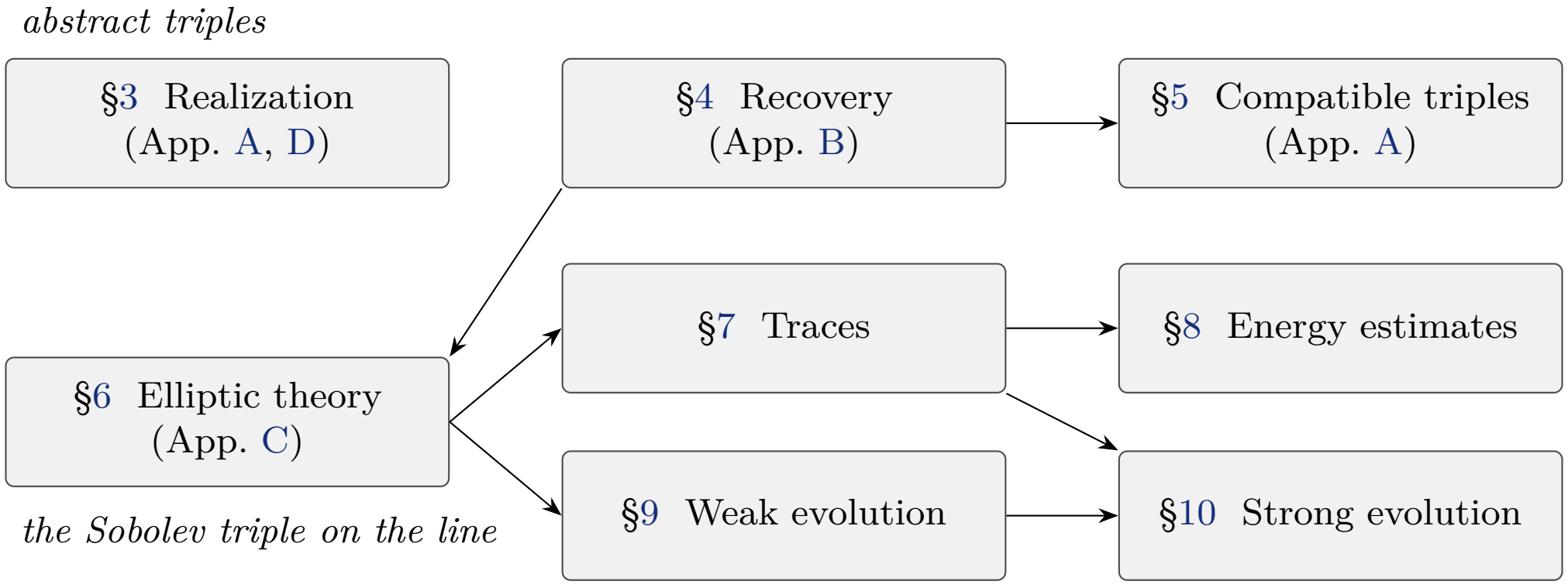

Section~\ref{sec:dictionary} is a self-contained dictionary of the Banach-space notions that replace the Hilbert-space ones. The paper then has two parts, which can be read independently (Figure~\ref{fig:leitfaden}). Sections~\ref{sec:realize}--\ref{sec:compatibletriples} concern abstract triples: realization (Theorem~\ref{thm:A}), recovery (Theorem~\ref{thm:B}) and compatibility. Sections~\ref{sec:midpoint}--\ref{sec:evolution} concern the Sobolev triple on the line: the elliptic theory (Theorem~\ref{thm:C}), traces and energy estimates (Theorem~\ref{thm:D}), and weak and strong evolution (Theorems~\ref{thm:E} and~\ref{thm:F}). The only abstract result used in the second part is Theorem~\ref{thm:twolevel}; Appendix~\ref{sec:furtherappendix} also reuses the construction of Proposition~\ref{prop:badkato}. Section~\ref{sec:open} lists open problems. The appendices contain further realization criteria (Appendix~\ref{sec:realizationappendix}), recovery on coordinate scales (Appendix~\ref{sec:recoveryappendix}), the endpoint $p=1$ and operator-valued coefficients (Appendix~\ref{sec:furtherappendix}), and the derivation rigidity theorem (Appendix~\ref{sec:generic-derivation}). Table~\ref{tab:overview} is an index of the exact thresholds.

\begin{table}[!htb]\centering\small
\caption{Index of the exact thresholds. The two rows on traces are for $p=q=2$.}\label{tab:overview}
\begin{tabular}{@{}p{.50\linewidth}p{.29\linewidth}l@{}}\toprule
Conclusion & Exact criterion & Where\\\midrule
Nuclear dense self-copies are square-root domains & Hilbertian pivot & Thm.~\ref{thm:universal}\\
Paired fractional recovery & equal complementary ranges & Thm.~\ref{thm:paired}\\
Compatible Hilbert triple with BIP & congruent embedding metrics & Thm.~\ref{thm:congruence}\\
Weak elliptic inversion on the line & no condition on $Y$ & Thm.~\ref{thm:rough}\\
Complex Sobolev midpoint; scalar Kato recovery & UMD & Thms.~\ref{thm:midpoint},~\ref{thm:rough}\\
Continuous energy traces; divergence forcing & martingale type~$2$ & Thms.~\ref{thm:lm},~\ref{thm:dualPDE}\\
All pivot data admissible; gradient estimate & martingale cotype~$2$ & Thms.~\ref{thm:lm},~\ref{thm:dualPDE}\\
Weak maximal regularity, autonomous case & UMD & Thm.~\ref{thm:parabolic}\\
The same under relative spatial continuity & UMD & Thm.~\ref{thm:relativeweak}\\
Every single switch of coefficient & $q<2$, or $p=q=2$ and type~$2$ & Thm.~\ref{thm:switch}\\
Uniform strong evolution under switching & UMD and equal full domains & Thm.~\ref{thm:uniformstrong}\\\bottomrule
\end{tabular}
\end{table}

\FloatBarrier
\section{A Banach-space dictionary}\label{sec:dictionary}
Hilbert-space arguments use the inner product in four ways: to identify the dual of the energy space, to project orthogonally, to diagonalize positive operators, and to add the squares of orthogonal pieces. Each use has a Banach-space counterpart, and each counterpart has a price (Table~\ref{tab:dictionary}). This section fixes the corresponding terminology. It contains no new results; readers familiar with sectorial operators and with UMD spaces can skip it and return when needed.

\begin{table}[!htb]\centering\small
\caption{From Hilbert spaces to Banach spaces.}\label{tab:dictionary}
\begin{tabular}{@{}p{.30\linewidth}p{.36\linewidth}p{.27\linewidth}@{}}\toprule
In a Hilbert space & In a Banach space & What it costs\\\midrule
Riesz identification of $V'$ & the negative space $V_-$ is prescribed & it is part of the data\\[2pt]
coercivity (Lax--Milgram) & two inf--sup conditions & to be verified; no geometry on the line\\[2pt]
orthogonal projections & bounded projections and their constants $\lambda(E,X)$ & Hilbertian, if wanted for all subspaces\\[2pt]
spectral theorem & bounded imaginary powers; bounded $H^\infty$-calculus & a property of the operator\\[2pt]
Plancherel; the Hilbert transform is bounded & unconditional martingale differences & UMD\\[2pt]
Pythagoras for orthogonal sums & martingale type~$2$ ($\lesssim$) and cotype~$2$ ($\gtrsim$) & either one; both only if Hilbertian\\[2pt]
$[V',V]_{1/2}=(V',V)_{1/2,2}=H$ & complex midpoint; real midpoint & UMD; Hilbertian (Sobolev triple)\\\bottomrule
\end{tabular}
\end{table}

\subsection{Conventions}
All Banach spaces are complex. An \emph{isomorphism} is a bounded linear bijection. An \emph{embedding} or \emph{inclusion} $V\hookrightarrow X$ is a continuous injection; it is \emph{dense} if its range is dense. Equalities between spaces, such as $D(A^{1/2})=V$, are equalities of embedded spaces with equivalent norms. We write $a\lesssim b$ if $a\le Cb$ with a constant $C$ independent of the variable quantities, and $a\asymp b$ if $a\lesssim b\lesssim a$. A Banach space is \emph{Hilbertian} if it is isomorphic to a Hilbert space.

If $J:X\to Z$ is bounded and injective, the \emph{transported norm} on its range is $\|Jx\|_{JX}=\|x\|_X$. With this norm $JX\hookrightarrow Z$ is an embedding and $J:X\to JX$ is an isometry. An operator $J:V\to X$ is \emph{nuclear} if $J=\sum_nf_n\otimes x_n$ with $f_n\in V^*$, $x_n\in X$ and $\sum_n\|f_n\|\|x_n\|<\infty$; the infimum of these sums is the nuclear norm, and the nuclear operators form a Banach space $\mathcal N(V,X)$ in which the finite-rank operators are dense. For a finite-dimensional subspace $E$ of $X$, the \emph{projection constant} $\lambda(E,X)$ is the infimum of the norms of the projections of $X$ onto $E$. By the Lindenstrauss--Tzafriri theorem \cite{LT,KaltonCSP}, a Banach space is Hilbertian if and only if the projection constants of its finite-dimensional subspaces are bounded. A \emph{finite tensor} is a function $\sum_i\varphi_iy_i$ with finitely many scalar functions $\varphi_i$ and vectors $y_i$ of the value space.

\subsection{Sectorial operators and their calculus}
For $0\le\omega<\pi$ let $S_\omega=\{z\in\mathbb C:z=0\text{ or }|\arg z|\le\omega\}$ be the closed sector of half-angle $\omega$; thus $S_0=[0,\infty)$. For $\omega>0$ we write $\Sigma_\omega$ for the interior of $S_\omega$, and $H^\infty_0(\Sigma_\omega)$ for the bounded holomorphic functions on $\Sigma_\omega$ that decay polynomially at $0$ and at $\infty$. We refer to \cite{Haase} for the following notions.

\begin{definition}[Sectorial operators]\label{def:sectorial}
A closed operator $A$ on a Banach space $X$ is \emph{sectorial of angle $\omega\in[0,\pi)$} if its spectrum lies in $S_\omega$ and
\[
 \sup\{\|z(z-A)^{-1}\|:z\notin S_{\omega'}\}<\infty\qquad\text{for every }\omega<\omega'<\pi .
\]
Sectorial operators are assumed to be densely defined unless the contrary is said. The operator is \emph{invertible sectorial} if in addition it has a bounded inverse.
\end{definition}

For an invertible sectorial operator and $0<\theta<1$, the negative power
\[
 A^{-\theta}=\frac{\sin\pi\theta}{\pi}\int_0^\infty t^{-\theta}(t+A)^{-1}\,dt
\]
is bounded and injective, $A^\theta$ is its inverse, with domain $D(A^\theta)=\Ran A^{-\theta}$ and norm $\|A^\theta x\|$, and $A^{-\theta}A^{-(1-\theta)}=A^{-1}$. If $A$ has angle $\omega$, then $A^{1/2}$ has angle $\omega/2<\pi/2$; in particular $\sup_{t>0}\|(I+tA^{1/2})^{-1}\|<\infty$.

\begin{definition}[Imaginary powers and holomorphic calculus]\label{def:calculus}
An invertible sectorial operator $A$ has \emph{bounded imaginary powers} (BIP) if the operators $A^{it}$, $t\in\R$, are bounded and form a strongly continuous group; such a group has at most exponential growth. It has a \emph{bounded $H^\infty$-calculus of angle $\sigma$} if for every $\sigma'>\sigma$ there is a constant $C$ with $\|f(A)\|\le C\sup_{\Sigma_{\sigma'}}|f|$ for all $f\in H^\infty_0(\Sigma_{\sigma'})$. \emph{Angle zero} thus means a bounded calculus on every sector of positive angle.
\end{definition}

Three standard facts will be used repeatedly \cite{Haase,HaaseReal}. A bounded $H^\infty$-calculus implies BIP. If $A$ has BIP, then the fractional domains are complex interpolation spaces,
\begin{equation}\label{eq:BIPinterpolation}
 D(A^\theta)=[X,D(A)]_\theta\qquad(0<\theta<1).
\end{equation}
Without BIP one has only the real-interpolation sandwich
\begin{equation}\label{eq:sandwichgeneral}
 (X,D(A))_{\theta,1}\hookrightarrow D(A^\theta)\hookrightarrow(X,D(A))_{\theta,\infty}\qquad(0<\theta<1).
\end{equation}
On a Hilbert space, a positive self-adjoint operator has a bounded $H^\infty$-calculus of angle zero by the spectral theorem, and these properties are preserved by similarity.

\begin{definition}[Realizers]\label{def:realizer}
Let $j:V\to X$ be a dense embedding. A \emph{square-root realizer} of $V$ is an invertible sectorial operator $A$ on $X$, of angle strictly less than $\pi$, with
\[
 D(A^{1/2})=jV,\qquad \|A^{1/2}jv\|_X\asymp\|v\|_V .
\]
A \emph{full-domain realizer} of $V$ is an invertible sectorial operator $B$ on $X$ with $D(B)=jV$ and $\|Bjv\|_X\asymp\|v\|_V$. We speak of a \emph{sectorial}, \emph{BIP} or \emph{bounded-calculus} realizer according to the property the operator is required to have.
\end{definition}

Thus $A$ is a square-root realizer of $V$ exactly when $B=A^{1/2}$ is a full-domain realizer of angle less than $\pi/2$, and conversely $A=B^2$.

\subsection{Energy triples}
\begin{definition}[Triples and weak operators]\label{def:triple}
A \emph{triple} consists of Banach spaces and dense embeddings
\[
 V\xrightarrow{\ j\ }X\xrightarrow{\ i\ }V_- .
\]
We call $X$ the \emph{pivot}, $V$ the positive and $V_-$ the negative energy space, and usually regard $j$ and $i$ as inclusions. A \emph{weak operator} on the triple is an isomorphism $\mathcal A:V\to V_-$. It gives rise to two unbounded operators: the \emph{weak realization} $A_-$ on $V_-$, with domain $V$, and the \emph{part} $A$ of $\mathcal A$ in $X$, with domain $\{v\in V:\mathcal Av\in X\}$, which we also call the central part. The inverse of the part is $A^{-1}=j\mathcal A^{-1}i$. We say that $\mathcal A$ \emph{recovers the energy space} if $A$ is invertible sectorial and $D(A^{1/2})=V$.
\end{definition}

In the Hilbert triple $V\hookrightarrow H\hookrightarrow V'$ of the introduction, $V_-=V'$ is determined by $V$ and $H$, and $A$ is the operator associated with the form. In general $V_-$ is not a dual space and must be specified.

\subsection{Interpolation and traces}
We use Calder\'on's complex method $[X_0,X_1]_\theta$ and the real method $(X_0,X_1)_{\theta,q}$ of Lions and Peetre \cite{Calderon,LionsPeetre,BL}. An element $x$ of $[X_0,X_1]_\theta$ is a value $x=F(\theta)$ of a bounded continuous function $F$ on the closed strip $0\le\operatorname{Re}z\le1$ with values in $X_0+X_1$, holomorphic in the interior, whose boundary values $t\mapsto F(it)$ and $t\mapsto F(1+it)$ are bounded and continuous in $X_0$ and in $X_1$ respectively. We call such an $F$ a \emph{strip selection} for $x$; the norm of $x$ is the infimum of $\max(\sup_t\|F(it)\|_{X_0},\sup_t\|F(1+it)\|_{X_1})$ over all strip selections.

The real method enters through the trace theorem \cite{LionsPeetre,Amann}: for $1<q<\infty$, every function in $W^{1,q}(0,T;X_0)\cap L^q(0,T;X_1)$ is continuous with values in $(X_0,X_1)_{1-1/q,q}$, and evaluation at any fixed time maps onto this space.

\subsection{Geometry of the value space}
\begin{definition}[UMD]\label{def:umd}
A Banach space $Y$ is \emph{UMD} if for some, equivalently for every, $1<p<\infty$ there is a constant $\beta$ such that
\[
 \Bigl\|\sum_{j=1}^N\varepsilon_jd_j\Bigr\|_{L^p(Y)}\le\beta\Bigl\|\sum_{j=1}^Nd_j\Bigr\|_{L^p(Y)}
\]
for all $Y$-valued martingale difference sequences $(d_j)$ and all signs $\varepsilon_j=\pm1$.
\end{definition}

Equivalently, the Hilbert transform is bounded on $L^p(\R;Y)$ \cite{Burkholder,Bourgain}, and it suffices to test Paley--Walsh martingales \cite{HNVW}. Hilbert spaces and the spaces $L^r(\mu)$, $1<r<\infty$, are UMD; the class is stable under passing to subspaces, quotients, duals and $L^p(\mu;Y)$ with $1<p<\infty$. UMD spaces are superreflexive, so that $\ell^1$, $c_0$, $L^1$ and $L^\infty$ are not UMD; there are superreflexive spaces that are not UMD \cite{Qiu}.

\begin{definition}[Martingale type and cotype~$2$]\label{def:martingale}
A Banach space $Y$ has \emph{martingale type~$2$} if
\[
 \Bigl\|\sum_jd_j\Bigr\|_{L^2(Y)}^2\lesssim\sum_j\|d_j\|_{L^2(Y)}^2
\]
for all finite $Y$-valued martingale difference sequences, the initial term included. It has \emph{martingale cotype~$2$} if the reverse inequality holds.
\end{definition}

By Pisier's theorem \cite{Pisier,HNVW}, martingale type~$2$ is equivalent to the existence of an equivalent norm that is $2$-uniformly smooth, and martingale cotype~$2$ to the existence of an equivalent norm that is $2$-uniformly convex. In particular both properties force superreflexivity, and they are dual to each other on $Y$ and $Y^*$. Martingale type~$2$ implies Rademacher type~$2$ and martingale cotype~$2$ implies Rademacher cotype~$2$; on UMD spaces the martingale and Rademacher notions coincide. By Kwapie\'n's theorem \cite{Kwapien}, a space with type~$2$ and cotype~$2$ is Hilbertian. The spaces $\ell^r$ with $1<r<\infty$ have martingale type~$2$ exactly when $r\ge2$, and martingale cotype~$2$ exactly when $r\le2$.

\subsection{Function spaces on the line}
For a Banach space $Y$ and $1\le p\le\infty$, $L^p(\R;Y)$ is the Bochner space, and $W^{k,p}(\R;Y)$, for an integer $k\ge0$, is the space of functions whose distributional derivatives up to order $k$ belong to $L^p(\R;Y)$. The negative space is defined by derivatives, not by duality:
\[
 W^{-1,p}(\R;Y)=\{f_0+\partial_xf_1:f_0,f_1\in L^p(\R;Y)\},\qquad
 \|f\|_{W^{-1,p}}=\inf\bigl(\|f_0\|_p+\|f_1\|_p\bigr).
\]
With this definition, for every Banach space $Y$ and $1<p<\infty$,
\begin{equation}\label{eq:firstordergreen}
 I+\partial_x:W^{k+1,p}(\R;Y)\to W^{k,p}(\R;Y)\quad\text{is an isomorphism for }k=-1,0,1,
\end{equation}
its inverse being convolution with $e^{-x}\mathbf 1_{x>0}$. We call it the \emph{first-order Green isomorphism}. The same definitions are used on the circle $\T$.

The Besov space $B^s_{p,q}(\R;Y)$, $s\in\R$, is defined by the norm $\|(2^{sk}\|\Delta_kf\|_{L^p})_{k\ge0}\|_{\ell^q}$ for a smooth inhomogeneous dyadic resolution $(\Delta_k)_{k\ge0}$. For every Banach space $Y$ one has $(L^p,W^{2,p})_{s/2,q}=B^s_{p,q}$ for $0<s<2$, and $I+\partial_x$ is an isomorphism of $B^s_{p,q}$ onto $B^{s-1}_{p,q}$ \cite{BL,HM}. No geometric assumption on $Y$ enters any statement of this subsection.

\subsection{Recurring notation}
\begin{center}\small
\begin{tabular}{@{}p{.27\linewidth}p{.68\linewidth}@{}}\toprule
$V\xrightarrow{j}X\xrightarrow{i}V_-$ & a triple: positive energy space, pivot, negative energy space (Definition~\ref{def:triple})\\
$\mathcal A$,\ $A$,\ $A_-$ & a weak operator $V\to V_-$, its part in $X$, and its weak realization on $V_-$\\
$D(A^\theta)$ & fractional domain, normed by $\|A^\theta x\|$\\
$[X_0,X_1]_\theta$,\ $(X_0,X_1)_{\theta,q}$ & complex and real interpolation spaces\\
$a_E$,\ $b_E$,\ $\lambda(E,X)$ & approximation error, norm ratio and projection constant of a finite-dimensional subspace (Section~\ref{sec:balanced})\\
$S=jj^*$,\ $T=i^*i$,\ $M$ & the embedding metrics of a Hilbert triple and the intrinsic outer metric $M=(T^{1/2}ST^{1/2})^{1/2}$ (Section~\ref{sec:hilbertrecognition})\\
$Y$ & the value space of the Sobolev model, an arbitrary complex Banach space\\
$A_a$,\ $\mathcal A_a$ & the operator $I-\partial_x(a\partial_x)$ on $L^p(\R;Y)$ and its weak operator $W^{1,p}\to W^{-1,p}$ (Section~\ref{sec:elliptic})\\
$\phi_a$,\ $U_a$ & the harmonic coordinate, $\phi_a'=1/a$, and the composition $U_av=v\circ\phi_a$, see \eqref{eq:coordinate}\\
$\mathcal E_{p,q}(Y)$,\ $\mathcal E$ & the weak energy class $W^{1,q}(0,T;W^{-1,p})\cap L^q(0,T;W^{1,p})$, and $\mathcal E=\mathcal E_{2,2}(Y)$ (Section~\ref{sec:trace})\\
$S_a(t,s)$ & the evolution family of $u_t+u-\partial_x(a(t,x)u_x)=0$ (Section~\ref{sec:weakpde})\\
$\|\cdot\|_{q,p}$ & the norm of $L^q_tL^p_x(Y)$ (Section~\ref{sec:parabolic})\\\bottomrule
\end{tabular}
\end{center}

\section{Krein--Lions: realization of a prescribed domain}\label{sec:realize}
\emph{Which dense inclusions $V\hookrightarrow X$ are square-root domains?} In a Hilbert space, all of them (Theorem~\ref{cl:realize}).
If both $V$ and $X$ are Hilbertian (for example a Hilbert space with an equivalent non-inner-product norm), equivalent Hilbert norms and \eqref{eq:hilbert} give a realization similar to a positive self-adjoint operator. Does UMD suffice? The following two examples show why the question concerns the inclusion, not just the ambient space.

\begin{example}[The inclusion matters, not only the space]\label{ex:l4}
For $X=\ell^4$, let $V=\{x:(2^nx_n)\in\ell^4\}$ with norm $\|(2^nx_n)\|_4$. Then $Ae_n=4^ne_n$ realizes $V$ exactly, including the norm. More generally, positive diagonal weights on unconditional block sums yield such realizations, even without UMD. In contrast, $\ell^2\hookrightarrow\ell^4$ cannot be the square-root domain of an invertible sectorial operator: $A^{1/2}:D(A^{1/2})\to X$ would be an isomorphism, but the two spaces are not isomorphic.
\end{example}

The inclusion $\ell^2\hookrightarrow\ell^4$ is excluded by the isomorphism type of the domain. The following theorem excludes even dense \emph{self-copies}, which are isometric to $X$. Recall from Definition~\ref{def:realizer} that a sectorial square-root realizer is an invertible sectorial operator of angle less than $\pi$ with the prescribed square-root domain and an equivalent graph norm.

\begin{theorem}[Universal realization characterizes Hilbert space]\label{thm:universal}
Let $X$ be a separable complex Banach space. The following are equivalent:
\begin{enumerate}
\item $X$ is Hilbertian.
\item Every nuclear injective dense-range operator $J:X\to X$, with $JX$ carrying the transported norm, has a sectorial square-root realizer.
\item Every such embedding has an angle-zero bounded-calculus square-root realizer.
\end{enumerate}
If $X$ is not Hilbertian, the nuclear operators that are injective, have dense range and whose transported ranges are not even domains of $C_0$-semigroup generators contain a residual subset of the nuclear operator space.
\end{theorem}

\subsection{The balanced resolvent obstruction}\label{sec:balanced}
The proof rests on one estimate, which we isolate because it is the geometric reason why the unrestricted theorem fails. Let $j:V\to X$ be a dense embedding, regarded as an inclusion. For a finite-dimensional $E\subset V$ set
\begin{align*}
 a_E&=\inf_{S:V\to E}\norm{j-S}_{V\to X},\\ b_E&=\norm{I:E_X\to E_V},\\
 \lambda(E,X)&=\inf_{P^2=P,\,PX=E}\norm{P}.
\end{align*}
Thus $a_E$ measures how well the inclusion is approximated by operators with values in $E$, $b_E$ compares the two norms on $E$, and $\lambda(E,X)$ is the projection constant of $E$ in $X$.

\begin{lemma}[Balanced resolvent obstruction]\label{lem:balanced}
Let $j:V\to X$ be a dense embedding and suppose that $V=\Dom(B)$, with equivalent graph norm, for an invertible operator $B$ on $X$ satisfying the uniform resolvent bound
\[\sup_{t>0}\norm{(I+tB)^{-1}}<\infty.\]
Then there are constants $c>0$ and $C<\infty$ such that $\lambda(E,X)\le C$ for every finite-dimensional subspace $E\subset V$ with $a_Eb_E\le c$.
\end{lemma}
\begin{proof}
Write $R_t=(I+tB)^{-1}$. The estimates $\norm{R_t}_{X\to V}\lesssim t^{-1}$ and $\norm{(R_t-I)|_E}\lesssim tb_E$ follow from the domain norm and the resolvent identity. Set $t=\sqrt{a_E/b_E}$ and choose $S$ with error at most $2a_E$. The map $T=SR_t$ takes values in $E$, and
\[
 \norm{T-R_t}+\norm{(T-I)|_E}\lesssim\sqrt{a_Eb_E}.
\]
When $a_Eb_E$ is small, $(T|_E)^{-1}T$ is a uniformly bounded projection onto $E$. If $a_E=0$, density implies $E=X$; this case has projection constant one.
\end{proof}

\begin{remark}[Which operators the lemma covers]\label{rem:balanced-scope}
The principal square root $B=A^{1/2}$ of a sectorial square-root realizer of $V$ satisfies the hypothesis of Lemma~\ref{lem:balanced}. So does $B=\omega-G$ when $G$ generates a $C_0$-semigroup, $D(G)=V$, and $\omega$ is sufficiently large, by the Laplace transform formula for the resolvent. Consequently, if there are finite-dimensional subspaces $E_n\subset V$ with
\[
 a_{E_n}b_{E_n}\to0\qquad\text{and}\qquad\lambda(E_n,X)\to\infty,
\]
then $V$ is neither a square-root domain of a sectorial operator nor the domain of a $C_0$-semigroup generator.
\end{remark}

\begin{proof}[Proof of Theorem~\ref{thm:universal}]
\pstep{Step 1: Hilbertian spaces} If $X$ is Hilbertian, then so is $JX$, and after passing to equivalent Hilbert norms \eqref{eq:hilbert} gives a positive self-adjoint realizer, which has a bounded $H^\infty$-calculus of angle zero. Thus (1) implies (3), and (3) implies (2) trivially. It remains to prove the residual assertion for non-Hilbertian $X$; it shows in particular that (2) implies (1).

\pstep{Step 2: the product $a_Eb_E$ for a nuclear operator}
For a nuclear operator $J$ and a finite-dimensional subspace $F\subset X$ with a bounded projection $P_F$ onto $F$, put $\mu(J,F)=\inf_{x\in F,\norm{x}=1}\norm{Jx}$. If $J$ is injective, with $V=JX$, then $E=JF$ satisfies
\[
 a_Eb_E\le \norm{J(I-P_F)}/\mu(J,F).
\]

\pstep{Step 3: open sets}
For each positive integer $k$, let $\mathcal U_k$ be the set of nuclear operators $J$ for which there exist $F$ and $P_F$ as in Step~2 with $\mu(J,F)>0$, $\norm{J(I-P_F)}/\mu(J,F)<2^{-k}$ and $\lambda(JF,X)>k$. Each $\mathcal U_k$ is open in the nuclear norm. For openness of the last condition, fix a projection onto $JF$ and carry $JF$ to $J'F$ by an automorphism tending to the identity as $J'\to J$.

\pstep{Step 4: density}
The sets $\mathcal U_k$ are dense if $X$ is non-Hilbertian. Approximate any nuclear operator by a finite-rank $J_0$, with range $E_0$ and projection $P_0$. Its complementary space $\ker P_0$ is still non-Hilbertian, so the local Lindenstrauss--Tzafriri theorem \cite{LT,KaltonCSP} gives a finite-dimensional $G\subset\ker P_0$ with arbitrarily large projection constant in $\ker P_0$. Restricting a projection onto $E_0\oplus G$ and composing with $I-P_0$ shows that $\lambda(E_0\oplus G,X)>k$ is possible. Add a sufficiently small finite-rank map into $G$ from an equally dimensional subspace of $\ker J_0$, annihilating a fixed complement of that kernel. The resulting $J_1$ has range $E_0\oplus G$; on a finite-dimensional complement of its kernel it is bijective onto its range. With $F$ this complement and $P_F$ the projection onto it along the kernel, the ratio $\norm{J_1(I-P_F)}/\mu(J_1,F)$ is zero, so $J_1\in\mathcal U_k$; and the nuclear perturbation is arbitrarily small.

\pstep{Step 5: injectivity and dense range}
The injective operators with dense range contain a residual class. Choose a countable dense family $(x_i)$ in $X$ and a countable total family $(f_i)$ in $X^*$. The conditions $\operatorname{dist}(x_i,JX)<1/l$ and $\operatorname{dist}(f_i,J^*X^*)<1/l$ are open, since strict inequalities have fixed witnesses. They are dense by finite-rank approximation and arbitrarily small rank-one corrections. For a finite-rank $J_0$, the first correction maps a vector in $\ker J_0$ to a nonzero multiple of $x_i$; for the second use $J_1=J_0+\eta y\otimes f_i$ with $y\notin\Ran J_0$, so a functional annihilating $\Ran J_0$ and nonzero on $y$ gives $f_i\in\Ran J_1^*$. Intersect over $i,l$ and with the preceding open dense sets. Baire's theorem applies to the complete nuclear norm space. 

\pstep{Step 6: conclusion} Let $J$ belong to the resulting residual set. For every $k$ there is a subspace $E=JF$ of $V=JX$ with $a_Eb_E<2^{-k}$, by Step~2, and $\lambda(E,X)>k$. By Lemma~\ref{lem:balanced} and Remark~\ref{rem:balanced-scope}, $JX$ is neither a square-root domain of a sectorial operator nor the domain of a $C_0$-semigroup generator. This proves the residual assertion and all equivalences.
\end{proof}

\subsection{An explicit example on $\ell^4$}
The universal theorem is stronger than an obstruction based on isomorphism of the spaces. Here is an explicit example on an elementary UMD space.
\begin{proposition}[A non-realizable self-copy of $\ell^4$]\label{prop:walshcopy}
There is a nuclear injective dense-range $J:\ell^4\to\ell^4$ for which $J\ell^4$, with its transported norm, is not even the domain of a $C_0$-semigroup generator. Thus the obstruction in Theorem~\ref{thm:universal} occurs on an elementary UMD space, and is not a consequence of failure of reflexivity or unconditionality.
\end{proposition}
\begin{proof}
\pstep{Step 1: a badly complemented subspace of $L^4(G_n)$} Let $G_n=(\mathbb Z/2\mathbb Z)^n\times(\mathbb Z/2\mathbb Z)^n$, $N_n=4^n$, and $X_n=L^4(G_n)$ with normalized counting measure. The $\ell^4$ sum of these spaces is isometric to $\ell^4$. On the dual group define the Walsh multiplier $M_n$ with symbol $q(\xi,\zeta)=(-1)^{\xi\cdot\zeta}$. The Fourier transform of the function $q$ on $G_n$ is $N_n^{-1/2}q$ (sum first in one variable). Hence $M_nq=N_n^{1/2}\mathbf1_{\{0\}}$ and $\norm{M_n}\ge N_n^{1/4}$. The multiplier $P_n=(I+M_n)/2$ is a projection onto the span $E_n^0$ of the characters with positive sign. Averaging any projection onto $E_n^0$ over translations of $G_n$ gives $P_n$: the averaged operator commutes with every translation, is the identity on $E_n^0$, and has range there. Thus
\[
 \lambda(E_n^0,X_n)=\norm{P_n}\ge (N_n^{1/4}-1)/2.
\]
\pstep{Step 2: the nuclear operator} Set $\delta_n=2^{-n}/(1+\norm{I-P_n})$ and $J_n=t_n(P_n+\delta_n(I-P_n))$. Choose the positive $t_n$ recursively so that $\norm{J_n}_{\rm nuc}\le2^{-n}$, $t_n\norm{J_i^{-1}}\le1$ for $i<n$, and $\norm{J_n}\le2^{-n}t_i$ for $i<n$. These are finitely many upper bounds at each step. The direct sum $J=\bigoplus J_n$ is nuclear, injective, and contains all finite-block vectors in its range.

\pstep{Step 3: the two-norm product} Put $V=JX$ and $E_n=(\bigoplus_{i<n}X_i)\oplus E_n^0$. On $E_n$ the norm of $J^{-1}$ is at most $t_n^{-1}$. On the unit ball of $V$, truncation to earlier blocks and $P_n$ in block $n$ approximates the inclusion with error at most $2^{1-n}t_n$. Thus the product $a_{E_n}b_{E_n}$ of Lemma~\ref{lem:balanced} tends to zero. But restricting any projection onto $E_n$ to block $n$ and projecting its output back to that block gives $\lambda(E_n,X)\ge\lambda(E_n^0,X_n)\to\infty$. By Lemma~\ref{lem:balanced} and Remark~\ref{rem:balanced-scope}, $V$ is not the domain of a $C_0$-semigroup generator.
\end{proof}

\subsection{One inclusion at a time}
Theorem~\ref{thm:universal} is a statement about all nuclear self-copies of $X$ at once. It does not decide whether one given inclusion is a square-root domain. Appendix~\ref{sec:realizationappendix} contains what we know about this individual problem. Proposition~\ref{prop:anchor} gives an exact test in terms of a family of resolvent candidates anchored at one isomorphism. Compact realizability requires the bounded compact approximation property of the pivot, and for approximable embeddings the bounded approximation property (Proposition~\ref{prop:compactapprox}, Theorem~\ref{thm:conditionalretract}). In the other direction, compatible finite-dimensional projections with uniformly stable finite-section realizers reconstruct a realizer by compactness, without exact agreement between the sections (Proposition~\ref{prop:finitesections}). An intrinsic criterion in terms of the two norms alone remains open (Problem~\ref{prob:recognition}).

\subsection{A second obstruction: derivatives of the interpolation scale}
A bounded-imaginary-power realization of $V\hookrightarrow X$ produces, at each interior complex parameter $\theta$, a controlled analytic selection $F(z)=e^{(z-\theta)^2}B^{\theta-z}x$, where $D(B)=V$. Its derivative at $\theta$ is linear in $x$, namely $-(\log B)x$. The derivative of a general interpolation selection need not admit such a bounded linear representative modulo the interpolated space. Theorem~\ref{thm:generic-derivation} in Appendix~\ref{sec:generic-derivation} establishes that, for independently prescribed separable infinite-dimensional $X,V$, universal splitting of the derivation for nuclear dense embeddings, even at a single embedding-dependent interior parameter, is equivalent to both spaces being Hilbertian. Otherwise nonsplitting at every interior parameter holds on a residual class in nuclear norm. This is logically independent of Theorem~\ref{thm:universal}; neither claims that splitting characterizes realization for one arbitrary couple.

\section{Kato: recovery in a prescribed energy triple}\label{sec:paired}
Realization asks whether \emph{some} operator has square-root domain $V$. Recovery starts from a \emph{given} weak operator $\mathcal A:V\to V_-$ on a triple (Definition~\ref{def:triple}) and asks whether its part $A$ in $X$ satisfies $D(A^{1/2})=V$. In a Hilbert space this is the hypothesis of Theorem~\ref{cl:kato}. We show that the conclusion of that theorem is a cancellation identity valid in every Banach space (Theorem~\ref{thm:paired}), and that recovery is equivalent to a norm identity on the negative level (Theorem~\ref{thm:twolevel}). Neither the interpolation midpoint of the triple nor an excellent functional calculus of $A$ decides recovery (Examples~\ref{ex:wrongscale} and~\ref{ex:nocentral}, Section~\ref{sec:badkato}).

\subsection{Weak inversion before recovery}
The Banach substitute for the Hilbert weak inversion argument is the classical inf--sup principle. Let $V,W$ be Banach spaces with $W$ reflexive, and let $\mathfrak a:V\times W\to\mathbb C$ be bounded bilinear. If
\[
 \inf_{\|v\|=1}\sup_{\|w\|=1}|\mathfrak a(v,w)|>0,
 \qquad \inf_{\|w\|=1}\sup_{\|v\|=1}|\mathfrak a(v,w)|>0,
\]
then $\mathcal A:V\to W^*$ is an isomorphism. The first condition makes its range closed and the second says that its annihilator in $W^{**}=W$ is zero. The same conclusion holds with the second condition weakened to separation of nonzero $w$. In a Hilbert space coercivity gives both inequalities by testing with the vector itself. The Banach formulation requires no Riesz identification, and no UMD assumption, but neither reflexivity nor UMD alone supplies the inf--sup bounds for an arbitrary form. This is the weak-inversion input to the next result, rather than a new version of Lax--Milgram claiming automatic solvability.

\subsection{Paired form recovery}
The Hilbert representation \eqref{eq:katohistory} depends on two compatible half-power domains. The Banach analogue is a cancellation identity for bounded inverses; it does not require a Hilbert inner product.
\begin{theorem}[Cancellation]\label{thm:paired}
Suppose $L_i:E_i\to X$, $R_i:X\to E_i$ are bounded injective maps with dense ranges, $i=1,2$, and $L_1R_1=L_2R_2$. Then the following are equivalent:
\begin{enumerate}
 \item $\Ran L_1=\Ran L_2$;
 \item $\Ran R_1^*=\Ran R_2^*$;
 \item $\Ran L_1\subseteq\Ran L_2$ and $\Ran R_1^*\subseteq\Ran R_2^*$;
 \item $\Ran L_2\subseteq\Ran L_1$ and $\Ran R_2^*\subseteq\Ran R_1^*$.
\end{enumerate}
In any of these cases there is a unique isomorphism $U:E_1\to E_2$ with $L_1=L_2U$ and $R_2=UR_1$.
\end{theorem}

\begin{proof}
The first inclusion of the third condition gives $L_1=L_2U$ by the closed graph theorem. The second gives $R_1^*=R_2^*Q$, where $Q:E_1^*\to E_2^*$ is bounded. Hence $\norm{R_1x}\le\norm{Q}\norm{R_2x}$, and $R_1=VR_2$ for a bounded map $V:E_2\to E_1$ by density. This avoids any identification with a bidual. The common product gives $L_2UVR_2=L_2R_2$, hence $UV=I$ and, by injectivity of $U$, $VU=I$. Reversing the labels handles the fourth condition. Equality of the left ranges yields an isomorphism $U$ by closed graph and cancellation; equality of the right adjoint ranges yields an isomorphism $V$ by the two norm comparisons and density, then cancellation gives equality of the left ranges. Uniqueness is immediate.
\end{proof}
\begin{corollary}[Paired fractional recovery]\label{cor:paired}
Let $A$ be invertible sectorial and suppose $A^{-1}=jk$ with bounded dense injections $j:E\to X$, $k:X\to E$. For $0<\theta<1$,
\begin{equation}\label{eq:paired}
 \Dom(A^\theta)=jE
 \quad\Longleftrightarrow\quad
 \Ran (A^{-(1-\theta)})^*=k^*E^*.
\end{equation}
The two corresponding same-direction inclusions already suffice; so do their simultaneous reversals. The equalities have equivalent transported norms. If $A^*$ is densely defined, the right-hand range is $\Dom((A^*)^{1-\theta})$.
\end{corollary}
\begin{proof}
Apply Theorem~\ref{thm:paired} to $L_1=A^{-\theta}$, $R_1=A^{-(1-\theta)}$, $L_2=j$, $R_2=k$.
\end{proof}

For a paired reflexive energy triple, this gives the Banach form representation.
\begin{corollary}[Banach Kato--Lions representation]\label{cor:form}
Let $X,W$ be reflexive, with dense continuous injections $j:V\to X$ and $j_d:W\to X^*$. Suppose the bounded bilinear form $\mathfrak a:V\times W\to\mathbb C$ defines an isomorphism $\mathcal A:V\to W^*$. Let $i=j_d^*|_X$ under the canonical embedding of $X$ in $X^{**}$ and suppose that the part $A$ of $\mathcal A$ in $X$, for the triple $V\xrightarrow{j}X\xrightarrow{i}W^*$ (Definition~\ref{def:triple}), is sectorial. Then
\[
 \Dom(A^{1/2})=jV\quad\Longleftrightarrow\quad
 \Dom((A^*)^{1/2})=j_d W.
\]
The two same-direction inclusions or their simultaneous reversals suffice. Under these equivalent conditions,
\begin{equation}\label{eq:formrep}
 \mathfrak a(v,w)=\langle A^{1/2}jv,(A^*)^{1/2}j_dw\rangle,
 \qquad v\in V,\ w\in W.
\end{equation}
\end{corollary}

\begin{proof}
The map $i:X\to W^*$ is injective by density of $j_d W$ and has dense range by injectivity of $j_d$ and reflexivity of $W$. For $k=\mathcal A^{-1}i$, $k^*V^*=i^*W^{**}=j_dW$. Apply Corollary~\ref{cor:paired}; on reflexive $X$ the adjoint is densely defined. For $jv\in\Dom(A)$, the definition of the part gives $\mathfrak a(v,w)=\langle Ajv,j_dw\rangle$, equal to the right side of \eqref{eq:formrep} by the fractional-power product and adjoint identities. The domain $\Dom(A)$ is a core for $A^{1/2}$ (use $n(n+A)^{-1}$). Both sides are bounded on $V\times W$, so the formula extends by density.
\end{proof}
\begin{remark}\label{rem:katolions}
For a Hilbert space with the conjugate test space, Corollary~\ref{cor:form} is Theorem~\ref{cl:kato}: identifying one of the half-power domains with the form domain identifies the other. The hypotheses assert weak invertibility and sectoriality, not that every Banach form has these properties.
\end{remark}

\subsection{The two levels of the same weak operator}
Let $\mathcal A:V\to V_-$ be a weak operator on a triple $V\xrightarrow{j}X\xrightarrow{i}V_-$, with weak realization $A_-$ on $V_-$ and part $A$ in $X$ (Definition~\ref{def:triple}); recall that $A^{-1}=j\mathcal A^{-1}i$. The next theorem says that recovery on the central level means that $V_-$ is the negative half-power space of $A$. In that case there are isomorphisms $Q:X\to V$ and $J:V_-\to X$ for which the square
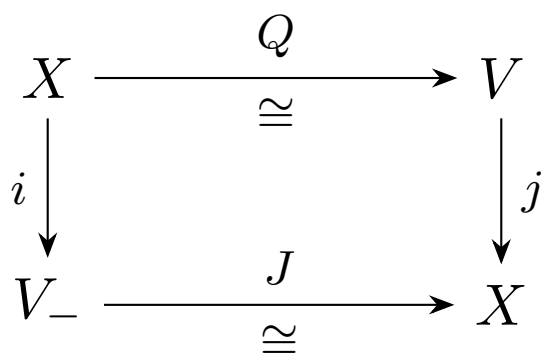
\[
\begin{tikzpicture}[baseline=(current bounding box.center),>=Stealth]
 \node (X1) at (0,1.5) {$X$};
 \node (V) at (3,1.5) {$V$};
 \node (Vm) at (0,0) {$V_-$};
 \node (X2) at (3,0) {$X$};
 \draw[->] (X1) -- node[above] {\footnotesize$Q$} node[below] {\footnotesize$\cong$} (V);
 \draw[->] (Vm) -- node[above] {\footnotesize$J$} node[below] {\footnotesize$\cong$} (X2);
 \draw[->] (X1) -- node[left] {\footnotesize$i$} (Vm);
 \draw[->] (V) -- node[right] {\footnotesize$j$} (X2);
\end{tikzpicture}
\]
commutes, both composites being $A^{-1/2}$: the inverse square root moves each level of the triple isomorphically onto the next.
\begin{theorem}[The two levels of a weak operator]\label{thm:twolevel}
Suppose $A$ is invertible sectorial.
\begin{enumerate}
\item If $A_-$ is also invertible sectorial, then for $0<\theta<1$,
\begin{align*}
 D(A^\theta)\hookrightarrow V&\iff X\hookrightarrow D(A_-^{1-\theta}),\\
 V\hookrightarrow D(A^\theta)&\iff D(A_-^{1-\theta})\hookrightarrow X.
\end{align*}
In particular $D(A^{1/2})=V$ if and only if $D(A_-^{1/2})=X$.
\item Without assuming sectoriality of $A_-$ beforehand,
\begin{equation}\label{eq:negativehalf}
 D(A^{1/2})=V\iff \|x\|_{V_-}\asymp\|A^{-1/2}x\|_X\quad(x\in X).
\end{equation}
Under these conditions $A_-$ is similar to $A$ via the extension $J:V_-\to X$ of $A^{-1/2}$. In particular $V_-$ is the negative half-power completion of $X$.
\item If $[V_-,V]_{1/2}=X$ and $A$ has BIP, recovery $D(A^{1/2})=V$ is equivalent to $A_-$ being sectorial with BIP. Sufficiency holds even without assuming BIP for $A$ beforehand.
\end{enumerate}
\end{theorem}
\begin{proof}
For (1), the resolvents and negative powers agree on $X$, so as subspaces of $V_-$,
\[
 D(A^\theta)=A_-^{-\theta}X,\qquad V=A_-^{-\theta}D(A_-^{1-\theta}).
\]
Cancel the injective map $A_-^{-\theta}$. The domain norms yield the continuous inclusions by closed graph.

For (2), write $F=A^{-1/2}$ and $k=\mathcal A^{-1}i$, so $F^2=jk$. If $\operatorname{Ran}F=jV$, the map $Q=j^{-1}F:X\to V$ is an isomorphism; cancellation of $j$ gives $k=QF$. Since $\mathcal A$ is an isomorphism, this proves the right side of \eqref{eq:negativehalf}. Conversely that norm equivalence and density of the two ranges give an isomorphism $Q$ with $k=QF$; $F^2=jQF$ then implies $F=jQ$. The extension $J$ is an isomorphism by density and the norm equivalence. In terms of the original embeddings, $Ji=F=jQ$, so $JijV=FjV=F^2X=D(A)$. The identity $k=QF$ gives $J\mathcal A QF=Ji=F$; cancel the dense range of $F$ to obtain $J\mathcal A Q=I_X$. Also $AJijQ=AF^2=I_X$. Thus $JA_-=AJ$ including domains. This proves the similarity and transfers the calculus.

In (3), if $A_-$ has BIP, the fractional-domain interpolation theorem \cite{Haase} gives $D(A_-^{1/2})=[V_-,V]_{1/2}=X$. The central part is automatically sectorial and similar to $A_-$ via $A_-^{-1/2}$, which maps $V_-$ isomorphically onto its half-domain $X$; its domain is $D(A_-^{3/2})$. Its negative half-power has range $D(A_-)=V$. The converse follows from (2). In this case $[V_-,V]_{1/2}=X$ also follows directly from recovery and central BIP by transporting the couple with $J$.
\end{proof}
\begin{remark}[The two levels are different]\label{rem:twolevels}
The distinction between the two levels is substantive: BIP on $X$ alone does not necessarily preserve a prescribed energy scale. Under recovery, the same similarity also gives
\[
 (V_-,V)_{1/2,2}=X\iff (X,D(A))_{1/2,2}=D(A^{1/2}).
\]
This is why the real interpolation trace cannot be replaced automatically by a half-domain.
\end{remark}

\subsection{The midpoint does not choose the operator}
Theorem~\ref{thm:twolevel} separates an intrinsic property of a triple from recovery by a specified weak operator. The following two examples show that neither a good weak operator nor the correct midpoint settles recovery.

\begin{example}[A wrongly prescribed Hilbert scale]\label{ex:wrongscale}
On $H=\ell^2$, put $De_n=2^ne_n$ and let $H_s$ denote the scale with norm $\|D^s\cdot\|_2$, completed for negative $s$. For $0<\alpha<2$, the triple $H_\alpha\hookrightarrow H\hookrightarrow H_{\alpha-2}$ admits the isomorphism $D^2:H_\alpha\to H_{\alpha-2}$ with positive self-adjoint central part. But $D((D^2)^{1/2})=H_1$, and the complex midpoint is $H_{\alpha-1}$, not $H$ unless $\alpha=1$. Even Hilbertianity does not repair an incorrectly prescribed scale.
\end{example}

\begin{example}[The exact midpoint, but no central realizer]\label{ex:nocentral}
There is also a triple with the exact complex midpoint and an isomorphism of energy levels but no central sectorial realizer. With $w_n=n$, use
\[
 V=\ell^2(w)\oplus_2\ell^4(w),\quad X=\ell^{8/3}\oplus_2\ell^{8/3},\quad
 V_-=\ell^4(w^{-1})\oplus_2\ell^2(w^{-1}),
\]
where $\|x\|_{\ell^r(w)}=\|wx\|_r$. H\"older's inequality gives the dense embeddings (use $w^{-1}\in\ell^8$); weighted complex interpolation gives $[V_-,V]_{1/2}=X$. All spaces are UMD and $(u,v)\mapsto(w^2v,w^2u)$ is an isometric isomorphism $V\to V_-$. However, $V$ has optimal cotype $4$ and $X$ optimal cotype $8/3$, so $V\not\simeq X$. Hence no invertible sectorial central operator can have half-domain $V$. The displayed weak isomorphism itself has both positive and negative eigenvalues. This example is not a sectorial counterexample to Theorem~\ref{thm:twolevel}.
\end{example}

\section{Compatible triples and their recognition}\label{sec:compatibletriples}
In the previous section the weak operator was given. Now only the three spaces are given, and we ask whether \emph{some} weak operator recovers the energy space. For the Hilbert triple $V\hookrightarrow H\hookrightarrow V'$ this is always so, by Theorem~\ref{cl:realize}; but there the negative norm is not prescribed independently. We reduce the question to the realization of a single embedded couple (Theorem~\ref{thm:compatible}), derive necessary conditions that involve only the norms (Theorem~\ref{thm:balance}), and answer the question completely for Hilbert triples and generators with bounded imaginary powers (Theorem~\ref{thm:congruence}).

\subsection{Compatibility of an entire prescribed triple}\label{sec:compatible}
The classical Hilbert construction starts with one positive embedding and determines the negative energy norm by duality. In applications, however, both energy spaces may be prescribed independently: the positive norm describes admissible spatial derivatives, and the negative norm describes the forcing. Even if each embedding separately admits a good generator, the two generators need not describe the same equation.

\begin{definition}[Compatible triples]\label{def:compatible}
A triple $V\xrightarrow{j}X\xrightarrow{i}V_-$ is \emph{compatible} if there is an isomorphism $\mathcal A:V\to V_-$ whose central part $A$ is invertible sectorial and satisfies $D(A^{1/2})=jV$, with equivalent energy and graph norms. Such an operator $A$ is called a \emph{compatible generator}. No imaginary-power assumption is included in this definition. We speak of \emph{BIP compatibility} when $A$ can be chosen with bounded imaginary powers, and of \emph{sectorial compatibility} to stress that it need not.
\end{definition}

\begin{theorem}[Compatible triples]\label{thm:compatible}
For a dense continuous Banach triple, the following conditions are equivalent:
\begin{enumerate}
\item The triple is compatible.
\item There is an isomorphism of embedded couples
\[
 J:(V_-,iX)\longrightarrow (X,jV)
\]
such that $B=(Ji)^{-1}$ is sectorial of angle strictly smaller than $\pi/2$ on $X$.
\end{enumerate}
Under the second condition one may take $A=B^2$ and $\mathcal A=J^{-1}Bj$; the negative realization is similar to $A$.

If $[V_-,ijV]_{1/2}=iX$, compatible generation with bounded imaginary powers is equivalent to the existence of an invertible sectorial BIP operator $L$ on $V_-$ with $D(L)=ijV$. The same equivalence holds for bounded holomorphic calculus with a prescribed admissible angle. In particular, if $V$ and $V_-$ are Hilbertian, the intrinsic complex midpoint identity is necessary and sufficient for compatible BIP generation.
\end{theorem}
\begin{proof}
\pstep{(1) implies (2)} Suppose the triple is compatible. By Theorem~\ref{thm:twolevel}, $A^{-1/2}$ extends through $i$ to an isomorphism $J:V_-\to X$. Since $Ji=A^{-1/2}$ maps $X$ isomorphically onto $jV$ with its energy norm, $J$ is an isomorphism of the indicated couples, and $B=A^{1/2}$ has angle less than $\pi/2$.

\pstep{(2) implies (1)} Conversely, $Ji$ is bounded, injective and has dense range $jV$. Its inverse $B:jV\to X$ is closed and invertible. By the fractional-power calculus, $A=B^2$ is invertible sectorial and $A^{1/2}=B$. The map $\mathcal A=J^{-1}Bj$ is an isomorphism. For $v\in V$ and $y\in X$,
\[
 \mathcal Av=iy\iff Bjv=B^{-1}y
 \iff jv\in D(B^2),\quad B^2jv=y.
\]
Thus its central part is exactly $A$, and the negative realization is $J^{-1}AJ$ by Theorem~\ref{thm:twolevel}.

\pstep{The midpoint assertion} A compatible central operator with bounded imaginary powers gives the required negative operator by similarity and also the midpoint identity by fractional-domain interpolation. Conversely, let $L$ be a full-domain BIP realizer on $V_-$. The assumed midpoint identity identifies $D(L^{1/2})$ with $iX$. The part of $L$ in $D(L^{1/2})$ is similar to $L$ via the isomorphism $L^{-1/2}:V_-\to D(L^{1/2})$: its domain is $D(L^{3/2})$. Its negative half-power has range $L^{-1/2}D(L^{1/2})=D(L)=ijV$. Transporting by $i$ gives the central part on $X$ of $\mathcal A v=Lijv$, with $D(A^{1/2})=jV$. Similarity preserves BIP and the calculus angle; bounded holomorphic calculus implies BIP, giving the parallel assertion.

\pstep{Hilbertian outer spaces} If the outer spaces are Hilbertian, choose equivalent Hilbert norms on them. Theorem~\ref{cl:realize} for the composite embedding supplies a positive self-adjoint full-domain realizer (the positive square root of the operator in \eqref{eq:hilbert}). The midpoint then supplies the prescribed pivot, which is itself Hilbertian. Necessity is the interpolation identity already proved.
\end{proof}
The theorem reduces realization of the triple to realization of one embedded couple, when the midpoint is prescribed. It does not recognize that endpoint couple directly from its norms.

\begin{example}[UMD outer spaces and the exact midpoint do not suffice]\label{ex:walshtriple}
Take the nonrealizable nuclear dense self-copy $V=J_*\ell^4$ from Proposition~\ref{prop:walshcopy} in $V_-=\ell^4$, and set $X=[V_-,V]_{1/2}$. The outer spaces are isomorphic UMD spaces, and the intrinsic midpoint holds by construction. Nevertheless the triple has no compatible BIP generator, since the composite embedding is not even a semigroup generator domain.
\end{example}

The distinction between sectorial and BIP compatibility must be retained throughout: Corollary~\ref{cor:sectorial-not-midpoint} below gives a compatible Hilbert triple without the midpoint identity.

\subsection{Necessary conditions: moments, $s$-numbers and entropy}\label{sec:balance}
For the classical energy triple, both embeddings are represented by the same inverse square root and the composite embedding by its square. This is a useful intrinsic test even if no Riesz map is available. We use $s_n$ for any normalized additive, multiplicative $s$-number scale (e.g. approximation, Gelfand, Kolmogorov or Weyl numbers) and $e_n$ for dyadic entropy numbers. Thus $e_n(U)$ is the infimum of the radii of coverings of the image of the unit ball by at most $2^{n-1}$ balls. We use the standard ideal, sum and product inequalities for these quantities \cite{CarlStephani}.

\begin{theorem}[Moment and entropy balance]\label{thm:balance}
Let $V\xrightarrow{j}X\xrightarrow{i}V_-$ be a compatible Banach triple. Then
\begin{align}
 \norm{jv}_X^2&\lesssim\norm v_V\norm{ijv}_{V_-} &&(v\in V),\label{eq:moment-primal}\\
 \norm{i^*\varphi}_{X^*}^2&\lesssim\norm\varphi_{V_-^*}\norm{(ij)^*\varphi}_{V^*} &&(\varphi\in V_-^*).\label{eq:moment-dual}
\end{align}
For each of the above $s$-number scales, and also for dyadic entropy numbers, write $b_n=s_n$ or $b_n=e_n$. Then
\begin{equation}\label{eq:balance-numbers}
 b_n(i)\asymp b_n(j),\qquad b_{2n-1}(ij)\lesssim b_n(j)^2\lesssim b_n(ij)\quad(n\ge1).
\end{equation}
In particular $j$, $i$ and $ij$ are either all compact or all noncompact. There are no reflexivity or approximation-property assumptions. The comparison constants are independent of $n$ and of the tested vectors.
\end{theorem}
\begin{proof}
\pstep{Step 1: reduction to $F=A^{-1/2}$ and $C=A^{-1}$} Put $F=A^{-1/2}$, $C=A^{-1}=F^2$. By Theorem~\ref{thm:twolevel} there are isomorphisms $Q:X\to V$ and $J:V_-\to X$ such that
\[
 F=jQ=Ji,\qquad C=J(ij)Q.
\]
It follows by the ideal property that the individual embeddings have comparable numbers, and that $b_n(ij)\asymp b_n(C)$. The product inequality $b_{2n-1}(F^2)\le b_n(F)^2$ gives one direction.

\pstep{Step 2: splitting the half power} All the remaining estimates follow from a single integral. The bounded operator $C$ is sectorial (possibly with zero in its spectrum). For $t>0$, $t\|(t+C)^{-1}\|$ is uniformly bounded, as follows by writing $(t+C)^{-1}=t^{-1}A(t^{-1}+A)^{-1}$. The negative half-power formula for $A$, with the substitution $s=1/t$, gives
\[
 F=\frac1\pi\int_0^\infty t^{-1/2}C(t+C)^{-1}\,dt.
\]
The integral converges in norm at zero and infinity. Split it at $\varepsilon>0$ as $F=E_\varepsilon+CG_\varepsilon$. Then $E_\varepsilon,G_\varepsilon$ commute with $C$, and
\[
 \norm{E_\varepsilon}\lesssim\sqrt\varepsilon,
 \qquad \norm{G_\varepsilon}\lesssim\varepsilon^{-1/2}.
\]
\pstep{Step 3: the moment inequalities} Consequently $\norm{Fx}\lesssim\sqrt\varepsilon\norm x+\varepsilon^{-1/2}\norm{Cx}$. Optimizing in $\varepsilon$ gives $\norm{Fx}^2\lesssim\norm x\norm{Cx}$, including the zero cases by limits. The adjoint splitting gives $\norm{F^*x^*}^2\lesssim\norm{x^*}\norm{C^*x^*}$. Take $x=Q^{-1}v$ and $x^*=J^{-*}\varphi$ to obtain \eqref{eq:moment-primal}--\eqref{eq:moment-dual} using the isomorphisms above. Here $J^{-*}=(J^{-1})^*$, so $F^*J^{-*}=i^*$.

\pstep{Step 4: $s$-numbers, entropy numbers and compactness} In the same splitting, the sum and ideal inequalities give
\[
 b_n(F)\lesssim\sqrt\varepsilon+\varepsilon^{-1/2}b_n(C).
\]
For entropy numbers the sum inequality with a norm-bounded error is immediate by increasing the radii of a covering; for $s$-numbers it is the $(1,n)$ sum inequality. Set $\varepsilon=b_n(C)$ (or let $\varepsilon\downarrow0$ when this number is zero). This proves $b_n(F)^2\lesssim b_n(C)$ and hence \eqref{eq:balance-numbers}. Finally, if $C$ is compact, $CG_\varepsilon$ is compact and converges to $F$ in norm as $\varepsilon\downarrow0$. The converse follows from $C=F^2$. The two isomorphisms transfer compactness to the original embeddings. This proof does not use finite-rank approximation of compact maps.
\end{proof}
There is also a useful interpolation formulation: every compatible triple satisfies
\begin{equation}\label{eq:triple-sandwich}
 (V_-,ijV)_{1/2,1}\hookrightarrow iX\hookrightarrow (V_-,ijV)_{1/2,\infty}.
\end{equation}

The two bounds are the classical fractional-domain interpolation sandwich; Lemma~\ref{lem:sandwich} identifies them exactly with the moments.
Two examples in Appendix~\ref{sec:realizationappendix} show how these conditions are used: a triple excluded by compactness alone (Example~\ref{ex:compactness}), and a triple whose singular values, $s$-numbers and entropy numbers all balance but which violates \eqref{eq:moment-primal} (Proposition~\ref{prop:masked}).

\subsection{Recognition in Hilbert triples}\label{sec:hilbertrecognition}
For the remainder of this subsection the three spaces are Hilbert spaces with their given inner products. Put $S=jj^*$ and $T=i^*i$ on $H$. Both are bounded, positive and injective. The intrinsic outer metric is
\[
 M=(T^{1/2}ST^{1/2})^{1/2}.
\]
The polar decomposition of $i$ identifies $V_-$ unitarily with $H$, the pivot with $\Ran T^{1/2}$ and the positive space with $\Ran M$, carrying their inverse-power norms. The positive and negative norms are not assumed to be dual to each other.

\begin{theorem}[Positive congruence]\label{thm:congruence}
A Hilbert triple admits a compatible generator with bounded imaginary powers if and only if
\begin{equation}\label{eq:congruence}
 S=WTW\quad\text{for some bounded, positive, boundedly invertible }W\text{ on }H.
\end{equation}
Equivalently, $cT\le M\le CT$ for positive constants $c,C$. In this case one can take $A=(WT)^{-1}$, similar to a positive self-adjoint operator. A compatible generator positive self-adjoint in the original pivot norm exists if and only if $S\asymp T$ in the order of positive operators.
\end{theorem}
\begin{proof}
In the negative coordinates above the complex midpoint is $\Ran M^{1/2}$ with its inverse-power norm. Thus it equals the prescribed pivot if and only if $cT\le M\le CT$ by the Hilbert range factorization theorem (or the two norm comparisons for the adjoints of the inclusions). By Theorem~\ref{thm:compatible} this is necessary for BIP compatibility. The order comparison defines the bounded coercive operator $W$ by extending the form of $T^{-1/2}MT^{-1/2}$ from $\Ran T^{1/2}$. Then $T^{1/2}WT^{1/2}=M$ and squaring gives $S=WTW$ by cancellation of the dense range of $T^{1/2}$. Conversely that equation gives $M=T^{1/2}WT^{1/2}$ by uniqueness of the positive root. Set $R=(W^{1/2}TW^{1/2})^{1/2}$ and $F=W^{1/2}RW^{-1/2}$. Then $F^2=WT$, $FF^*\asymp S$ and $F^*F\asymp T$ because $W$ and $W^{-1}$ are bounded. In particular $\Ran F=\Ran j$ with equivalent range norms, and $\|Fx\|\asymp\|ix\|$. The extension of $F$ to $V_-$ is the isomorphism in Theorem~\ref{thm:compatible}. This realizes $A=F^{-2}$, similar to $R^{-2}$. The last assertion follows because any positive self-adjoint compatible inverse square root has $FF^*=F^*F$; conversely $F=S^{1/2}$ works when $S\asymp T$.
\end{proof}

The moment conditions of Theorem~\ref{thm:balance} have a simple intrinsic formulation, independent of a generator.
\begin{lemma}[The moments are an interpolation sandwich]\label{lem:sandwich}
For any dense Banach triple, the first inequality in \eqref{eq:moment-primal} is equivalent to $(V_-,ijV)_{1/2,1}\hookrightarrow iX$, and \eqref{eq:moment-dual} is equivalent to $iX\hookrightarrow(V_-,ijV)_{1/2,\infty}$.
\end{lemma}
\begin{proof}
The first is the $J$-method embedding: the geometric-mean estimate bounds each $J$-piece by its weighted endpoint maximum, and summation gives the inclusion. Conversely test on a single vector and use the elementary interpolation estimate for its norm. For the second use
\[
 K(t,z)=\sup\{|\varphi(z)|:\ \|\varphi\|_{V_-^*}\le1,\ \|(ij)^*\varphi\|_{V^*}\le t\}.
\]
The dual moment estimate bounds this by $C\sqrt t\|x\|$ for $z=ix$. Conversely apply the dual inequality for $K(t,ix)$ and optimize $\sqrt t\max(\|\varphi\|,t^{-1}\|(ij)^*\varphi\|)$. No reflexivity is used.
\end{proof}

In the Hilbert setting the two moment conditions, in the negative coordinates, read
\begin{align}
 \|T^{-1/2}y\|^2&\le C_1\|M^{-1}y\|\|y\|\quad (y\in\Ran M),\label{eq:metricmoment1}\\
 \|T^{1/2}y\|^2&\le C_2\|My\|\|y\|\quad (y\in H).\label{eq:metricmoment2}
\end{align}
\begin{corollary}[Blocks of bounded dimension]\label{cor:finiteblocks}
Suppose $H=\bigoplus H_n$ orthogonally, $\dim H_n\le d<\infty$, and both $S,T$ reduce the blocks. The following are equivalent: sectorial compatibility, the real interpolation sandwich \eqref{eq:triple-sandwich}, and BIP compatibility. No separation of the spectral scales is required. Quantitatively, \eqref{eq:metricmoment1}--\eqref{eq:metricmoment2} imply
\[
 (dC_1)^{-1} M\le T\le dC_2 M.
\]
\end{corollary}
\begin{proof}
On a block, take an orthonormal eigenbasis $(e_j)$ of $M$ with eigenvalues $\mu_j>0$. The two moments give $\|T^{-1/2}M^{1/2}e_j\|^2\le C_1$ and $\|T^{1/2}M^{-1/2}e_j\|^2\le C_2$. Summing the squared column norms proves the order estimates. Apply Theorem~\ref{thm:congruence}; the reverse implication to the sandwich is Theorem~\ref{thm:balance}.
\end{proof}

\begin{proposition}[The two moments do not suffice]\label{prop:metriccounter}
There is a compact dense Hilbert triple satisfying both moment inequalities for which the singular values of $j$ and $i$ are comparable, and those of $ij$ are comparable to their squares (with the same index), but which is not compatible. The linear dependence on $d$ in the upper order estimate of Corollary~\ref{cor:finiteblocks} is sharp.
\end{proposition}
\begin{proof}
\pstep{Step 1: finite blocks satisfying both moments} On $\mathbb C^n$, $n=2k$, put $M=\operatorname{diag}(1,\rho,\ldots,\rho^{n-1})$, $0<\rho<1/2$, $e=(1,\ldots,1)$, $W_0=I+ee^*$, and
\[
 T=M^{1/2}W_0 M^{1/2},\qquad S=T^{-1/2}M^2T^{-1/2}.
\]
Then $T\ge M$, giving the first moment with constant one. For the second put $t=\|My\|/\|y\|$ when $y\ne0$. Split the rank-one term $|\sum_j\sqrt{m_j}y_j|$ at $m_j=t$. The geometric sums $\sum_{m_j\le t}m_j\le2t$ and $\sum_{m_j>t}m_j^{-1}\le2/t$ bound it by $C\sqrt{\|My\|\|y\|}$. The diagonal term has the same squared bound. All constants are uniform in $n,\rho$, whereas $\|M^{-1/2}TM^{-1/2}\|=n+1$.

\pstep{Step 2: matched singular values} For fixed $n$ let $\rho\downarrow0$. Write $K=T^{-1/2}M^{1/2}$. Then $K^*K=W_0^{-1}$ and $S=KMK^*$. Taking exterior powers of the two matrices $M^{1/2}W_0^{\pm1}M^{1/2}$ shows that the product of their largest $j$ eigenvalues, divided by $m_1\cdots m_j$, tends to the leading principal minor of $W_0^{\pm1}$. The minors are $j+1$ and $(n+1-j)/(n+1)$, respectively. Dividing consecutive products, the ratios of the descending eigenvalues of $T,S$ to $m_j$ tend respectively to $(j+1)/j$ and $(n+1-j)/(n+2-j)$. They are therefore uniformly comparable to $m_j$ for sufficiently small $\rho$ depending on $n$.

\pstep{Step 3: loss of transversality} Let $P$ be the first $k$ coordinate projection. The top $k$ spectral subspace of $T$ tends to $PH$: for a unit vector in its low spectral subspace use $T\ge M$ and $\lambda_{k+1}(T)\lesssim m_{k+1}$. Since $T^{-1}\le M^{-1}$, $|K_{ij}|\le\sqrt{m_j/m_i}$ for $i<j$. Along a convergent subsequence, $K$ tends to an invertible lower triangular matrix $L$ with $L^*L=W_0^{-1}$. The top $k$ subspace of $S$ tends to $LPH$: a unit vector in its low spectral subspace has $\|PK^*y\|^2\le m_{k+1}/m_k$ by $\|K\|\le1$. In block triangular form the Schur complement gives $L_{11}^*L_{11}=(I_k+e_ke_k^*)^{-1}$, where $e_k$ is the vector of ones. For $z=(e_k,0)$,
\[
 \frac{\|PLz\|^2}{\|Lz\|^2}=\frac{2k+1}{(k+1)^2}\longrightarrow0.
\]
\pstep{Step 4: assembling the triple} Choose a sequence of increasing $k$ and sufficiently small $\rho_k\to0$ so that the top $k$ subspaces of $S,T$ have unit vectors in the former with projection onto the latter tending to zero. Multiply $S,T,M$ on each block by common positive factors tending sufficiently rapidly to zero, and take orthogonal sums, ordering all eigenvalues blockwise. The moments remain uniform by Cauchy--Schwarz across blocks. The resulting positive injective metrics define dense compact embeddings, with the indicated singular values by polar decomposition; the eigenvalues of $M$ are exactly the singular values of the composite.

\pstep{Step 5: no compatible generator} Any compatible inverse root $F$ must have $FF^*\asymp S$, $F^*F\asymp T$ and be sectorial. For $R_t=F(t+F)^{-1}$, $t>0$, sectoriality and the range factorization imply
\[
 \|(I-R_t)x\|\lesssim (t/a)\|x\|\quad (x\in\mathbf1_{[a,\infty)}(S^{1/2})H),
 \qquad \|R_ty\|\lesssim (b/t)\|y\|\quad(y\in\mathbf1_{[0,b]}(T^{1/2})H).
\]
For the first write $x=Fv$, $\|v\|\lesssim a^{-1}\|x\|$; for the second use $\|Fy\|\lesssim b\|y\|$. On block $k$, take $a$ the smallest top-$k$ eigenvalue of $S^{1/2}$ and $b$ the largest remaining eigenvalue of $T^{1/2}$. Then $b/a\to0$. The selected unit vector $x$ in the high subspace has distance tending to zero to the low subspace of $T^{1/2}$ (in that block). Taking $t=\sqrt{ab}$ forces simultaneously $R_tx\to x$ and $R_tx\to0$, since $R_t$ is uniformly bounded. This contradiction proves the assertion.
\end{proof}

The obstruction is collective: both pointwise inequalities and the spectral sizes are controlled, but the relative high spectral subspaces lose transversality. Thus a common Hilbertian geometry alone does not identify a prescribed triple.

\subsection{Commuting metrics and reciprocal weights}\label{sec:commuting}
For Hilbert spaces, the pointwise tests above are a precise extension of the reciprocity of positive and negative energy weights. The next theorem shows when they are sufficient. We retain the actual Hilbert inner products, rather than merely their isomorphism classes.
\begin{theorem}[Commuting metrics]\label{thm:commuting}
Let $V\xrightarrow{j}H\xrightarrow{i}V_-$ be a dense continuous Hilbert triple and put
\[
 S=jj^*,\qquad T=i^*i\quad\text{on }H.
\]
Suppose $S$ and $T$ commute. The following conditions are equivalent:
\begin{enumerate}
\item The triple admits a compatible invertible sectorial generator.
\item The pointwise primal and dual inequalities \eqref{eq:moment-primal} and \eqref{eq:moment-dual} hold.
\item There are $0<c\le C<\infty$ with $cS\le T\le CS$.
\item The triple admits a compatible positive self-adjoint generator on $H$.
\end{enumerate}
One can take $A=S^{-1}$. The last two conditions are equivalent even without commutation; commutation is used to infer the third from the second.
\end{theorem}
\begin{proof}
\pstep{From (1) to (2) to (3)} Theorem~\ref{thm:balance} gives (1) implies (2). By the polar decompositions, $j$ is a unitary identification of $V$ with $D(S^{-1/2})$ in its power norm, and $\|ix\|_{V_-}=\|T^{1/2}x\|_H$. Likewise $i^*$ identifies $V_-^*$ with $D(T^{-1/2})$ with its power norm, using the Hilbert dual identifications. Thus (2) states
\begin{align*}
 \|x\|^2&\lesssim \|S^{-1/2}x\|\|T^{1/2}x\| &&(x\in D(S^{-1/2})),\\
 \|x\|^2&\lesssim \|T^{-1/2}x\|\|S^{1/2}x\| &&(x\in D(T^{-1/2})).
\end{align*}
Because $S,T$ are commuting bounded positive injective operators, they have a joint spectral resolution. On any nonzero joint spectral rectangle $[s,2s]\times[t,2t]$, $s,t>0$, a unit vector belongs to both power domains. Testing the two inequalities on this vector gives $1\lesssim (t/s)^{1/2}$ and $1\lesssim(s/t)^{1/2}$, with constants uniform over the rectangles. Dyadic rectangles cover the positive quadrant, and the spectral projections on either zero axis vanish by injectivity. The joint spectral theorem now gives $cS\le T\le CS$.

\pstep{Equivalence of (3) and (4), and (4) implies (1)} For (3) implies (4), use Theorem~\ref{cl:realize} to set $A=S^{-1}$. It recovers the positive energy domain. Moreover $\|A^{-1/2}x\|_H=\|S^{1/2}x\|_H\asymp\|T^{1/2}x\|_H=\|ix\|_{V_-}$. Extend $A^{-1/2}$ to an isomorphism $J:V_-\to H$. Then $B=A^{1/2}=(Ji)^{-1}$ satisfies Theorem~\ref{thm:compatible}, which constructs the required weak operator. Conversely, any compatible positive self-adjoint generator gives $\|S^{-1/2}x\|\asymp\|A^{1/2}x\|$ on their common domain. Taking Hilbert duals (or using the inverse adjoints of the inclusion maps) gives $\|S^{1/2}x\|\asymp\|A^{-1/2}x\|$ on $H$. By Theorem~\ref{thm:twolevel}, the latter norm is equivalent to $\|T^{1/2}x\|$. This proves (4) implies (3), without commutation. The implication (4) to (1) is immediate.
\end{proof}

\begin{example}[Diagonal weights]\label{ex:diagonal}
For diagonal Hilbert norms $\|x\|_V=\|(a_nx_n)\|_2$, $\|x\|_{V_-}=\|(b_nx_n)\|_2$, with central space $\ell^2$ and the natural dense continuous embeddings, compatibility is equivalent to
\[
 0<\inf_n a_nb_n\le\sup_n a_nb_n<\infty.
\]
In the positive case take $Ax=(a_n^2x_n)$. This is a full recognition theorem in terms of the original norms, not a sufficient condition expressed through an unknown generator. It recovers the classical reciprocal-weight energy scale as a special case.
\end{example}

\subsection{An explicit obstruction even with excellent central calculus}\label{sec:badkato}
Recovery by a given operator does not follow from a good functional calculus on the pivot. The following example is also the abstract core of the differential counterexample with operator-valued coefficients in Proposition~\ref{prop:operatorvalued}.
\begin{proposition}[Angle-zero calculus without recovery]\label{prop:badkato}
There exist a Hilbert energy triple $D(D)\hookrightarrow H\hookrightarrow V_-$, where $D\ge I$ is positive self-adjoint and $V_-$ is the completion under $\|D^{-1}\cdot\|_H$, and a bounded coefficient $C$ arbitrarily close to $I$, such that the coercive form $(CDu,Dv)_H$ has part $A=DCD$. The central operator has bounded holomorphic calculus of angle zero, but $D(D)\not\subset D(A^{1/2})$. Its weak realization is sectorial but does not have BIP.
\end{proposition}
\begin{proof}
\pstep{Step 1: the blocks} Take $H=(\bigoplus_{N\ge2}(\mathbb C^N\oplus\mathbb C^N))_{\ell^2}$, $D$ equal to $D_N=\operatorname{diag}(2^i)_{i=1}^N$ on each copy, and on the $N$th doubled block put
\[
 T_{ij}=\begin{cases}(i-j)^{-1},&i\ne j,\\0,&i=j,\end{cases}\qquad
 C_N=\begin{pmatrix}I&\eta T\\0&I\end{pmatrix},\qquad 0<\eta<1/(2\pi).
\]
The matrices $T$ are finite compressions of the discrete Hilbert transform on $\ell^2(\mathbb Z)$, whose Fourier multiplier is the bounded sawtooth $i(\pi-t)$ up to sign, so $\norm T\le\pi$. Thus $\norm{C-I}\le\eta\pi$, and the form is bounded and coercive. The finite blocks reduce $A$ and its calculus. On each block its square root is the triangular matrix with diagonal $D_N,D_N$ and upper-right entry $R$ given by the Sylvester equation $D_NR+RD_N=\eta D_NTD_N$, hence
\[
 (R D_N^{-1})_{ij}=\eta\frac{2^i}{2^i+2^j}T_{ij}.
\]
This is the principal root, since its square is the stated matrix and its eigenvalues are positive.

\pstep{Step 2: failure of the inclusion} Apply $R D_N^{-1}$ to $N^{-1/2}(1,\ldots,1)$. In row $i\ge N/2$ the sum before normalization and the factor $\eta$ is at least $\tfrac12\sum_{k<i}k^{-1}-\sum_{k\ge1}2^{-k}/k$. Hence $\norm{A_N^{1/2}\operatorname{diag}(D_N^{-1},D_N^{-1})}\gtrsim\eta\log N$. A domain inclusion $V\subset\Dom(A^{1/2})$ would by closed graph give a uniform bound, a contradiction. Equivalently, choose a subsequence with norms at least $2^n$ and put energy-normalized test vectors on those blocks with coefficients $2^{-n}$; their sum belongs to $V$ but not the half-domain. 

\pstep{Step 3: the bounded calculus} Let $R_z=(z-D_N^2)^{-1}$ on a block. The off-diagonal resolvent is $\eta R_zD_NT D_NR_z$. Along the rays $z=re^{\pm i\alpha}$, $0<\alpha<\pi$, the spectral theorem gives
\[
 \int_0^\infty\|D_NR_{re^{\pm i\alpha}}h\|^2\,dr\le C_\alpha\|h\|^2,
\]
because $d^2\int_0^\infty|re^{i\alpha}-d^2|^{-2}\,dr=C_\alpha$. Apply Cauchy--Schwarz to the contour integral tested against two vectors. This gives $\|f(A_N)\|\le C_\alpha(1+\eta\pi)\|f\|_\infty$ for $f\in H_0^\infty$ on any larger sector. The same triangular resolvent formula gives uniform sectorial estimates, so direct summation and the convergence lemma give the asserted calculus.

\pstep{Step 4: the weak realization} Under $D^{-1}:V_-\to H$, the weak operator is $CD^2$ with domain $D(D^2)$; its off-diagonal resolvent is $\eta R_z TD_N^2R_z$, uniformly $O(|z|^{-1})$ away from the positive ray. Thus the weak realization is sectorial of angle zero. The triple is canonical, hence $[V_-,V]_{1/2}=H$. By Theorem~\ref{thm:twolevel}, weak BIP would imply recovery, contradicting the established obstruction.
\end{proof}

\begin{remark}\label{rem:umdneither}
Taking a direct sum with the identity on $\ell^4$ transfers the example to a non-Hilbertian UMD pivot with UMD energy spaces. Conversely diagonal positive weights give recovery on $\ell^1$ or $c_0$. Thus UMD is neither an unconditional abstract Kato hypothesis nor a necessary condition for every specified operator.
\end{remark}

\begin{corollary}[Compatibility without the midpoint]\label{cor:sectorial-not-midpoint}
Even when all three spaces of a compatible triple are Hilbert spaces and the central generator has sectorial angle zero, neither inclusion between $[V_-,V]_{1/2}$ and $X$ need hold.
\end{corollary}
\begin{proof}
Use $H_0,D,C$ from Proposition~\ref{prop:badkato} and set $L=CD^2$ on $H_0$. As proved there, $L$ is invertible sectorial of angle zero, with $D(L)=D(D^2)$ and equivalent graph norm. Define
\[
 V_-=H_0,\qquad V=D(L),\qquad X=D(L^{1/2}),
\]
with their power norms (in particular, $X$ is Hilbert). The map $\mathcal A v=Lv$ is an isomorphism, and the central part of $L$ is similar to $L$ via $L^{-1/2}:H_0\to X$. Its inverse half-power has range $L^{-1/2}X=D(L)=V$. Hence the triple is compatible. On the other hand, the complex interpolation of the outer Hilbert spaces gives $[V_-,V]_{1/2}=D(D)$ with equivalent norms.

On the $N$th doubled block the upper-right entry $U_N$ of $L^{1/2}$ solves $D_NU_N+U_ND_N=\eta T_ND_N^2$. Thus
\[
 (U_ND_N^{-1})_{ij}=\eta\frac{2^j}{2^i+2^j}(T_N)_{ij}.
\]
Testing on the normalized constant vector, the rows $i\le N/2$ have a negative harmonic sum from $j>i$, of magnitude at least $\frac12\sum_{k=1}^{N-i}k^{-1}$ before normalization and the factor $\eta$, and a bounded positive contribution from $j<i$ since the coefficients there decay geometrically. It follows that $\|U_ND_N^{-1}\|\gtrsim\eta\log N$. Both $L_N^{1/2}\operatorname{diag}(D_N^{-1},D_N^{-1})$ and its inverse are triangular matrices with identity diagonal and off-diagonal blocks $\pm U_ND_N^{-1}$. Their norms diverge. Either domain inclusion would, by closed graph and restriction to individual blocks, give a uniform bound for one of these matrices. Thus neither inclusion holds.
\end{proof}
The example still satisfies the real interpolation sandwich \eqref{eq:triple-sandwich}. It separates sectorial compatibility from compatibility with BIP, which would imply the complex midpoint by Theorem~\ref{thm:compatible}. By Theorem~\ref{thm:commuting}, the embedding metrics of this triple cannot commute. Thus the difference from the classical spectral scale involves the relative position of the two Hilbert norms, not a failure of Hilbertianity.

These examples show why the recovery theorem cannot be replaced by a pivot calculus assumption. Appendix~\ref{sec:recoveryappendix} records a positive Banach block-sum theorem and an obstruction to recovering an entire fractional scale from a single half-domain identity.

\section{The Sobolev triple on the line: complex interpolation and scalar Kato recovery}\label{sec:midpoint}
\sectionmark{The Sobolev triple on the line}
From now on the triple is $W^{1,p}(\R;Y)\hookrightarrow L^p(\R;Y)\hookrightarrow W^{-1,p}(\R;Y)$, with an arbitrary complex Banach space $Y$ and $1<p<\infty$ (Section~\ref{sec:dictionary}). This section proves Theorem~\ref{thm:C}. We first treat the interpolation identity, which involves no operator (Theorem~\ref{thm:midpoint}), and then the operators $A_a=I-\partial_x(a\partial_x)$ with a measurable scalar coefficient (Theorem~\ref{thm:rough}).

\subsection{Complex interpolation of Sobolev spaces}
The preceding examples show why intrinsic interpolation should be tested independently of an operator. We now turn to the ordinary Sobolev triple. For $1<p<\infty$, the Hilbert-transform characterization of UMD and the equivalent Paley--Walsh martingale-transform inequality are classical \cite{Bourgain,Burkholder,HNVW}.
\begin{theorem}[Complex Sobolev interpolation characterizes UMD]\label{thm:midpoint}
Let $Y$ be a complex Banach space, $1<p<\infty$, $0\le r<s<t$ integers and $\theta=(s-r)/(t-r)$. Then
\begin{equation}\label{eq:midpoint}
 [W^{r,p}(\R;Y),W^{t,p}(\R;Y)]_\theta=W^{s,p}(\R;Y)
 \quad\Longleftrightarrow\quad Y\text{ is UMD}.
\end{equation}
The same equivalence holds on $\T$. In particular, with the periodic mean-zero homogeneous endpoint norms in the case $(r,s,t)=(0,1,2)$, if the two midpoint comparisons have constants $C_+,C_-$, the Paley--Walsh transform constant is at most $C_+C_-$.
\end{theorem}

Sufficiency is classical. The idea of the necessity proof is this. A strip selection for $u$ may be translated vertically without changing its boundary norms, and the forward inclusion then bounds all the translates in $W^{s,p}$. On the Fourier side, whatever the selection is, a vertical translation by $\tau$ multiplies the $n$-th coefficient by the phase $|n|^{-i(t-r)\tau}$, up to an error of size $O(|\tau|)$. On frequencies $n\approx L^{k_j}$ and for $\tau$ of order $1/\log L$, these phases become prescribed signs on the levels of a transferred martingale, while the error disappears as $L\to\infty$.
\begin{proof}
\pstep{Step 1: sufficiency} If $Y$ is UMD, one can use the standard UMD Bessel-potential interpolation theorem \cite{LMV,HNVW}. Equivalently, $P=I+\partial_x$ is invertible sectorial of angle $\pi/2$ on the line or circle, with $\Dom(P^k)=W^{k,p}$ for integers $k\ge0$, by the exponential Green inverse. The scalar multipliers $(1+i\xi)^{i\tau}$ satisfy the Mikhlin bounds $C(1+|\tau|)e^{\pi|\tau|/2}$ in one dimension. The UMD multiplier theorem (and periodic transference) gives BIP, so the complex interpolation theorem for fractional domains \cite{Haase} yields the assertion.

\pstep{Step 2: necessity, the strategy} For necessity we adapt the separated-frequency martingale transference of Bourgain and Guerre-Delabri\`ere \cite{Bourgain,GD}, in the form of \cite[Vol.~II, Theorem 10.5.1 and Lemma 10.5.3]{HNVW}. The new step is to obtain the needed phases from an arbitrary strip selection, not from a bounded imaginary-power operator. We treat all integer orders at once.

\pstep{Step 3: reduction to the circle} A periodic function may be extended to the line by multiplying by a smooth compactly supported cutoff, and retracted by smooth localized periodization. Choose a compactly supported smooth partition-of-unity function whose translates sum to one, and an extension cutoff equal to one on its support. The resulting maps are bounded on $W^{k,p}$ for every integer $k\ge0$, and their composition in the periodic direction is the identity. Thus the line identity implies the periodic identity. Removing the mean is a bounded projection at all three levels.

\pstep{Step 4: a strip selection and its vertical translates} Normalize Haar measure on $\T$. On mean-zero functions, use the homogeneous norms $\norm{\partial^r u}_p$, $\norm{\partial^t u}_p$ at the endpoints and $\norm{\partial^s u}_p$ at $\theta$, equivalent to the inhomogeneous ones by periodic Poincar\'e. Let $C_-,C_+$ denote the reverse and forward comparison constants, respectively. For a mean-zero polynomial $g$, take its $s$-fold mean-zero periodic primitive $u$. Choose an admissible strip function $F(\theta)=u$ with boundary budget $B\le(C_-+\delta)\norm{g}_p$ for any $\delta>0$. The forward comparison implies
\begin{equation}\label{eq:shift}
 \norm{\partial^s F(\theta+i\tau)}_p\le C_+ B\qquad(\tau\in\R),
\end{equation}
since vertical translation preserves the boundary budget. We do not choose a spectral formula for $F$.

\pstep{Step 5: the phases, coefficient by coefficient} Put $G_n(z)=|n|^{r+(t-r)z}\widehat F(z)(n)$ for $n\ne0$. The boundary norms give $\norm{G_n}_Y\le B$ by the Fourier coefficient estimate; three-lines gives the same bound inside. Cauchy's estimate on a disk of radius depending only on $\theta$ yields $\norm{G_n(\theta+i\tau)-G_n(\theta)}_Y\le C_\theta B|\tau|$ for sufficiently small $|\tau|$, uniformly in $n$. Since $(in)^s |n|^{-s}G_n(\theta)=\widehat g(n)$, we obtain
\begin{equation}\label{eq:phase}
 \widehat{\partial^s F(\theta+i\tau)}(n)
 =e^{-i(t-r)\tau\log|n|}\widehat g(n)+e_n(\tau),
 \quad \sup_n\norm{e_n(\tau)}\le C_\theta B|\tau|.
\end{equation}
This is only coefficientwise convergence, which is all that is needed.

\pstep{Step 6: transference of martingale differences} Let $d_j(\vartheta_1,\ldots,\vartheta_j)$, $1\le j\le N$, be $Y$-valued trigonometric polynomials on a product torus with zero conditional mean in the last variable. Fix increasing positive integers $k_j$. For a large integer $L$, transfer them to
\[
 g_L(x)=\sum_{j=1}^N d_j(L^{k_1}x,\ldots,L^{k_j}x).
\]
For any fixed finite set of multi-frequencies $m$, the map $m\mapsto n_L=\sum_j m_j L^{k_j}$ is injective for sufficiently large $L$. For $m_j\ne0$ and $m_i=0$ for $i>j$, $\log|n_L|/\log L\to k_j$. Moreover $\norm{g_L}_p\to\norm{\sum_j d_j}_{L^p(\T^N;Y)}$: approximate the continuous scalar norm to the $p$-th power by trigonometric polynomials, whose nonconstant transferred terms integrate to zero. The same transference holds for any fixed finite-tensor dual polynomial.

\pstep{Step 7: passing to the limit} Apply \eqref{eq:phase} to $g_L$ and its near-optimal strip selection, with $\tau_L=\alpha/((t-r)\log L)$. Though $\tau_L\to0$, its phase on the $j$-th level tends to $e^{-i\alpha k_j}$. The budgets $B_L$ are bounded, so the coefficient errors vanish. To pass to the norm, test \eqref{eq:shift} against an arbitrary finite-tensor $Y^*$-valued polynomial $h(L^{k_1}x,\ldots,L^{k_N}x)$, with the bilinear dual pairing. Only finitely many coefficients occur, including modes outside the support of $g_L$ for which the limiting coefficient is zero. No sharp Fourier projection is used. Taking the limit and using norming dual tests gives
\[
 \norm{\sum_{j=1}^N e^{-i\alpha k_j}d_j}_{L^p(\T^N;Y)}
 \le C_+(C_-+\delta)\norm{\sum_{j=1}^Nd_j}_{L^p(\T^N;Y)}.
\]
Norming by finite-tensor dual polynomials follows by simple-function approximation and Hahn--Banach; it does not require identifying the full Bochner dual. Let $\delta\downarrow0$, take $\alpha=\pi$, and choose the parity of $k_j$ to match any prescribed signs. Paley--Walsh differences are limits of these polynomial differences: realize each Rademacher variable as $\sgn(\cos\vartheta_j)$ and approximate, subtracting conditional means. We obtain the Paley--Walsh transform inequality with constant $C_+C_-$.

This proves the necessity in \eqref{eq:midpoint} for every triple of integer orders, including the stated constant in the midpoint case.
\end{proof}

\begin{remark}\label{rem:bothinclusions}
Both inclusions enter the argument: one supplies the controlled analytic selection, the other controls its shifted values. No necessity from either inclusion alone is asserted.
See Problem~\ref{prob:onesided}.
\end{remark}

\begin{corollary}[The midpoint of the Sobolev triple]\label{cor:triplecomplex}
For every complex Banach space $Y$ and $1<p<\infty$,
\begin{equation}\label{eq:triplecomplex}
 [W^{-1,p}(\R;Y),W^{1,p}(\R;Y)]_{1/2}=L^p(\R;Y)
 \quad\Longleftrightarrow\quad Y\text{ is UMD}.
\end{equation}
\end{corollary}
\begin{proof}
By \eqref{eq:firstordergreen}, $I+\partial_x$ is an isomorphism of the couple $(L^p,W^{2,p})$ onto the couple $(W^{-1,p},W^{1,p})$, and it maps $W^{1,p}$ onto $L^p$. Apply Theorem~\ref{thm:midpoint} with $(r,s,t)=(0,1,2)$.
\end{proof}

\subsection{The geometry is necessary: explicit interpolation obstructions}\label{sec:midpointobstructions}
Theorem~\ref{thm:midpoint} uses both inclusions of the midpoint identity at once. The following examples show each inclusion failing separately, with an explicit logarithmic rate, and show that superreflexivity is not enough.

\begin{example}[The forward comparison fails on $\ell^\infty_m$]\label{ex:linfty}
For $Y_m=\ell^\infty_m$ on the circle choose $m\ge10N$ equally spaced angles $s_j$. The analytic family
\[
 F_N(z)(x)_j=e^{(z-1/2)^2}\sum_{n=1}^N\frac{\sin(n(x+s_j))}{n^{1+2z}}
\]
has uniformly bounded strip norm in the homogeneous mean-zero couple $(L^p,W^{2,p})$. Indeed, the scalar sums with coefficient $n^{-1-2it}$ are uniformly bounded by $C(1+|t|)$: split at $n\asymp|x+s_j|^{-1}$ modulo $2\pi$, use $|\sin(n\vartheta)|\le n|\vartheta|$ below this scale and Abel summation above it. Two derivatives on the right boundary restore precisely the same sine sum; the Gaussian absorbs the polynomial factor. At the midpoint the derivative in a coordinate with $|x+s_j|\le\pi/m$ is at least $c\sum_{n=1}^N 1/n$. Thus the forward midpoint comparison on $\ell^\infty_m$ costs at least $c\log(2+m)$, choosing $N=\lfloor m/10\rfloor$ for large $m$. The same example, through the isometric coordinate embeddings, excludes $c_0$ and the reflexive space $(\bigoplus_m\ell^\infty_m)_{\ell^2}$. It transfers to the line by the bounded cutoff/retraction used in the proof of Theorem~\ref{thm:midpoint}.
\end{example}

\begin{example}[The reverse comparison fails on $\ell^1$]\label{ex:lone}
For finite-dimensional value spaces, interpolate the bilinear pairing $\int_{\T}\langle u,-v''\rangle$ at the opposite endpoint couples; it is bounded by the product of the midpoint norms. If the reverse midpoint inclusion on $\ell^1_m$ has constant $C$, testing with $u'=g$ and integrating by parts gives $\norm{v'}_{L^{p'}(\ell^\infty_m)}\lesssim C\norm{v}_{[L^{p'},W^{2,p'}]_{1/2}}$ on mean-zero functions, by norming duality (subtract the mean of the test $g$, costing at most a factor two). The previous logarithmic lower bound forces $C\gtrsim\log(2+m)$. Coordinate inclusion and projection have norm one at both Sobolev endpoints, so a reverse estimate on $\ell^1$ would give uniformly bounded constants on all $\ell^1_m$, which is impossible. These are separate directional counterexamples; we do not assert a characterization from one midpoint inclusion alone.
\end{example}

\begin{example}[Superreflexive spaces without UMD]\label{ex:qiu}
For superreflexivity without UMD there is a classical concrete construction: take $Y_0=\mathbb C$, $Y_{n+1}=L^r(D;L^s(D;Y_n))$, where $D=\{-1,1\}$ carries uniform measure, $1<r,s<\infty$, $r\ne s$. Qiu \cite{Qiu} proves exponential growth of the UMD constants and superreflexivity of the inductive limit under the constant-function inclusions. This Banach space is superreflexive but fails the complex Sobolev midpoint and, by Theorem~\ref{thm:rough}, both square-root inclusions for every fixed real positive scalar coefficient on the line. The failure therefore extends far beyond nonreflexive spaces. In contrast $\ell^4$ is UMD, so all these differential identities hold there, while the realization obstruction in Proposition~\ref{prop:walshcopy} still applies to a different embedding of $\ell^4$.
\end{example}

\subsection{A fixed measurable scalar coefficient}\label{sec:elliptic}
Let $0<\lambda\le a(x)\le\Lambda$ be real measurable, and define
\[
 A_a=I-\partial_x(a\partial_x),\qquad
 D(A_a)=\{u\in W^{1,p}:au'\in W^{1,p}\},\qquad X=L^p(\R;Y).
\]
\begin{theorem}[Lax--Milgram and Kato on the line]\label{thm:rough}
For every complex Banach space $Y$ and $1<p<\infty$, $A_a$ is invertible sectorial of angle zero and its weak operator $\mathcal A_a:W^{1,p}\to W^{-1,p}$ is an isomorphism. The following are equivalent:
\begin{enumerate}
\item $Y$ is UMD;
\item $[X,\Dom(A_a)]_{1/2}=W^{1,p}$;
\item $A_a$ has bounded $H^\infty$ calculus (indeed of angle zero);
\item $A_a$ has bounded imaginary powers;
\item $\Dom(A_a^{1/2})\hookrightarrow W^{1,p}$;
\item $W^{1,p}\hookrightarrow\Dom(A_a^{1/2})$.
\end{enumerate}
Thus either square-root inclusion gives equality. Positive estimates may be chosen using only $p,Y,\lambda,\Lambda$ (and the calculus sector angle where appropriate).
\end{theorem}

\begin{example}[A jump coefficient]\label{ex:jump}
When $Y=\ell^4$ and $a$ jumps from $1$ to $2$ at zero, the full domain imposes continuity of the flux $au'$ across zero, not continuity of $u'$. Nevertheless $D(A_a^{1/2})=W^{1,p}$. For $Y=\ell^1$, neither square-root inclusion holds even for $a=1$, although the weak operator is invertible. This is a geometry threshold for this specific differential problem.
\end{example}

The proof uses the following kernel bounds. They are scalar, and therefore independent of $Y$.
\begin{lemma}[Green kernel bounds]\label{lem:green}
Let $b,c$ be real scalar coefficients bounded above and below by positive constants and let $|\arg\mu|\le\pi/2-\delta$, $\mu\ne0$. The Green kernel of $-\partial_x b\partial_x+\mu^2c$ satisfies
\begin{align}\label{eq:green}
 |G_\mu(x,y)|&\lesssim |\mu|^{-1}e^{-\kappa|\mu||x-y|},\\
 |b(x)\partial_xG_\mu(x,y)|&\lesssim e^{-\kappa|\mu||x-y|}.\label{eq:flux}
\end{align}
Constants depend only on $\delta$ and the ellipticity bounds. The first derivatives in either variable satisfy the corresponding bounds almost everywhere off the diagonal.
\end{lemma}
\begin{proof}
Let $r=|\mu|$. Rotation by $e^{-i\arg\mu}$ makes the scalar sesquilinear form coercive in $\norm{v}_r^2=\norm{v'}_2^2+r^2\norm{v}_2^2$. Evaluation has norm at most $Cr^{-1/2}$ in this energy norm, so the point-source equation has a unique $H^1$ solution. Conjugate the form by the bounded Lipschitz weights $e^{\eta r\min(|x-y|,R)}$. The derivative terms added by the conjugation have relative bound $C(\eta+\eta^2)$ in the energy norm. For sufficiently small $\eta$, coercivity persists and the right-hand side remains evaluation at $y$. Thus the weighted Green function has energy norm at most $Cr^{-1/2}$ uniformly in $R$. Evaluation at $x$ and $R\to\infty$ yield \eqref{eq:green}.

Off the pole the flux $q=b\partial_xG_\mu$ is absolutely continuous with $q'=\mu^2cG_\mu$. On a one-sided interval of length $r^{-1}$ starting at $x$ and extending away from $y$, its variation is bounded by $C e^{-\eta r|x-y|}$. The weighted average of $q$ with weight $b^{-1}$ is bounded by the same quantity because $\int_I b^{-1}q=G_\mu(\sup I,y)-G_\mu(\inf I,y)$ and $\int_I b^{-1}\asymp r^{-1}$. This proves \eqref{eq:flux}. Symmetry of the scalar Green kernel for the bilinear pairing gives the estimate in the other variable. The kernel represents the inverse first on compactly supported scalar data by uniqueness of the weak solution and then on Bochner spaces by its absolute integral bounds.
\end{proof}
\begin{proof}[Proof of Theorem~\ref{thm:rough}]
\pstep{Step 1: sectoriality} For $A_a+\zeta$ apply Lemma~\ref{lem:green} with $b=a,c=1$, $\mu^2=1+\zeta$, and $|\arg\zeta|\le\pi-\delta$. Then $|\mu|\asymp (1+|\zeta|)^{1/2}$. The scalar Schur estimates give on every $L^p(Y)$
\begin{equation}\label{eq:resolvent}
 \norm{(A_a+\zeta)^{-1}}\lesssim (1+|\zeta|)^{-1},\qquad
 \norm{\partial_x(A_a+\zeta)^{-1}}\lesssim (1+|\zeta|)^{-1/2}.
\end{equation}
The distributional equation gives $au'\in W^{1,p}$. Uniqueness on this domain follows from scalarization and testing against the scalar dual resolvent, or by the one-dimensional homogeneous equation with its decaying and growing solutions. More explicitly, the scalar dual resolvent applied to smooth compactly supported tests has integrable derivatives by the kernel bounds, and integration by parts with cutoffs shows that any $L^p$ homogeneous solution in the stated domain pairs to zero. Finite-tensor data are dense in $L^p(Y)$. The estimates control $u$ and $u'$ in $L^p$, and the equation controls $(au')'$ in $L^p$; hence limits in these norms remain in the stated domain. This yields the inverse on all of $X$ and closedness. Density of the domain follows from the harmonic coordinate below. For the partner $\widetilde A_a=I-a\partial_x^2$ on $W^{2,p}$, divide the resolvent equation by $a$ and use $b=1,c=a^{-1}$. This gives identical estimates.

\pstep{Step 2: a first-order system and the weak inverse} Consider the signed operator
\[
 \mathbb D_a=\begin{pmatrix}I&-\partial_x\\a\partial_x&-I\end{pmatrix},
 \qquad \Dom(\mathbb D_a)=W^{1,p}\oplus W^{1,p}.
\]
Its square is $\operatorname{diag}(A_a,\widetilde A_a)$ with the natural domains. Formula $(z-\mathbb D_a)^{-1}=(z+\mathbb D_a)(z^2-\mathbb D_a^2)^{-1}$ and \eqref{eq:resolvent} give invertibility and bisectoriality of angle zero. Both signed domain norms are equivalent to the first-order norms. Given $f=f_0+\partial_xf_1$, solve $\mathbb D_a(u,v)=(f_0,-f_1)$. The equations give $v=au'+f_1$ and $\mathcal A_a u=f$. The inverse estimate followed by the infimum over representations proves $\norm{u}_{W^{1,p}}\lesssim\norm{f}_{W^{-1,p}}$. The homogeneous system proves uniqueness. This proves the geometry-free assertions.

\pstep{Step 3: the harmonic coordinate} Let
\begin{equation}\label{eq:coordinate}
 \phi_a(x)=\int_0^x a(t)^{-1}\,dt,\qquad U_av=v\circ\phi_a.
\end{equation}
This is a bi-Lipschitz coordinate. The map $U_a$ is an isomorphism of $L^p$ and of $W^{1,p}$, by change of variables and the one-dimensional chain rule. That chain rule for Bochner Sobolev functions follows from their integral representatives, without assuming a Radon--Nikodym property. The identity $au'=v'\circ\phi_a$ shows that
\begin{equation}\label{eq:domainchange}
 U_a^{-1} A_a U_a=I-b\partial_s^2,\quad
 b(s)=a(\phi_a^{-1}(s))^{-1},\quad
 (X,\Dom(A_a))=U_a(L^p,W^{2,p})
\end{equation}
as isomorphic couples. The graph norms are equivalent, using $b^{-1}\in L^\infty$ and the elementary $W^{2,p}$ estimate of the first derivative by the function and second derivative. This also proves density. For a coefficient with a jump, the flux $au'$ can be smooth while $u'$ has a jump; the full domain need not equal $W^{2,p}$ in the original coordinate. By Theorem~\ref{thm:midpoint}, conditions (1) and (2) are equivalent.

\pstep{Step 4: UMD implies the bounded calculus and both Kato inclusions} For $f\in H_0^\infty(\Sigma_\theta)$, integrate $(z-A_a)^{-1}$ on two fixed rays within $\Sigma_\theta$ around the positive axis. Off the diagonal, Lemma~\ref{lem:green} bounds the kernel of $f(A_a)$ by $C\norm{f}_\infty/|x-y|$, and its first derivatives by $C\norm{f}_\infty/|x-y|^2$. Indeed the radial integrals are bounded by
\[
 \int_0^\infty(1+r)^{-1/2}e^{-\kappa\sqrt{1+r}\,d}\,dr\lesssim d^{-1},\quad
 \int_0^\infty e^{-\kappa\sqrt{1+r}\,d}\,dr\lesssim d^{-2},\quad d=|x-y|.
\]
The scalar $L^2$ operator norm is at most $\norm{f}_\infty$ by positivity and self-adjointness. The vector-valued Calder\'on--Zygmund theorem on UMD spaces \cite{Figiel,HNVW} transfers these bounds to $L^p(Y)$. The scalar and vector-valued calculi coincide on finite tensors by the resolvent representation. The usual convergence lemma \cite{Haase} gives the bounded calculus on each positive sector angle. Thus (1) implies (3), and (3) implies (4). If $Y$ is UMD, bounded imaginary powers identify the half-domain with the complex midpoint; \eqref{eq:domainchange} and Theorem~\ref{thm:midpoint} give both Kato inclusions.

\pstep{Step 5: (4) implies UMD, by freezing the coefficient} At a Lebesgue point $x_0$ of $a$, put $a_\epsilon(x)=a(x_0+\epsilon x)$, $a_0=a(x_0)$, and $B_\epsilon=\epsilon^2-\partial_x a_\epsilon\partial_x$. Along a sequence $\epsilon\downarrow0$, $a_\epsilon\to a_0$ almost everywhere. On scalar $L^2$, $B_\epsilon\to B_0=-a_0\partial_x^2$ in strong resolvent sense: subtract the weak equations at parameter $-1$ and use coercivity to bound their solution difference in $H^1$ by $C(\norm{(a_\epsilon-a_0)v_0'}_2+\epsilon^2\norm{v_0}_2)\to0$. Here $v_0=(1+B_0)^{-1}f$. The limit has no zero eigenvector. Thus $B_\epsilon^{i\gamma}f\to B_0^{i\gamma}f$ in scalar $L^2$: first restrict to a compact spectral interval in $(0,\infty)$, then remove the cutoff by tightness of the scalar spectral measures and absence of an atom at zero. Dilation transfers (4) to the $B_\epsilon$ with the same constants. Testing finite tensors against finite-tensor dual tests passes the estimates to $B_0^{i\gamma}$, uniformly for $0<\gamma\le1$. The Guerre-Delabri\`ere criterion \cite{GD} (see \cite[Vol.~II, Corollary 10.5.2]{HNVW}) gives UMD.

\pstep{Step 6: (5) implies UMD} Dilation gives a uniform bound for $T_\epsilon=a_\epsilon\partial_x B_\epsilon^{-1/2}$ on $L^p(Y)$. To pass to the limit on scalar $L^2$, fix $\chi\in C_c((0,\infty))$. The functions $v_\epsilon=B_\epsilon^{-1/2}\chi(B_\epsilon)f$ converge in $L^2$ by spectral convergence; their derivatives are uniformly bounded in $L^2$ by the scalar form energy. Hence $v_\epsilon'\rightharpoonup v_0'$ and $a_\epsilon v_\epsilon'\rightharpoonup a_0v_0'$ (test against $a_\epsilon h\to a_0h$ in $L^2$). Remove $\chi$ using $\norm{T_\epsilon}_{2\to2}\le\sqrt\Lambda$ and the same spectral-measure argument. We obtain the weak scalar limit $T_0=\sqrt{a_0}\partial_x|\partial_x|^{-1}$. The finite-tensor dual tests again transfer the uniform $L^p(Y)$ estimate to $T_0$. This is the Hilbert transform up to a nonzero factor.

\pstep{Step 7: (6) implies UMD} There is a direct positive-power argument, with no dual-domain identification. The dilated estimate is
\[
 \norm{B_\epsilon^{1/2}v}_{L^p(Y)}\lesssim\norm{v'}_{L^p(Y)}+\epsilon\norm{v}_{L^p(Y)}.
\]
For scalar $v\in C_c^\infty$, the energy identity gives
\[
 \norm{B_\epsilon^{1/2}v}_2^2=\epsilon^2\norm{v}_2^2+\int a_\epsilon|v'|^2\longrightarrow a_0\norm{v'}_2^2.
\]
Moreover, $B_\epsilon^{1/2}v\rightharpoonup B_0^{1/2}v$. Indeed, set $\psi(t)=\sqrt t/(1+t)\in C_0([0,\infty))$. The scalar strong resolvent convergence gives $\psi(B_\epsilon)h\to\psi(B_0)h$ strongly in $L^2$, and
\[
 (B_\epsilon^{1/2}v,(1+B_\epsilon)^{-1}h)_2=(v,\psi(B_\epsilon)h)_2\longrightarrow(v,\psi(B_0)h)_2.
\]
The latter is $(B_0^{1/2}v,(1+B_0)^{-1}h)_2$. Because $(1+B_\epsilon)^{-1}h\to(1+B_0)^{-1}h$ strongly and the square-root images are uniformly bounded in $L^2$, the convergence holds against the fixed limiting tests; these are dense in $L^2$. Together with weak convergence, the scalar energy-norm convergence gives strong $L^2$ convergence of the square-root images. For finite-tensor $v$ the uniform estimate therefore yields $\norm{|\partial_x|v}_p\lesssim\norm{v'}_p$. Derivatives of smooth compactly supported finite tensors are dense in $L^p(Y)$: for a scalar compactly supported smooth $g$, subtract $(\int g)R^{-1}\eta(\cdot/R)$ with $\int\eta=1$; the correction tends to zero in $L^p$ and the resulting zero-integral function has a compactly supported primitive. Thus the Hilbert transform, which sends $v'$ to $|\partial_x|v$ up to sign, is bounded. This proves (6) implies UMD. Throughout these limiting arguments scalar and Bochner powers agree on common finite-tensor inputs by the consistent resolvents and closed fractional calculus. No full Bochner dual identification is required.
\end{proof}

The weak isomorphism, scalar recovery and Theorem~\ref{thm:twolevel} now give the exact Banach Sobolev triple in the UMD case:
\[
 D(A_a^{1/2})=W^{1,p},\quad X_{-1/2}(A_a)=W^{-1,p},\quad
 [W^{-1,p},W^{1,p}]_{1/2}=L^p.
\]
The interpolation identity is intrinsic, and its converse holds independently of the specified operator by Theorem~\ref{thm:midpoint}. The full weak inversion, by contrast, holds for every $Y$.

\subsection{Why dimension one is special}\label{sec:dimension}
For $d\ge2$, define $W^{-1,p}(\R^d;Y)$ by $f_0+\operatorname{div}g$ with the infimum norm over $L^p$ representations. The constant shifted Laplacian is a weak isomorphism $W^{1,p}\to W^{-1,p}$ if and only if $Y$ is UMD. In fact one obtains necessity from an a priori inequality for any single real bounded uniformly elliptic matrix coefficient $a(x)$ acting componentwise in $Y$:
\begin{proposition}[Higher dimensions]\label{prop:dimension}
Let $d\ge2$, let $1<p<\infty$, and suppose $a$ is a bounded measurable real uniformly elliptic $d\times d$ matrix. If, for smooth finite tensors,
\[
 \norm{u}_{W^{1,p}}\le C\norm{(I-\operatorname{div}a\nabla)u}_{W^{-1,p}},
\]
then $Y$ is UMD.
\end{proposition}
\begin{proof}
Freeze at a common Lebesgue point and dilate. If $-\operatorname{div}(a_0\nabla u)=\operatorname{div}g$, the rescaled inequality and the derivative-defined norm give
\[
 \norm{\nabla u}_p\lesssim \norm{g}_p+\norm{(a_\varepsilon-a_0)\nabla u}_p+\varepsilon\norm{u}_p.
\]
The error tends to zero along an almost-everywhere convergent sequence. This applies to finite-tensor Schwartz tests by approximation in $W^{1,p}$. Choose $u$ by Fourier inversion with $\widehat g$ smooth and supported away from zero. The estimate bounds the second-order multiplier $\xi_i\xi_j/(\xi^{\mathsf T}a_0\xi)$. Such tests are dense in $L^p$ for $1<p<\infty$, using smooth approximate identities and removing low frequencies. For $d\ge2$ an appropriate multiplier is even, smooth, homogeneous of degree zero and nonconstant. The theorem of Geiss, Montgomery-Smith and Saksman \cite{GMS} gives UMD. In the constant Laplacian case UMD conversely gives the inverse using the usual first- and second-order multipliers of $(I-\Delta)^{-1}$. In dimension one the second-order multiplier is constant in the homogeneous limit, so the argument has no such consequence.
\end{proof}
The proposition is only a necessity result for rough higher-dimensional coefficients. Even scalar elliptic regularity imposes restrictions on $p$ there. This explains why a higher-dimensional gradient--divergence Dirac resolvent already requires UMD in the constant-coefficient model, whereas the one-dimensional signed inverse does not.

\begin{remark}[Two limitations]\label{rem:limitations}
For infinite-dimensional systems, uniform positivity of the real part and even norm-continuous commuting operator-valued coefficients do not guarantee Kato recovery; see Proposition~\ref{prop:operatorvalued}. At the scalar endpoint $p=1$ the forward pointwise estimate remains true, but the reverse Sobolev inclusion fails (Proposition~\ref{prop:endpoint}). Neither observation contradicts the exact interior-exponent theorem.
\end{remark}

\section{Lions--Magenes: the exact weak time trace}\label{sec:trace}\label{sec:composition}
Theorem~\ref{cl:trace} says that Hilbert energy functions are continuous with values in the pivot space and that every element of the pivot space is such a value. For Banach-valued functions the trace space of the energy class can be computed for every $Y$; in the quadratic case it is a Besov space of order zero. Comparing it with $L^2(\R;Y)$ in the two directions gives the two martingale properties of Theorem~\ref{thm:D}.

For $1<p,q<\infty$ and $0<T<\infty$, put
\[
 \mathcal E_{p,q}(Y)=W^{1,q}(0,T;W^{-1,p}(Y))\cap L^q(0,T;W^{1,p}(Y)).
\]
The real interpolation trace theorem of Lions--Peetre and its standard Banach-valued formulation \cite{LionsPeetre,Amann} give continuous evaluation onto $(W^{-1,p},W^{1,p})_{1-1/q,q}$. In particular the time representative is continuous with values in this space. The first-order Green isomorphism $I+\partial_x$ and the usual scalar convolution estimates for the inhomogeneous Besov norms give
\begin{equation}\label{eq:weaktrace}
 \operatorname{Tr}\mathcal E_{p,q}=B^{1-2/q}_{p,q}(\R;Y),\qquad
 \mathcal E_{p,q}\hookrightarrow C([0,T];B^{1-2/q}_{p,q}).
\end{equation}
No UMD hypothesis is needed. We use the norm $\|(2^{sk}\|\Delta_k f\|_{L^p})_{k\ge0}\|_{\ell^q}$, with smooth dyadic cutoffs $\Delta_k$. The identity follows from $(L^p,W^{2,p})_{s/2,q}=B^s_{p,q}$, $0<s<2$, and the isomorphism $I+\partial_x:B^s_{p,q}\to B^{s-1}_{p,q}$. These facts follow by convolution and the $K$-functional estimates, and hold for arbitrary Banach value spaces \cite{BL,HM}.

\subsection{The martingale geometry}
Martingale type $2$ and cotype $2$ were introduced in Definition~\ref{def:martingale}. Recall that by Pisier's theorem they are equivalent to the existence of equivalent norms that are $2$-uniformly smooth, respectively $2$-uniformly convex, and that they are dual to each other on $Y$ and $Y^*$. The order-zero Besov characterization of martingale cotype is classical \cite{Xu,MTX,HM}. The following argument also supplies the type-side statement and the warped-grid estimate needed for trace transmission.
\begin{lemma}[Besov norm on a quasi-dyadic grid]\label{lem:haar}
Let $\mathcal I_j$, $j\ge0$, be nested partitions of $\R$ into intervals of lengths between $c2^{-j}$ and $C2^{-j}$. Write $E_j$ for interval averages and $D_0=E_0$, $D_j=E_j-E_{j-1}$ for $j\ge1$. For $g\in L^2(\R;Y)$,
\begin{equation}\label{eq:haar}
 \norm{g}_{B^0_{2,2}}\asymp_{c,C}
 \left(\sum_{j\ge0}\norm{D_jg}_2^2\right)^{1/2},
\end{equation}
with both sides allowed to be infinite.
\end{lemma}
\begin{proof}
\pstep{Step 1: almost orthogonality} Let $\Delta_k$ be a smooth Fourier resolution with companion cutoff $\widetilde\Delta_k$ equal to one on its support. We claim
\[
 \norm{D_j\widetilde\Delta_k}_{2\to2}+\norm{\Delta_kD_j}_{2\to2}\lesssim 2^{-|j-k|/2}.
\]
For $j>k$, the interval Poincar\'e estimate gives $\norm{D_jv}_2\lesssim 2^{-j}\norm{v'}_2$, and $\widetilde\Delta_k$ has derivative kernel of $L^1$ norm $O(2^k)$. For $k>j$, the mean-zero kernel $\psi_k$ gives the interval averaging kernel $|I|^{-1}\int_I\psi_k(s-y)\,ds$ for $x\in I$. Its absolute integral in $y$ is at most $C2^{-k}/|I|$, using the $L^1$ norm of the antiderivative of $\psi_k$. Its integral in $x$ is at most $\norm{\psi_k}_1$. The scalar Schur estimate yields $O(2^{(j-k)/2})$, and differencing adjacent levels gives the claim. For the reversed order apply the just-proved forward estimate with the transposed convolution kernel on $Y^*$, and use norming finite-tensor dual tests. This does not require a Bochner dual identification. Coarse scales are covered by the uniform convolution and averaging bounds.

\pstep{Step 2: summation} Now use $g=\sum_k\widetilde\Delta_k\Delta_kg=\sum_jD_jg$ in $L^2$ and convolution by the summable geometric sequence in the scale indices. The first convergence follows from the smooth approximate identity; the second follows by approximation with continuous compactly supported finite tensors and the contraction of the expectations. This proves both estimates. No unconditional expansion in $L^2(Y)$ is asserted.
\end{proof}

\begin{theorem}[Lions--Magenes traces and martingale geometry]\label{thm:lm}
Let $Y$ be an arbitrary complex Banach space, $X=L^2(\R;Y)$, and $\mathcal E=\mathcal E_{2,2}(Y)$. Then
\begin{align*}
 \mathcal E\hookrightarrow C([0,T];X)&\iff Y\text{ has martingale type two},\\
 X\hookrightarrow\operatorname{Tr}\mathcal E&\iff Y\text{ has martingale cotype two}.
\end{align*}
Both properties hold if and only if $Y$ is Hilbertian.
\end{theorem}
\begin{proof}
\pstep{Step 1: reduction to two embeddings} By \eqref{eq:weaktrace} the trace is $B^0_{2,2}$. The two assertions are precisely the two inclusions between this space and $L^2(Y)$, since time evaluation is onto the trace space. By Lemma~\ref{lem:haar} these are the two dyadic martingale inequalities.

\pstep{Step 2: the dyadic inequalities are necessary and sufficient} Necessity follows by representing finite dyadic martingales on a unit interval and extending their terminal values by zero; the mean term is included. Sufficiency follows for smooth finite tensors by the martingale inequalities applied to the standard nested partitions (sum over unit intervals), and then by completion. In the type direction the $L^2$ limit represents the same distribution; in the cotype direction $L^2$ convergence and the estimate for differences identify the Besov limit.

\pstep{Step 3: from dyadic to general martingales} The dyadic inequalities characterize the general martingale properties by the standard dyadic form of Pisier's renorming theorem \cite{Pisier,HNVW}. For instance, if the dyadic type constant is $M$, the function
\[
 |y|^2=\sup_{(d_j)}\bigl\{\E\|y+\textstyle\sum d_j\|^2-M^2\textstyle\sum\E\|d_j\|^2\bigr\}
\]
defines an equivalent squared norm, with the supremum over finite dyadic differences starting after the initial constant. Attaching almost extremal martingales to the two branches of an initial difference $\pm z$ gives $(|y+z|^2+|y-z|^2)/2\le |y|^2+M^2\|z\|^2$. Thus this norm is 2-uniformly smooth. The duality of the dyadic inequalities (test finite dyadic differences against their dual differences using conditional expectations) gives the cotype conclusion as well.

\pstep{Step 4: both properties} Both properties imply ordinary type and cotype two, hence Hilbertianity by Kwapie\'n \cite{Kwapien}. The Hilbertian converse is immediate.
\end{proof}
\begin{corollary}[The real midpoint]\label{thm:real}
For nonzero $Y$, $1<p<\infty$ and $1\le q\le\infty$,
\[
 (W^{-1,p}(Y),W^{1,p}(Y))_{1/2,q}=L^p(Y)
 \iff p=q=2\text{ and }Y\text{ is Hilbertian}.
\]
\end{corollary}
\begin{proof}
By the first-order isomorphism this is equivalent to $(L^p,W^{2,p})_{1/2,q}=W^{1,p}$. For separated positive frequencies $n_j$ take packets $n_j^{-1}\eta_R(x)e^{in_jx}y_j$, where $\eta_R=R^{-1/p}\eta(x/R)$ and $\eta$ is a normalized band-limited Schwartz function. Smooth Fourier cutoffs give a Besov norm comparable to $(\sum\|y_j\|^q)^{1/q}$ (or the supremum). Choose $n_j$ increasingly separated, and take broad envelopes. The derivative norm approaches the Steinhaus sum norm $(\E\|\sum\zeta_j y_j\|^p)^{1/p}$ by the same finite-frequency averaging as in Section~\ref{sec:midpoint}. Equal nonzero $y_j$ force $q=2$ by scalar Khintchine. Separating the envelopes spatially, instead, yields a derivative norm of order $N^{1/p}$ while the Besov norm stays of order $N^{1/2}$, forcing $p=2$. Theorem~\ref{thm:lm} identifies the remaining geometry. Conversely Plancherel and Hilbert interpolation give equality. Packet separation and all cutoff estimates use integrable scalar convolution kernels only.
\end{proof}
\begin{remark}[The role of the time exponent]\label{rem:roleofq}
For nonzero $Y$, at $q>2$ the positive trace smoothness in \eqref{eq:weaktrace} ensures continuity in $L^p$ but not admissibility of every $L^p$ datum. At $q<2$ the negative smoothness ensures admissibility of every such datum, but not continuity of every energy function. At the critical exponent $q=2$, Theorem~\ref{thm:lm} splits the two classical Hilbert conclusions.
See Figure~\ref{fig:exponents}.
\end{remark}

\section{Weak parabolic equations: two dual energy estimates}\label{sec:weakpde}
The two trace properties of Theorem~\ref{thm:lm} are properties of a function space. This section shows that each of them is equivalent to an estimate for the parabolic equation itself, for every measurable coefficient: the energy bound for initial data, and the uniform bound for forcing in divergence form. The two estimates are dual to each other.

We now use the trace results in the equation itself. Let $a=a(t,x)$ be real measurable on $(0,T)\times\R$, with $0<\lambda\le a\le\Lambda$. Write $S_a(t,s)$ for the scalar evolution family of
\begin{equation}\label{eq:parabolic}
 u_t+u-\partial_x(a(t,x)u_x)=f,
\end{equation}
and use the same notation for its extension to $X=L^2(\R;Y)$. Scalar variational theory \cite{Lions61} gives the evolution family. Testing negative parts and upper truncations gives positivity and the scalar $L^\infty$ maximum principle. Testing the equation in scalar $L^2$ gives $\|S_a(t,s)\|_{2\to2}\le e^{-(t-s)}$. For finite tensors $h$, positivity and norming scalar dual tests imply pointwise $\|S_a(t,s)h\|_Y\le S_a(t,s)\|h\|_Y$. Thus the same $L^2$ contraction extends by density to every $Y$. Strong continuity in $t$ follows from scalar variational continuity on finite tensors and the contraction. No UMD is used here. All solutions and adjoint solutions below can first be formed for finite-tensor data; these lie in finite-dimensional spaces, so scalar variational theory applies component by component.

\begin{theorem}[Two dual energy estimates]\label{thm:dualPDE}
Fix any such scalar coefficient and $0<T<\infty$. The following are exact classifications, with constants allowed to depend on $Y,T,\lambda,\Lambda$.
\begin{enumerate}
\item The homogeneous estimate
\begin{equation}\label{eq:initialenergy}
 \|\partial_x S_a(\cdot,0)h\|_{L^2(0,T;X)}\le C\|h\|_X\qquad(h\in X)
\end{equation}
holds if and only if $Y$ has martingale cotype two. In this case the homogeneous solution belongs to $\mathcal E$, and the estimate is uniform over all $a$ in the ellipticity class.
\item Let $u$ solve \eqref{eq:parabolic} with $f=\partial_x g$, $u(0)=0$, initially for finite-tensor $g\in L^2(0,T;X)$. Then
\begin{equation}\label{eq:forcingenergy}
 \sup_{0\le t\le T}\|u(t)\|_X\le C\|g\|_{L^2(0,T;X)}
\end{equation}
holds if and only if $Y$ has martingale type two; even the estimate at $T$ implies necessity. The bound gives a continuous extension into $C([0,T];X)$ for arbitrary such $g$, uniformly in $a$.
\end{enumerate}
Both estimates hold for one fixed coefficient if and only if $Y$ is Hilbertian. In (2) outside the full weak regularity regime the extended solution is understood by transposition, not asserted to have its gradient in $L^2(0,T;X)$.
\end{theorem}
\begin{proof}
\pstep{Step 1: cotype $2$ implies the homogeneous estimate} Choose an equivalent 2-uniformly convex norm $|\cdot|$ on $Y$ and let $\Phi(y)=\frac12|y|^2$. For some $\gamma>0$, on the underlying real space,
\[
 \Phi(y+z)+\Phi(y-z)-2\Phi(y)\ge 2\gamma|z|^2.
\]
First take bounded smooth data with values in a finite-dimensional subspace $F$. Remove damping by $v(t)=e^t S_a(t,0)h$. On $F$ convolve $\Phi$ with an even smooth mollifier and subtract its value at zero, obtaining $\Phi_\varepsilon$. It is smooth, even, and $D^2\Phi_\varepsilon(y)[z,z]\ge 2\gamma|z|^2$. Test the finite-dimensional weak equation with $D\Phi_\varepsilon(v)$, interpreted using any Euclidean coordinates on $F$. The scalar maximum principle bounds $v$ in norm, so the regularized derivative is Lipschitz on its range, vanishes at zero, and belongs to the test energy class. The chain rule follows by smoothing in time and passing to the limit (strong convergence of the functions, boundedness of the spatial derivatives of the test functions and weak convergence in the test energy space). We obtain
\[
 \int\Phi_\varepsilon(v(t))\,dx +2\gamma\lambda\int_0^t\!\int |v_x|^2\,dx\,ds
 \le \int\Phi_\varepsilon(h)\,dx.
\]
To pass to the limit, $0\le\Phi_\varepsilon(y)\le C_F|y|^2$ uniformly in $\varepsilon$: for $|y|\lesssim_F\varepsilon$ use homogeneity of the original square and the bounded Hessian of its regularization at scale one, and otherwise use its quadratic growth. The constant $C_F$ is only used for dominated convergence on the fixed $F$. After $\varepsilon\downarrow0$ we get the dimension-independent estimate
\begin{equation}\label{eq:convexenergy}
 \tfrac12\|v(t)\|_{L^2(|\cdot|)}^2+2\gamma\lambda\int_0^t\|v_x(s)\|_{L^2(|\cdot|)}^2\,ds\le\tfrac12\|h\|_{L^2(|\cdot|)}^2.
\end{equation}
Differences of finite-tensor solutions satisfy the same homogeneous equation; density and completeness extend this to all $h\in X$. The equation controls $u_t\in L^2(V_-)$ because $u_t=-u+\partial_x(a u_x)$, with $V_-=W^{-1,2}(Y)$. The resulting $u$ has the stated trace, by contraction continuity. This proves sufficiency in (1) including uniformity.

\pstep{Step 2: the homogeneous estimate implies cotype $2$} Conversely \eqref{eq:initialenergy}, contraction and the equation place every such solution in $\mathcal E$, with norm bounded by $C_T\|h\|_X$. Therefore $X\hookrightarrow\operatorname{Tr}\mathcal E$, and Theorem~\ref{thm:lm} gives martingale cotype two.

\pstep{Step 3: divergence forcing and type $2$, by duality} For a terminal datum $h\in L^2(\R;Y^*)$ of finite-tensor form, let $v(s)=S_a(t,s)^*h$ denote the componentwise scalar backward solution on $[0,t]$. Scalar variational integration by parts gives the exact bilinear identity
\begin{equation}\label{eq:transposition}
 \langle u(t),h\rangle=-\int_0^t\int_{\R}\langle g(s,x),v_x(s,x)\rangle\,dx\,ds.
\end{equation}
If $Y$ has martingale type two, its dual has martingale cotype two. The backward homogeneous estimate (1), applied to the reversed coefficient, bounds $\|v_x\|_{L^2(L^2(Y^*))}\le C\|h\|_{L^2(Y^*)}$, uniformly for $t\le T$. Norming dual tests give \eqref{eq:forcingenergy}. Finite-tensor solutions are continuous in $X$, so their uniform limits define the stated transposition solution. Conversely suppose the terminal bound at $T$ holds. Test \eqref{eq:transposition} with arbitrary finite-tensor $g$ and take the supremum over the unit ball of $L^2(L^2(Y))$. These tests norm every Bochner $L^2(Y^*)$ function by approximation by simple functions and Hahn--Banach. Thus the terminal estimate implies the homogeneous backward gradient bound for finite-tensor $h$. Density extends this estimate to all $L^2(Y^*)$ data, and (1) shows $Y^*$ has martingale cotype two. Duality gives martingale type two of $Y$. In particular the proof does not identify the entire dual of a Bochner space without its necessary hypotheses. The final assertion follows from Theorem~\ref{thm:lm}.
\end{proof}
By applying \eqref{eq:initialenergy} at each starting time, Minkowski's inequality and the equation give the full weak energy estimate for $f=f_0\in L^2(0,T;X)$ and $u(0)=h\in X$ under martingale cotype two:
\[
 \|u_t\|_{L^2(V_-)}+\|u\|_{L^2(V)}\le C_T(\|h\|_X+\|f_0\|_{L^2(X)}).
\]
The weak solution is unique in the energy class: apply each $y^*\in Y^*$ and use scalar variational uniqueness. This is actual weak solvability outside UMD; it is not full negative-space maximal regularity.

\subsection{A squared-norm energy identity}
For Hilbert spaces $u$ itself is the test function in the energy calculation. A 2-uniformly smooth Banach norm admits a different test function. Let $J_Y$ be the real derivative of $\frac12|y|^2$, written as the real part of a complex dual pairing. Its norm equals $|y|$, it is monotone, and it is Lipschitz, as follows from the quadratic smoothness inequality for the squared norm (see \cite{HNVW,Pisier}). Define $\mathcal J(u)(x)=J_Y(u(x))$.
\begin{proposition}[Energy identity in a $2$-smooth norm]\label{prop:energy}
If $Y$ has martingale type two, choose an equivalent 2-uniformly smooth norm. For every $u\in\mathcal E$ the squared $L^2(|\cdot|)$ norm is absolutely continuous and
\begin{equation}\label{eq:energyidentity}
 \frac12\frac{d}{dt}\|u(t)\|_{L^2(|\cdot|)}^2=\operatorname{Re}\langle u_t,\mathcal J(u)\rangle_{W^{-1,2}(Y),W^{1,2}(Y^*)}.
\end{equation}
\end{proposition}
\begin{proof}
The Lipschitz bound for $J_Y$ and the spatial difference-quotient characterization of Sobolev spaces imply $\|\mathcal J(u)\|_{W^{1,2}(Y^*)}\lesssim\|u\|_{W^{1,2}(Y)}$. Here $Y^*$ is reflexive, by the superreflexivity implied by martingale type two; bounded difference quotients therefore identify a Bochner weak derivative. Smooth in time after extension across the endpoints by reflection and a cutoff. The approximations converge strongly in $\mathcal E$, hence uniformly in $X$ by Theorem~\ref{thm:lm}. The Lipschitz map gives strong $L^2(X^*)$ convergence of their test functions; the derivative estimate gives weak convergence in $L^2(W^{1,2}(Y^*))$ (here martingale type two implies superreflexivity, so $Y^*$ has the Radon--Nikodym property and $X^*=L^2(Y^*)$ by Bochner duality). Their time derivatives converge strongly in $L^2(V_-)$, so the integrated chain rule passes to the limit. The right side is integrable, proving absolute continuity and the identity.
\end{proof}
For an energy solution of \eqref{eq:parabolic}, \eqref{eq:energyidentity} yields
\[
 \tfrac12\tfrac{d}{dt}\|u\|_X^2+\|u\|_X^2+\int a\,\operatorname{Re}\langle u_x,\partial_x\mathcal J(u)\rangle=\operatorname{Re}\langle f,\mathcal J(u)\rangle,
\]
where the norm is the chosen renorming. Monotonicity of $J_Y$ gives nonnegative diffusion dissipation. It does not give a uniform quadratic lower bound for that dissipation. For example for real vectors in $\ell^4$, $J(y)_j=|y_j|^2y_j/\|y\|_4^2$. With $y=e_1$, $z=e_1+he_2$,
\[
 \frac{\operatorname{Re}\langle z-y,J(z)-J(y)\rangle}{\|z-y\|_4^2}=\frac{h^2}{\sqrt{1+h^4}}\longrightarrow0.
\]
A norm with a Lipschitz duality map and a uniformly quadratically monotone duality map is both 2-uniformly smooth and 2-uniformly convex; hence the space is Hilbertian. The Hilbert energy method unifies two different properties of Banach geometry. Nevertheless monotonicity alone already gives the usual norm contraction estimate for differences of energy solutions with forcing difference in $L^1(X)$, by applying the identity to their difference and regularizing the square root of its squared norm.

Even without martingale type, the paired identity survives: for $u\in\mathcal E(Y)$ and $v\in\mathcal E(Y^*)$ the distributional trace pairing on $B^0_{2,2}(Y)\times B^0_{2,2}(Y^*)$ is bounded by Cauchy--Schwarz on smooth frequency blocks. Time smoothing and \eqref{eq:weaktrace} then give $(\langle u,v\rangle)'=\langle u_t,v\rangle+\langle u,v_t\rangle$. The trace pairing is not asserted to be an integral of two pivot-valued functions at every time. Applied to forward and backward weak equations, it gives \eqref{eq:transposition} whenever the energy solutions exist. This is the evolution counterpart of paired inverse recovery.

\subsection{Concrete tests on infinite heat systems}
Take $Y=\ell^r$, $1<r<\infty$. The following examples on the circle exhibit the two different directions. Use normalized Haar measure and $k_j=4^j$.

\begin{example}[Initial data without finite energy, $r>2$]\label{ex:initialdata}
Let $r>2$ and $h=(b_j e^{ik_jx})_{j\ge1}$, where $(b_j)\in\ell^r\setminus\ell^2$. Its $X$ norm is $\|(b_j)\|_r$. The homogeneous solution has coordinates $b_j e^{-(1+k_j^2)t}e^{ik_jx}$. Integration of the gradient norm on disjoint intervals $[k_j^{-2},2k_j^{-2}]$ (for sufficiently large $j$) gives $\int_0^T\|u_x\|_X^2\,dt\gtrsim\sum_j|b_j|^2=\infty$. Thus ordinary initial data need not be energy data even for the simplest autonomous heat equation.
\end{example}

\begin{example}[Divergence forcing with unbounded response, $r<2$]\label{ex:forcing}
Let $1<r<2$, $T=1$ and $I_j=(1-2k_j^{-2},1-k_j^{-2})$. For finite $N$, set
\[
 g_N(t,x)=\sum_{j=1}^N b_jk_j\mathbf1_{I_j}(t)e^{ik_jx}e_j.
\]
The intervals are disjoint, so $\|g_N\|_{L^2(X)}=\|(b_j)\|_2$. The solution of $u_t+u-u_{xx}=\partial_xg_N$, $u(0)=0$, satisfies
\[
 u_j(1,x)=ib_j k_j^2e^{ik_jx}\int_{I_j}e^{-(1+k_j^2)(1-s)}\,ds.
\]
The last scalar factor including $k_j^2$ is comparable to one. Hence $\|u(1)\|_X\asymp\|(b_j)\|_r$. With $b_j=N^{-1/2}$ the ratio grows as $N^{1/r-1/2}$. These are explicit PDE manifestations of the opposite trace inclusions, rather than examples of failure of UMD.
\end{example}

\section{Weak evolution and the role of UMD}\label{sec:parabolic}
We turn to maximal regularity in the weak triple for general exponents $1<p,q<\infty$. The Hilbert prototype is Lions's theorem: for $p=q=2$ and scalar values, weak maximal regularity holds for every measurable coefficient. For Banach values we show that UMD is necessary whatever the coefficient (Theorem~\ref{thm:parabolic}), that it is sufficient under relative spatial continuity at arbitrary contrast (Theorem~\ref{thm:relativeweak}), and that for coefficients measurable in both variables the problem reduces to two-valued coefficients (Theorem~\ref{thm:binary}).

In this and the next section, $1<p,q<\infty$, $Y\ne\{0\}$, $X=L^p(\R;Y)$ and the scalar coefficients are real, measurable, and bounded between fixed positive constants $\lambda,\Lambda$. The forcing and initial trace in the weak problem belong to $L^q(W^{-1,p})$ and $B^{1-2/q}_{p,q}$, respectively. Unless otherwise stated the initial datum is zero. We use $\|\cdot\|_{q,p}$ for the norm in $L^q_tL^p_x(Y)$.

Strong maximal regularity means $u_t,A_{a(t)}u\in L^q(0,T;X)$ with $u(t)\in D(A_{a(t)})$ almost everywhere; weak maximal regularity means $u\in W^{1,q}(0,T;W^{-1,p})\cap L^q(0,T;W^{1,p})$. For a fixed spatial coefficient, Theorems~\ref{thm:rough} and \ref{thm:twolevel} transfer the angle-zero calculus to the weak realization on $W^{-1,p}$. On UMD spaces Dore--Venni maximal regularity \cite{DV,HNVW}, followed by the trace theorem, gives
\begin{equation}\label{eq:weakMR}
 \|u_t\|_{L^q(W^{-1,p})}+\|u\|_{L^q(W^{1,p})}
 \lesssim\|f\|_{L^q(W^{-1,p})}+\|h\|_{B^{1-2/q}_{p,q}}.
\end{equation}
The estimate admits spatial point sources in one dimension, since $\delta_0\in W^{-1,p}$. We next establish the converse without assuming autonomy.
For the Poisson semigroup, the necessity of UMD for maximal regularity goes back to Coulhon and Lamberton \cite{CL}.

\begin{theorem}[Weak maximal regularity forces UMD]\label{thm:parabolic}
For any fixed measurable scalar $a(t,x)$ in the ellipticity class, a bound
\begin{equation}\label{eq:parabest}
 \|u_x\|_{q,p}\le C\|u_t+u-\partial_x(au_x)\|_{L^q(W^{-1,p})}
\end{equation}
on all compactly supported smooth finite tensors implies that $Y$ is UMD. In particular, autonomous weak maximal regularity holds if and only if $Y$ is UMD, for every $1<p,q<\infty$.
\end{theorem}
\begin{proof}
\pstep{Step 1: freezing and blow-up} At a parabolic Lebesgue point set $a_\varepsilon(s,y)=a(t_0+\varepsilon^2s,x_0+\varepsilon y)$. Test with $u=v_y(s,y)$, where $v$ is a smooth compactly supported finite tensor. The residual is $v_y+\partial_x[\varepsilon^{-1}(v_s-a_\varepsilon v_{yy})]$. Divide the estimate by $\varepsilon^{2/q+1/p-1}$ and let $\varepsilon\downarrow0$. Boundedness and local convergence in measure of the coefficients give convergence in the mixed norm on each fixed compact support. Thus $\|v_{yy}\|_{q,p}\lesssim\|v_s-a_*v_{yy}\|_{q,p}$ for the positive Lebesgue value $a_*$. Schwartz approximation and division by the heat symbol away from the origin give boundedness of $m(\tau,\xi)=\xi^2/(i\tau+a_*\xi^2)$ on the mixed norm.

\pstep{Step 2: transference to martingale transforms} Take a finite polynomial martingale difference sequence $d_j(\theta_1,\ldots,\theta_j)$ on a product torus and a subset $J$ of its levels. Substitute $\theta_j=L^j x+\tau_j t$, with $\tau_j=0$ for $j\in J$ and $\tau_j=L^{2j+1}$ otherwise. For any Fourier term with last nonzero index $j$, the symbol $a_*m$ tends to $\mathbf1_J(j)$ as the integer $L\to\infty$. The multiplier inequality transfers to each finite torus polynomial by broad product Schwartz envelopes with Fourier supports shrinking to zero: on each of the finitely many nonzero frequency supports, the symbol and all fixed rescaled derivatives converge to its value at the carrier. The resulting error in mixed norm tends to zero. The normalized envelope norms tend to the torus norms by periodic averaging in the two variables. For fixed time, the spatial $p$-th norm averages converge to the product-torus $p$-th norm, uniformly in the time phases. Indeed approximate the continuous function given by the $p$-th power of the norm on the product torus by a trigonometric polynomial; there is no bounded-order nontrivial relation among $L^j$ for large $L$. The outer $q$-norm therefore does not change the limiting martingale norm. It follows that $\|\sum_{j\in J}d_j\|_{L^p(Y)}\lesssim\|\sum_jd_j\|_{L^p(Y)}$. Arbitrary deterministic signs follow by taking twice the projection minus the identity. Approximation of Paley--Walsh differences proves UMD. The autonomous converse is \eqref{eq:weakMR}.
\end{proof}

\begin{remark}[Small contrast and time changes]\label{rem:smallcontrast}
For general measurable coefficients a small-contrast condition is immediate: for $c=(\lambda+\Lambda)/2$, $\delta=(\Lambda-\lambda)/(\Lambda+\lambda)$, let $M_{p,q}(Y)$ be the norm of the causal multiplier $\partial_x(\partial_t+1-\partial_x^2)^{-1}\partial_x$ on the whole-line mixed norm. It is finite for UMD $Y$. The gradient feedback for diffusion $c$ has norm at most $\delta M_{p,q}(Y)$; if this is less than one, a Neumann series proves weak maximal regularity. At the quadratic Hilbert point $M_{2,2}=1$. A separate positive case is $a(t,x)=c(t)a_0(x)$, by scalar time change.
\end{remark}

\subsection{Relative spatial continuity}
The next theorem substantially enlarges the class $a(t,x)=c(t)a_0(x)$ of Remark~\ref{rem:smallcontrast}, without restricting the contrast.
\begin{theorem}[Relative spatial continuity]\label{thm:relativeweak}
Suppose $a(t,x)=a_0(x)b(t,x)$, where $a_0$ is any fixed real uniformly positive bounded scalar coefficient and $b$ has positive upper and lower bounds. Assume $b$ has a common uniform spatial modulus of continuity for almost every time. Then the weak problem has maximal $L^q$ regularity if and only if $Y$ is UMD. The bounds are uniform with the reference ellipticity bounds, bounds on $b$, its common modulus, and $p,q,Y,T$ fixed. No temporal continuity is required.
\end{theorem}
We will use the same assembly estimate here and for strong evolution. It is important that the scalar time changes may vary from one localization interval to another.
\begin{lemma}[Assembly with independent time changes]\label{lem:timeassembly}
Let $L_0=-\partial_x(a_0\partial_x)$ and let $c_j(t)$ be measurable with common positive upper and lower bounds. On the genuine sum $\mathbb X=\ell^p_j(L^p_x(Y))$, for $Y$ UMD and $\mu\ge1$, the zero-initial solutions of
\[
 (w_j)_t+\mu w_j+c_j(t)L_0 w_j=f_j+\partial_x g_j
\]
satisfy, with norms in $L^q_t(\mathbb X)$,
\begin{align}
 \|w_x\|+\sqrt\mu\|w\|&\lesssim\|g\|+\mu^{-1/2}\|f\|,\label{eq:assemblyweak}\\
 \|L_0w\|+\mu\|w\|&\lesssim\|f\|\qquad(g=0).\label{eq:assemblystrong}
\end{align}
The constants are independent of the number of copies and of the time changes.
\end{lemma}
\begin{proof}
\pstep{Step 1: semigroup bounds} The reference propagator is $e^{-\mu(t-s)}S_0(\int_s^t c_j)$ for $s<t$, with $S_0(r)=e^{-rL_0}$. The scalar resolvent estimates of Lemma~\ref{lem:green}, without mass and with parameter $z$ off the negative ray, give $\|S_0(r)\|\lesssim1$, $\|\partial_x S_0(r)\|+\|S_0(r)\partial_x\|\lesssim r^{-1/2}$ by the semigroup contour. Analyticity gives $\|L_0 S_0(r)\|\lesssim r^{-1}$. Factoring at intermediate times gives $\|\partial_x S_0(r)\partial_x\|\lesssim r^{-1}$ and a derivative in $r$ bounded by $Cr^{-2}$; the same derivative bound holds for $L_0S_0(r)$.

\pstep{Step 2: the case $q=p$, by a change of time} In each component change time by $\tau=\int_0^t c_j$. The resulting equation has autonomous diffusion and mass $\mu/c_j(t)$, plus forcing divided by $c_j$. The explicit propagator and the integrable kernels $e^{-c\mu r}$, $r^{-1/2}e^{-c\mu r}$ bound $\sqrt\mu\|w_j\|$ by the right side of \eqref{eq:assemblyweak}, and bound $\mu\|w_j\|$ by $\|f_j\|$ when $g_j=0$. Compare with the autonomous mass-$\mu$ equation and put the mass difference on the right. The weak and strong autonomous estimates at mass $\mu$ follow by dilation from the mass-one estimates with constants uniform in the ellipticity class (Theorems~\ref{thm:rough}, \ref{thm:twolevel} and \eqref{eq:weakMR}). For a divergence forcing the scaled gradient bound is $C(\|g_j\|+\mu^{-1/2}\|f_j\|)$, so the variable mass error is paid by the preceding bound. This proves the two estimates at exponent $p$, and summing $p$-th powers proves boundedness on $L^p_t(\mathbb X)$.

\pstep{Step 3: extrapolation in $q$} The only singular time kernels are the diagonal families with entries
\[
 e^{-\mu(t-s)}\partial_x S_0\left(\int_s^t c_j\right)\partial_x,
 \qquad e^{-\mu(t-s)}L_0S_0\left(\int_s^t c_j\right)
\]
for $s<t$, zero otherwise. Their operator norms on $\mathbb X$ are bounded by $C/|t-s|$. Away from the diagonal the preceding derivative bounds and the Lipschitz time primitives give a difference bound $C|h|/|t-s|^2$ in either variable for $2|h|<|t-s|$. The constants are uniform in $\mu$ since $\mu e^{-\mu r}\lesssim r^{-1}$. Banach-valued Calder\'on--Zygmund extrapolation in time (the operator-norm H\"ormander bounds together with boundedness at one exponent, see \cite{HNVW}) gives boundedness at every $1<q<\infty$. The remaining kernels are integrable in time with the scaled bounds already used. This proves the lemma, first for finite arrays and then by density. All uses of semigroup gradient kernels can initially be made on scalar smooth tests and finite tensors; distributional extension gives the stated operators.
\end{proof}
\begin{proof}[Proof of Theorem~\ref{thm:relativeweak}]
Necessity is Theorem~\ref{thm:parabolic}.

\pstep{Step 1: localization and freezing} For sufficiency use a smooth partition of unity $\chi_j$ with uniformly bounded overlap on intervals of diameter $O(h)$, and freeze $b$ at the center $x_j$: $c_j(t)=b(t,x_j)$. In the following estimate first replace the mass one by a large $\mu$. Represent the forcing as $f_0+\partial_xg$ using the bounded first-order Green inverse, and set $w_j=\chi_j u$. The localized equation with reference $c_j a_0$ has residual
\begin{align*}
 &\chi_j f_0-\chi_j'g-\chi_j'a u_x\\
 &\quad+\partial_x\{\chi_jg+(a-c_ja_0)\chi_j u_x-c_ja_0\chi_j' u\}.
\end{align*}
This identity is distributional; no derivative of $a_0$ is taken.

\pstep{Step 2: absorption} Apply \eqref{eq:assemblyweak}. The bounded overlap and reconstruction give
\begin{align*}
 \|u_x\|_{q,p}+\sqrt\mu\|u\|_{q,p}
 &\le C(\|g\|_{q,p}+\mu^{-1/2}\|f_0\|_{q,p})+C\omega_b(Ch)\|u_x\|_{q,p}\\
 &\quad+C_h(\mu^{-1/2}\|u_x\|_{q,p}+\|u\|_{q,p}+\mu^{-1/2}\|g\|_{q,p}).
\end{align*}
First take $h$ small to absorb the oscillation, then $\mu$ large to absorb the cutoff errors. The equation bounds $u_t$ in $L^q(W^{-1,p})$.

\pstep{Step 3: the method of continuity} Along $a_\theta=a_0(1-\theta+\theta b)$ the bounds are uniform. The method of continuity on the fixed zero-initial space $\mathcal E_{p,q}$ gives invertibility, starting from the autonomous case. Exponential multiplication removes the auxiliary mass on $(0,T)$. Arbitrary admissible initial data follow by subtracting an extension of the trace. The same proof requires only one uniform localization scale at which the relative oscillation is sufficiently small.
\end{proof}

\subsection{Coefficients measurable in both variables}\label{sec:binary}
Without a common relative modulus of continuity the situation changes, already for scalar-valued functions. For $Y=\mathbb C$ and $p=q=2$, weak maximal regularity holds for every measurable coefficient, by Lions's theorem. Away from the exponent $2$ this is no longer true. Krylov \cite{Krylov16} showed that for every $p\notin[3/2,3]$ there are measurable coefficients for which unique solvability in the natural Sobolev classes with zero initial data fails, both for the nondivergence equation $u_t=au_{xx}+f$ and for its divergence-form counterpart, whereas for a given ellipticity ratio the $L^p$ estimates do hold for $p$ sufficiently close to $2$. Dong and Li \cite{DongLi} made this quantitative: for $\kappa\le a\le\kappa^{-1}$ the estimates hold when $|p-2|<c\kappa$, with an absolute constant $c$, and they fail at $p_+=2/(1-\kappa)$ and, by duality, at $p_-=2/(1+\kappa)$. Since the classes of coefficients decrease as $\kappa$ increases, the estimate at an exponent $p\ge p_+$ fails as well. In the normalization $\lambda\le a\le\Lambda$ used here, $\kappa=(\lambda/\Lambda)^{1/2}$ after a constant rescaling of time. Thus weak maximal regularity that is uniform over the whole ellipticity class can be expected only in a window of exponents around $2$ whose width is governed by the contrast. The Neumann series of Remark~\ref{rem:smallcontrast} covers the complementary regime, in which the exponents are fixed and the contrast is small. Theorem~\ref{thm:binary} below shows that, for every value space, the window is determined by two-valued coefficients, and in fact by a single one.

In one dimension an exact reduction to a nondivergence equation makes clear what such an estimate involves. Full weak maximal regularity for $u_t+u-\partial_x(au_x)=f$ is equivalent, on UMD spaces, to full strong regularity for the nondivergence equation $v_t+v-av_{xx}=g$ on $W^{1,q}_tL^p_x\cap L^q_tW^{2,p}_x$ with zero initial data. For divergence forcing differentiate the nondivergence solution, $u=v_x$; ordinary forcing $f_0$ is handled by solving the constant heat equation first and putting the coefficient discrepancy into divergence forcing. Conversely solve the weak equation for $f=\partial_xg$ and put
\[
 v(t)=\int_0^t e^{-(t-s)}(a(s)u_x(s)+g(s))\,ds.
\]
In distributions $(v_x-u)_t+(v_x-u)=0$ with zero initial trace, so $v_x=u$. The estimates and uniqueness transfer in both directions.

\begin{theorem}[Reduction to two-valued coefficients]\label{thm:binary}
Fix $0<\lambda<\Lambda$ and $1<p,q<\infty$. The optimal constant in
\begin{equation}\label{eq:binaryest}
 \|v_{xx}\|_{q,p}\le K\|v_t-av_{xx}\|_{q,p}
\end{equation}
for compactly supported smooth finite tensors on $\R^2$, uniformly over measurable $\lambda\le a\le\Lambda$, is unchanged if $a$ is required to take just the values $\lambda,\Lambda$ on finite rectangular partitions. Moreover there is a single such binary-valued measurable coefficient on $(0,T)\times\R$ (locally a finite rectangular pattern in the open strip) whose weak maximal regularity, for any UMD $Y$, is equivalent to uniform weak maximal regularity over the whole ellipticity class.
\end{theorem}
\begin{proof}
\pstep{Step 1: from measurable to two-valued coefficients} Approximate $a$ on the support of a given test by a rectangular step coefficient $a_*$; bounded convergence in measure gives convergence of the residual in the mixed norm. Within each rectangle alternate the two endpoint values at fast temporal period, in the proportions producing $a_*$. Choose complete periods in each time cell, so the temporal primitive $P_N$ of the difference vanishes outside a bounded time interval and has supremum norm $O(N^{-1})$. Spatial smoothing at width $h$ gives $P_{N,h}$ with $j$th derivative bounded by $C_jN^{-1}h^{-j}$. For $v_{N,h}=v+P_{N,h}v_{xx}$, its second derivative differs from $v_{xx}$ by $O_v(N^{-1}(1+h^{-2}))$ in mixed norm. The residual differs from $v_t-a_*v_{xx}$ by
\[
 [(P_{N,h})_t-(a_N-a_*)]v_{xx}+P_{N,h}v_{xxt}-a_N\partial_x^2(P_{N,h}v_{xx}).
\]
The first term is uniformly bounded on strips of total spatial width $O(h)$ around finitely many interfaces, and the others tend to zero if $h=N^{-1/4}$. Approximate these corrected functions by smooth tests in the strong Sobolev norms. Applying the binary inequality and passing to the limit proves equality of the optimal constants.

\pstep{Step 2: a single universal coefficient} Enumerate the finite rational rectangular binary patterns, including each at arbitrarily small parabolic scales inside disjoint time intervals accumulating only at $T$, and use $\lambda$ off their boxes. Test the weak estimate for this one coefficient with the spatial derivative of a rescaled smooth test supported inside a pattern box. Divide by the parabolic scaling factor and let the box scale tend to zero, as in Theorem~\ref{thm:parabolic}. This recovers \eqref{eq:binaryest} with a common constant for all patterns; arbitrary rectangular patterns follow by rational approximation. The converse implication from uniform solvability to the single coefficient is immediate.

\pstep{Step 3: from the a priori estimate to solvability} For the remaining sufficiency of the a priori estimate, use it on the fixed zero-initial strong Sobolev space on $(0,T)$. With the mass removed by an exponential substitution, extend a test function by zero to negative times and by the constant heat evolution of its terminal trace to $t>T$; extend the coefficient by that constant there. The trace theorem and autonomous maximal regularity give the strong derivative bounds near $T$. At large time, the heat estimate is $\|v_t(t)\|_p+\|v_{xx}(t)\|_p\lesssim(t-T)^{-1}\|v(T)\|_p$, and $v$ is bounded in $L^p$. Time cutoffs tending to infinity, then spatial cutoffs and smoothing, approximate the two homogeneous derivatives (the time cutoff error tends to zero since $q>1$). Thus the global test estimate bounds $v_{xx}$ on $(0,T)$ by the residual there. The equation bounds $v_t$ and zero initial data bound the lower derivatives. The method of continuity, starting from constant heat diffusion, yields solvability in the fixed strong space because the estimate is uniform along the convex coefficient homotopy. Reinsert the mass and use the primitive correspondence. This completes the proof.
\end{proof}

Theorem~\ref{thm:binary} does not assert that the constant in \eqref{eq:binaryest} is finite. Combined with the results quoted above, it shows that at exponents outside the scalar window the failure of the estimate is already visible on two-valued coefficients, and on the single coefficient of the theorem. In the other direction, for $Y=L^p(\mu)$ and $q=p$ the scalar estimate transfers to $Y$ with the same constant, by Fubini's theorem, because the coefficient is scalar and shared by all components. Whether the scalar window is the window for every UMD space is open (Problem~\ref{prob:measurable}). Diagonal systems with a different coefficient on each coordinate do not answer this shared-coefficient question.

\subsection{A semilinear application with distributional nonlinearity}\label{sec:semilinear}
Suppose the weak linear equation has maximal $L^q$ regularity as above, with uniform bounds on subintervals of a fixed finite interval. Let $F:Y\to Y$ be globally Lipschitz with $F(0)=0$. The conservation--diffusion equation
\[
 u_t+\mathcal A(t)u=\partial_xF(u)+f
\]
can be solved in $\mathcal E_{p,q}$ for admissible initial data by a short-time contraction. Indeed, $\|\partial_x(F(u)-F(v))\|_{V_-}\lesssim L_F\|u-v\|_X$. For a zero-initial difference $w$, complex midpoint interpolation and H\"older in time yield
\[
 \|w\|_{L^q(0,\tau;X)}\lesssim
 \|w\|_{L^q(V_-)}^{1/2}\|w\|_{L^q(V)}^{1/2}
 \lesssim \tau^{1/2}\|w\|_{\mathcal E_{p,q}}.
\]
Thus the fixed solution map is contractive for sufficiently short $\tau$. Successive intervals give the solution on a finite horizon for a globally Lipschitz $F$ and the stated uniform linear estimates. No classical derivative of $F$ is needed. This is a standard fixed-point application of the weak estimates and the intrinsic midpoint, illustrating why recovery on the negative space is useful in nonlinear PDEs; it is not asserted for general non-Lipschitz nonlinearities.

\section{Strong evolution across a change of coefficient}\label{sec:evolution}
In strong maximal regularity both $u_t$ and $A_{a(t)}u$ belong to $L^q(0,T;L^p(\R;Y))$. The full domain $D(A_{a(t)})$ now enters, and it changes with the coefficient. We first treat a single change of coefficient, which is a question about trace spaces (Theorem~\ref{thm:switch}), and then arbitrarily many changes, which is a question about full domains (Theorem~\ref{thm:uniformstrong}).

\subsection{One switch: transmission of the trace}
For two autonomous operators having maximal $L^q$ regularity, a switch from $A_0$ to $A_1$ preserves zero-initial strong maximal regularity for all forcing precisely when
\[
 (X,D(A_0))_{1-1/q,q}\hookrightarrow (X,D(A_1))_{1-1/q,q}.
\]
Indeed, solve on the first interval and use its terminal trace as initial value on the second. Conversely the trace extension theorem realizes any first trace by a zero-initial energy function with forcing $u_t+A_0u$; solvability after the switch forces the inclusion. Closed graph makes it continuous. This criterion is a direct consequence of the standard trace theorem.
For the scalar operators $A_a$ of Theorem~\ref{thm:rough}, the harmonic coordinate $\phi_a$ in \eqref{eq:coordinate} gives
\begin{equation}\label{eq:trace}
 (X,D(A_a))_{1-1/q,q}=U_a B^{2-2/q}_{p,q}.
\end{equation}
Thus a directed switch $a\to c$ is equivalent to bounded composition by $\phi_a\circ\phi_c^{-1}$ on that Besov space. At $q<2$ the smoothness lies in $(0,1)$, where bi-Lipschitz composition is bounded by interpolation of $L^p$ and $W^{1,p}$. The supercritical range admits an equivalent multiplier condition.

\subsection{The fractional multiplier test for a single switch}
For $q>2$ put $\beta=1-2/q$. In this range the trace transmission condition \eqref{eq:trace} admits a purely coefficient-based formulation.
\begin{corollary}[Multiplier test for a single switch]\label{cor:singlemultiplier}
Let $Y$ be UMD. For $q>2$, a single switch from $A_{a_1}$ to $A_{a_2}$ is admissible for all forcing if and only if multiplication by $a_2/a_1$ is bounded on $B^\beta_{p,q}(\R;Y)$. The condition is symmetric in the two coefficients.
\end{corollary}
\begin{proof}
Write $\psi=\phi_{a_1}\circ\phi_{a_2}^{-1}$. Its derivative is $(a_2/a_1)\circ\phi_{a_2}^{-1}$. Bi-Lipschitz composition is bounded on $B^\beta_{p,q}$ by interpolation for $0<\beta<1$. The chain rule and the derivative characterization of $B^{1+\beta}_{p,q}$ prove sufficiency. Conversely a bounded composition on $B^{1+\beta}_{p,q}$ gives the multiplier bound on derivatives of elements of that space, after composing with the inverse coordinate at order $\beta$. Every high-frequency part has a bounded primitive in $B^{1+\beta}_{p,q}$; modulate the low-frequency part into a fixed band away from zero before taking its primitive and modulate back (multiplication commutes with modulation). Thus the multiplier bound holds on all of $B^\beta_{p,q}$. For a positive multiplier $r$ bounded away from zero the difference formula $\Delta_h(r^{-1})=-\Delta_hr/(r(\cdot+h)r)$ and the Besov first-difference norm give the reciprocal multiplier bound: $\|f\Delta_hr\|_p\le\|\Delta_h(rf)\|_p+\|r\|_\infty\|\Delta_h f\|_p$. This proves symmetry.
\end{proof}

\subsection{Composition on the critical Besov space}
At the critical exponent $q=2$ the trace space has smoothness exactly one, and composition with a bi-Lipschitz map is no longer automatic.
The space $B^1_{2,2}(\R;Y)$ has the equivalent norm $\|u\|_2^2+\int_0^1\|\delta_h^2 u\|_2^2dh/h^3$ after squaring, where $\delta_h^2u(x)=u(x+h)+u(x-h)-2u(x)$. Also $\|u\|_{B^1_{2,2}}\asymp\|u\|_2+\|u'\|_{B^0_{2,2}}$ by smooth annular convolution estimates. The proof of the next theorem uses the same dyadic lemma as the trace theorem. 

\begin{theorem}[Bi-Lipschitz composition on $B^1_{2,2}$]\label{thm:comp}
For a Banach space $Y$ the following are equivalent:
\begin{enumerate}
\item Every increasing bi-Lipschitz homeomorphism $\phi$ of $\R$ gives a bounded composition $u\mapsto u\circ\phi$ on $B^1_{2,2}(\R;Y)$.
\item $B^1_{2,2}(\R;Y)\hookrightarrow W^{1,2}(\R;Y)$.
\item $Y$ has martingale type two.
\end{enumerate}
In (1), it suffices to test smooth $\phi$ with $1-\varepsilon\le\phi'\le1+\varepsilon$ for any fixed $0<\varepsilon<1$. When the conditions hold, the bound depends only on the two Lipschitz constants and the martingale type constant (besides universal norm conventions).
\end{theorem}
\begin{proof}
\pstep{Step 1: (1) implies (2), by one corrugation} Write $\mathcal B=B^1_{2,2}$. For fixed smooth compactly supported finite-tensor $u$, set $\phi_M(x)=x+\eta M^{-1}\sin(Mx)$ with $0<\eta<\varepsilon/4$. For $h\in[\pi/(2M),\pi/M]$, Taylor expansion at $x$ gives
\[
 \delta_h^2(u\circ\phi_M)(x)=\frac{2\eta}{M}(\cos(Mh)-1)\sin(Mx)u'(x)+R_{M,h}(x),
 \qquad \norm{R_{M,h}}_2=O_u(M^{-2}).
\]
The average of $\sin^2(Mx)\norm{u'(x)}_Y^2$ tends to $\tfrac12\norm{u'}_2^2$. Integrating the second difference on that range of $h$ gives
\begin{equation}\label{eq:corrugation}
 \liminf_{M\to\infty}\norm{u\circ\phi_M}_{\mathcal B}\gtrsim\eta\norm{u'}_2.
\end{equation}
This argument works also with $L^p$ and $B^1_{p,2}$ in place of $L^2$ and $\mathcal B$, with the average of $|\sin|^p$ instead. If (2) fails, smooth finite tensors with $\norm{u_n}_{\mathcal B}\le1$ and $\norm{u_n'}_2\to\infty$ exist by density and closedness of distributional differentiation. Translate their supports to disjoint bounded intervals tending to infinity. In a neighborhood of each support use the corresponding corrugation with $M_n$ large enough for \eqref{eq:corrugation}. Cut it smoothly to zero outside a slightly larger interval. The supports remain disjoint; choosing $M_n$ large makes the extra cutoff derivatives arbitrarily small. The resulting single smooth increasing homeomorphism satisfies $|\phi'-1|\le\varepsilon$ and is unbounded as a composition on $\mathcal B$. Indeed for the small differences used in \eqref{eq:corrugation} the formula holds on a neighborhood of the translated support, and hence gives the same lower bound. Thus (1) implies (2) even without assuming uniform composition constants in advance.

\pstep{Step 2: (2) is equivalent to (3)} The first-order Green isomorphism $I+\partial_x$ gives $B^1_{2,2}\hookrightarrow W^{1,2}$ if and only if $B^0_{2,2}\hookrightarrow L^2(Y)$, hence by Theorem~\ref{thm:lm} exactly martingale type two.

\pstep{Step 3: (3) implies (1), the Jacobian identity} Assume (3), and let $w=\phi'$ with $0<m\le w\le M$. Put $g=u'$, $f=g\circ\phi$, $d\mu=dx$ and $d\nu=w\,dx$. For the standard dyadic intervals let $E_j^\mu,E_j^\nu$ denote the two averages. On each interval,
\[
 E_j^\mu(wf)=(E_j^\mu w)(E_j^\nu f).
\]
Thus, subtracting adjacent levels,
\begin{equation}\label{eq:jac}
 D_j^\mu(wf)=(E_j^\mu w)D_j^\nu f+(D_j^\mu w)E_{j-1}^\nu f,\qquad j\ge1.
\end{equation}
The first term transports a martingale difference. Under $y=\phi(x)$, $D_j^\nu f$ is the martingale difference of $g$ on the nested partition $\{\phi(I):I\in\mathcal I_j\}$, whose lengths lie between $m2^{-j}$ and $M2^{-j}$. The first terms in \eqref{eq:jac} therefore have square sum at most $C_{m,M}\norm{g}_{B^0_{2,2}}^2$ by Lemma~\ref{lem:haar} and equivalence of the measures.

\pstep{Step 4: the paraproduct term} The second term is a scalar paraproduct. Since $w$ is scalar and bounded, scalar orthogonality on each dyadic interval $I$ at level $k$ gives the Carleson estimate $\sum_{j>k}\int_I|D_j^\mu w|^2\le\norm{w}_\infty^2|I|$. Also $\norm{E_{j-1}^\nu f}_Y\le (M/m)E_{j-1}^\mu\norm{f}_Y$. For a nonnegative scalar $h$, write $\mathcal M_dh=\sup_j E_j^\mu h$. At height $t$, the maximal dyadic intervals where an average of $h$ exceeds $t$ are disjoint. The Carleson bound on each such interval yields $\sum_{j\ge1}\int_{\{E_{j-1}^\mu h>t\}} |D_j^\mu w|^2\le\norm{w}_\infty^2|\{\mathcal M_dh>t\}|$. Integrating against $2t\,dt$ and using the scalar $L^2$ maximal inequality proves the Carleson embedding. Apply it with $h=\norm{f}_Y$ to obtain
\[
 \sum_{j\ge1}\norm{(D_j^\mu w)E_{j-1}^\nu f}_2^2
 \lesssim_{m,M}\norm{f}_2^2\lesssim_{m,M}\norm{g}_2^2.
\]
The type assumption enters only now: $\norm{g}_2\lesssim_Y\norm{g}_{B^0_{2,2}}$. The coarse expectation is bounded by the same $L^2$ estimate. Combining the two terms with Lemma~\ref{lem:haar} gives $\norm{wf}_{B^0_{2,2}}\lesssim\norm{g}_{B^0_{2,2}}$. The chain rule $(u\circ\phi)'=wf$ and the $L^2$ change of variables prove the required $\mathcal B$ bound. First this is for smooth compactly supported finite tensors; their compositions are in $W^{1,2}$, and the estimates give membership in $\mathcal B$. Density and the continuous embedding of $\mathcal B$ in $L^2$ identify the extension with composition. The inverse coordinate has the same properties. A decreasing bi-Lipschitz coordinate is handled by reflection. This proves (1).
\end{proof}

\begin{example}\label{ex:comp}
For $Y=\ell^4$ the composition theorem holds although the real Sobolev midpoint fails. For $Y=\ell^{4/3}$ both properties fail. Indeed $\ell^4$ has type two, $\ell^{4/3}$ does not, and both are UMD. On a non-UMD space the relevant condition in Theorem~\ref{thm:comp} is martingale type two, not merely Rademacher type two. The corrugation argument of Step~1 makes the negative assertion constructive, with one fixed smooth coordinate.
\end{example}

\subsection{The single-switch theorem}
\begin{theorem}[Single switch]\label{thm:switch}
Let $1<p,q<\infty$ and let $Y\ne\{0\}$ be UMD. For the class of all measurable real scalar coefficients with $0<\lambda\le a(x)\le\Lambda<\infty$ and $\lambda<\Lambda$, every single switch preserves maximal $L^q$ regularity on $L^p(\R;Y)$ if and only if
\[
 1<q<2\quad\text{or}\quad p=q=2\ \text{and }Y\text{ has type two}.
\]
At $p=q=2$, the property for both $Y$ and $Y^*$ is equivalent to Hilbertianity.
\end{theorem}
\begin{proof}
\pstep{Step 1: the admissible cases} For $q<2$, the smoothness $s=2-2/q$ lies in $(0,1)$; composition is bounded on $L^p$ and $W^{1,p}$ for every bi-Lipschitz coordinate, hence on $(L^p,W^{1,p})_{s,q}$. At $p=q=2$, Theorem~\ref{thm:comp} gives precisely martingale type two, which on UMD spaces equals type two: use unconditionality to randomize the martingale differences, then apply the type-two inequality pointwise and integrate. Conversely all coordinate perturbations with derivative arbitrarily close to one are realized by coefficients in the given nontrivial class, by multiplying $a=(\phi')^{-1}$ and the reference coefficient by an interior positive constant. More explicitly, for an interior constant $a_*$ take $c=a_*$ and $a(x)=a_*/\phi'(x/a_*)$. Then $\phi_a\circ\phi_c^{-1}(s)=\phi(s)-\phi(0)$; translations are isometric on the Besov space. Failure of the composition bound for one fixed coordinate therefore yields failure of one switch. The paired statement follows from type--cotype duality and Kwapie\'n's theorem \cite{Kwapien,HNVW}.

\pstep{Step 2: counterexamples for $q>2$} We supply scalar counterexamples for the remaining exponents; they pass to any nonzero Banach space $Y$ by restricting to functions with values in a fixed one-dimensional subspace. For $q>2$ let $s=2-2/q>1$. In disjoint intervals $I_j$ of length comparable to $2^{-j}$ inside a bounded interval, choose smooth cutoffs $\chi_j$ equal to one on their middle thirds, and let $b=\sum_j(\eta/j)\chi_j\cos(N_jx)$, $N_j=2^{j^2}$. The supports can be chosen with disjoint closures accumulating at just one point. Then $b$ is continuous and $\norm{b}_\infty\le\eta$. Put $a=(1+b)^{-1}$. Take $\psi$ smooth compactly supported, equal to one on the $I_j$, adjusted away from them so that $\int \psi/a=0$. The compactly supported function $u(x)=\int_{-\infty}^x\psi(t)/a(t)\,dt$ belongs to $\Dom(A_a)$ since $au'=\psi$. On the middle of $I_j$, its second differences for $\pi/(2N_j)\le h\le\pi/N_j$ have $L^p$ norm bounded below by $c(\eta/j)N_j^{-1}|I_j|^{1/p}$: the linear term cancels and the sinusoidal part averages over increasingly many periods. The difference characterization of $B^s_{p,q}$ gives a lower bound $c(\eta/j)N_j^{s-1}|I_j|^{1/p}$, which tends to infinity. Thus $u\notin\operatorname{Tr}_q(A_1)$, though $u\in\Dom(A_a)\subset\operatorname{Tr}_q(A_a)$.

\pstep{Step 3: counterexamples for $q=2$, $p>2$} Use lengths $|I_j|\asymp j^{-r}$ with $1<r<p/2$ and amplitudes $\eta j^{-\gamma}$ with $\gamma>0$ and $2\gamma+2r/p\le1$. The same construction gives a divergent lower bound $\sum_j\eta^2j^{-2\gamma-2r/p}$ for the squared $B^1_{p,2}$ difference norm, integrating over disjoint ranges $h\asymp N_j^{-1}$. It gives failure of the same directed switch.

\pstep{Step 4: counterexamples for $q=2$, $p<2$} Take finitely many separated modulated packets $u_j=n_j^{-1}\eta_0(x-x_j)e^{in_jx}$ with a band-limited Schwartz function $\eta_0$ and separated $n_j$. The packet estimate in Theorem~\ref{thm:real} gives $\norm{\sum_j u_j}_{B^1_{p,2}}\lesssim\sqrt N$, while translations far apart give $\norm{(\sum_j u_j)'}_p\gtrsim N^{1/p}$. Smooth compactly supported approximations preserve the two estimates. The $p$-version of \eqref{eq:corrugation} and the gluing argument used in Theorem~\ref{thm:comp} produce a single smooth bi-Lipschitz coordinate arbitrarily close to the identity in derivative for which composition on $B^1_{p,2}$ is unbounded. By \eqref{eq:trace} the switch fails. All coefficient examples can be rescaled into the given ellipticity interval; the reference constant may be any interior value. This proves the theorem.
\end{proof}

\subsection{The exact criterion for uniform strong evolution}\label{sec:uniformstrong}
The trace criterion concerns a fixed finite switch. For arbitrarily many switches, the controlling condition is instead the full domain of the realization. The following elementary comparison explains why a relative coefficient, rather than its absolute spatial regularity, is the natural quantity.
\begin{lemma}[Comparison of full domains]\label{lem:domainratio}
Let $Y\ne\{0\}$ be any Banach space and $1<p<\infty$. For two admissible scalar spatial coefficients,
\[
 D(A_{a_1})\subset D(A_{a_2})\quad\Longleftrightarrow\quad D(A_{a_1})=D(A_{a_2})
 \quad\Longleftrightarrow\quad a_2/a_1\in W^{1,p}_{\mathrm{uloc}}(\R).
\]
Here $W^{1,p}_{\mathrm{uloc}}$ means the supremum of the $W^{1,p}$ norms on intervals of length one is finite. The comparisons are quantitative with the ellipticity constants fixed.
\end{lemma}
\begin{proof}
Use $D(A_a)=\{u\in W^{1,p}:au_x\in W^{1,p}\}$. A bounded positive ratio $r$ with $r'\in L^p_{\mathrm{uloc}}$ and its reciprocal multiply $W^{1,p}$ boundedly: apply the one-dimensional Sobolev bound on overlapping unit intervals to the term $r'v$. This gives both domain inclusions. Conversely, a domain inclusion is bounded by closed graph. For each unit interval $I$ choose a smooth compactly supported scalar $\psi_I$ equal to one on $I$, adjusted on a disjoint translated interval of fixed length so $\int \psi_I/a_1=0$. The adjustment and the smooth norms are uniformly bounded by ellipticity. The compactly supported primitive $w_I$ of $\psi_I/a_1$, multiplied by a unit vector of $Y$, has uniformly bounded $D(A_{a_1})$ norm. Hence $a_2w_I'=r\psi_I$ has uniformly bounded $W^{1,p}$ norm. On $I$ this is the ratio itself. This proves the necessary uniform local derivative bound.
\end{proof}

\begin{theorem}[Uniform strong evolution]\label{thm:uniformstrong}
Let $\mathcal C$ be a nonempty family of measurable scalar spatial coefficients with common ellipticity bounds, and fix $a_0\in\mathcal C$. The following conditions are equivalent.
\begin{enumerate}
\item Strong maximal $L^q(0,T;L^p(Y))$ regularity holds with a common constant for every jointly measurable selection $a(t,\cdot)\in\mathcal C$ (almost every $t$).
\item The same estimate holds uniformly for constant selections and periodic rapid alternation of $a_0$ with any $a\in\mathcal C$.
\item $Y$ is UMD and the full domains $D(A_a)$ coincide with uniformly equivalent graph norms.
\item $Y$ is UMD and
\begin{equation}\label{eq:uloc}
 \sup_{a\in\mathcal C}\sup_{r\in\R}\|(a/a_0)'\|_{L^p(r,r+1)}<\infty.
\end{equation}
\end{enumerate}
In particular, for a fixed pair on a UMD space, uniform strong evolution under arbitrary measurable switching holds exactly when $a_2/a_1\in W^{1,p}_{\mathrm{uloc}}$. There is no time regularity or minimum separation of switches.
\end{theorem}
\begin{proof}
\pstep{Step 1: (3) is equivalent to (4)} This is Lemma~\ref{lem:domainratio}, including its uniform flux tests.

\pstep{Step 2: (4) implies (1), reduction to a drift perturbation} Assume (4) and use the fixed harmonic coordinate $y=\phi_{a_0}(x)$. With $v(t,y)=u(t,x(y))$, $b_0(y)=a_0(x(y))^{-1}$ and $r(t,y)=(a/a_0)(t,x(y))$, the equation at mass $\mu$ becomes
\[
 v_t+\mu v-b_0 r\,v_{yy}-b_0r_yv_y=F.
\]
The mixed norms in the two coordinates are equivalent. The reference $L'_0=-b_0\partial_y^2$ is conjugate to $L_0$ in Lemma~\ref{lem:timeassembly} and has domain $W^{2,p}$. The ratios have a common local H\"older modulus of order $1-1/p$. Moreover for every $\varepsilon>0$,
\begin{equation}\label{eq:drift}
 \|r_y z_y\|_p\le\varepsilon\|z_{yy}\|_p+C_\varepsilon\|z\|_p,
\end{equation}
uniformly in the ratios. Indeed use intervals of length $\ell\le1$ and the bound $\|w\|_{L^\infty(I)}\lesssim \ell^{-1/p}\|w\|_{L^p(I)}+\ell^{1-1/p}\|w'\|_{L^p(I)}$ with $w=z_y$, then sum, choose $\ell$ small and interpolate the first derivative. This also holds for Bochner-valued Sobolev functions.

\pstep{Step 3: (4) implies (1), localization} Localize in $y$ and freeze only $r$ in each spatial interval, keeping $b_0$ unchanged. Estimate the localized equations by \eqref{eq:assemblystrong} after conjugation. The second derivative error is bounded by $C\omega_r(Ch)\|v_{yy}\|_{q,p}$. The cutoff terms are bounded by $C_h(\|v_y\|_{q,p}+\|v\|_{q,p})$; the drift is bounded by \eqref{eq:drift}. Reconstruction and the elementary first-derivative interpolation inequality therefore give, after choosing $h$, the interpolation parameters and then $\mu$,
\[
 \|v_t\|_{q,p}+\|v_{yy}\|_{q,p}+\mu\|v\|_{q,p}\lesssim\|F\|_{q,p}.
\]
The method of continuity on the fixed zero-initial strong Sobolev space, using the ratios $1-\theta+\theta r$, yields existence. Their ellipticity, derivative and modulus bounds are uniform. Remove the mass by exponential multiplication. This proves (1) including uniformity.

\pstep{Step 4: (2) implies UMD} Clearly (1) implies (2). Under (2), the strong estimate for a constant selection, after its harmonic coordinate, gives the heat-type estimate for compactly supported finite tensors $v$ with residual $v_t+v-b_0v_{yy}$. Freezing at a spatial Lebesgue point gives the mixed heat multiplier bound as in the proof of Theorem~\ref{thm:parabolic}; thus $Y$ is UMD.

\pstep{Step 5: (2) implies the ratio bound, by rapid alternation} It remains to show that rapid alternation forces the ratio bound. It suffices to use scalar data and solutions, by a fixed unit vector and a norming functional. Alternate $a_0,a$ at frequency $N$ with equal fractions, and write the solution and flux as $u_N,q_N=a_N(u_N)_x$. The asserted estimate and the uniform geometry-free elliptic inverse bound $u_N$ in $W^{1,q}_tL^p_x\cap L^q_tW^{1,p}_x$ and $q_N$ in $L^q_tW^{1,p}_x$, since $(q_N)_x=(u_N)_t+u_N-f$. Local compactness gives strong local convergence of $u_N$ in $L^q_tL^p_x$ along a subsequence. On a compact spatial interval, the translations of its gradient are uniformly small: using $(u_N)_x=a_N^{-1}q_N$, bound the translated difference by
\[
 C|h|\|(q_N)_x\|_{q,p}+C\|q_N\|_{L^q_tL^\infty_x}\max_{c=a_0,a}\|c^{-1}(\cdot+h)-c^{-1}\|_{L^p(I)}.
\]
The last factor tends to zero for these two fixed coefficients. Spatial smoothing of the derivatives and the strong convergence of the functions imply strong local convergence of $(u_N)_x$. The phase indicators converge weak-* in time to $1/2$. Passing to the equation identifies the limit with the zero-initial solution for $\bar a=(a_0+a)/2$ (autonomous weak uniqueness). Each phase flux $\mathbf1_{\{a_N=c\}}q_N$ is bounded in $L^q_tW^{1,p}_x$ and has distributional limit $\tfrac12 c\bar u_x$, for $c=a_0,a$. In particular these two fluxes have uniformly bounded weak derivatives in the limit.

\pstep{Step 6: conclusion} Choose $\bar u(t)=\eta(t)w$, where $\eta$ is a fixed nonzero smooth function vanishing at zero and $w\in D(A_{\bar a})$, and take forcing $\eta'w+\eta A_{\bar a}w$. The preceding flux estimates imply $D(A_{\bar a})\subset D(A_{a_0})\cap D(A_a)$. Use the unit-interval flux tests of Lemma~\ref{lem:domainratio} with reference $\bar a$; their graph norms are uniform in $a,I$. This bounds the local $L^p$ derivatives of $a_0/\bar a$ and $a/\bar a$ with a common constant. The ratios are bounded away from zero, so their quotient satisfies \eqref{eq:uloc}. This proves (4) and completes the equivalence.
\end{proof}

\begin{example}[Proportional coefficients, and a H\"older perturbation]\label{ex:holder}
For two piecewise constant coefficients on a common finite partition, the ratio criterion is exactly preservation of all transmission ratios. Thus they must be proportional. In contrast, a single switch may be admissible even if the ratio has a jump. The difference is not a failure of the weak energy triple but the accumulation of incompatible full domains.

A continuous example makes the distinction especially transparent. Fix a rough admissible $a_0$ and set $a_1=a_0(1+\delta\chi(x)|x|^\gamma)$ with a nonnegative smooth compactly supported cutoff $\chi=1$ near zero, $0<\gamma<1$, and $\delta>0$. Uniform weak evolution for selections of this pair follows from Theorem~\ref{thm:relativeweak} on all UMD spaces. Uniform strong evolution holds precisely when $\gamma>1-1/p$, by Theorem~\ref{thm:uniformstrong}; at equality the integral of the $p$th power of the derivative diverges logarithmically. This failure can occur at arbitrarily small contrast. It is independent of the choice of time exponent $q$.
\end{example}

\section{Summary and open problems}\label{sec:open}
For a fixed spatial scalar coefficient the weak inverse on the line requires no geometry, but either square-root inclusion and full autonomous weak evolution require UMD. At the quadratic point, continuous energy traces and admissible initial data are different properties. Martingale type and cotype two govern them separately; together they recover Hilbertianity. The abstract paired identity and the nonlinear energy chain rule explain why these two different mechanisms should not be conflated.

The strong evolution theorem gives a second distinction: a common weak energy space, or even a common half-domain, does not control arbitrarily many changes of the full domain. Relative spatial continuity gives weak regularity at arbitrary contrast; uniform full-domain comparison gives strong regularity. For coefficients measurable in both variables the uniform estimate is confined to a window of exponents around $2$ already in the scalar case \cite{Krylov16,DongLi}; Theorem~\ref{thm:binary} shows that this window is decided by two-valued coefficients.

We close with four problems that the results above leave open.

\begin{problem}[Recognition of a single inclusion]\label{prob:recognition}
Characterize, in terms of the two norms alone, the dense inclusions $V\hookrightarrow X$ of Banach spaces that are square-root domains of sectorial operators; of operators with bounded imaginary powers; of operators with a bounded $H^\infty$-calculus.
\end{problem}
Theorem~\ref{thm:universal} shows that outside the Hilbertian class the generic nuclear self-copy is not such a domain. Proposition~\ref{prop:anchor} is an exact test, but it quantifies over resolvent candidates and not over the norms. Remark~\ref{rem:koethe} gives a direct positive construction for weighted K\"othe spaces.

\begin{problem}[Sectorial compatibility]\label{prob:compatibility}
Find an intrinsic criterion for the sectorial compatibility of a prescribed triple $V\hookrightarrow X\hookrightarrow V_-$, already when the three spaces are Hilbert spaces.
\end{problem}
With bounded imaginary powers the Hilbert case is settled by positive congruence (Theorem~\ref{thm:congruence}). Without them, the two moment conditions are necessary (Theorem~\ref{thm:balance}), sufficient for commuting metrics and for blocks of bounded dimension (Theorem~\ref{thm:commuting}, Corollary~\ref{cor:finiteblocks}), and insufficient in general (Proposition~\ref{prop:metriccounter}); and sectorial compatibility is strictly weaker than BIP compatibility (Corollary~\ref{cor:sectorial-not-midpoint}).

\begin{problem}[One-sided Sobolev midpoint]\label{prob:onesided}
Let $1<p<\infty$. Does either of the inclusions
\[
 [L^p(\R;Y),W^{2,p}(\R;Y)]_{1/2}\hookrightarrow W^{1,p}(\R;Y),\qquad
 W^{1,p}(\R;Y)\hookrightarrow[L^p(\R;Y),W^{2,p}(\R;Y)]_{1/2}
\]
alone force $Y$ to be UMD? At the scalar endpoint $p=1$, does $[L^1(\R),W^{2,1}(\R)]_{1/2}\hookrightarrow W^{1,1}(\R)$ hold?
\end{problem}
Theorem~\ref{thm:midpoint} uses both inclusions. Examples~\ref{ex:linfty} and~\ref{ex:lone} show that the first fails on $\ell^\infty_m$ and the second on $\ell^1_m$, at logarithmic rates. Proposition~\ref{prop:endpoint} proves the pointwise part of the endpoint question and disproves the reverse inclusion.

\begin{problem}[Measurable coefficients on UMD spaces]\label{prob:measurable}
Let $0<\lambda<\Lambda$ and $1<p,q<\infty$, and let $K_Y(p,q)$ be the best constant in \eqref{eq:binaryest}, uniform over all measurable $\lambda\le a\le\Lambda$. Is $K_Y(p,q)<\infty$ for every UMD space $Y$ whenever $K_{\mathbb C}(p,q)<\infty$? Determine the set of exponents with $K_{\mathbb C}(p,q)<\infty$.
\end{problem}
By \cite{Krylov16,DongLi}, on the diagonal $p=q$ the scalar estimates hold for $|p-2|<c\kappa$ and fail for $p\ge2/(1-\kappa)$ and, by duality, at $p=2/(1+\kappa)$, where $\kappa=(\lambda/\Lambda)^{1/2}$. The answer to the first question is positive when $\delta M_{p,q}(Y)<1$ (Remark~\ref{rem:smallcontrast}), and for $Y=L^p(\mu)$ with $q=p$. By Theorem~\ref{thm:binary} it suffices to consider two-valued coefficients.

\medskip
Boundary conditions, sharp moduli of continuity of the coefficients and quantitative switching estimates are treated in the supplementary notes.

\appendix
\section{Additional realization criteria}\label{sec:realizationappendix}
This appendix complements Section~\ref{sec:realize} with results on the realization of a single inclusion, and Section~\ref{sec:compatibletriples} with two examples.

\subsection{An exact anchored test}
\begin{proposition}[Anchored resolvent test]\label{prop:anchor}
Let $j:V\to X$ be a dense continuous injection. A sectorial square-root realizer exists if and only if there are an angle $\pi/2<\chi<\pi$, an isomorphism $S_1:X\to V$, and maps $S_t:X\to V$ for $t\ne0$, $|\arg t|\le\chi$, such that for common constants $M<\infty$ and $\delta<1$,
\begin{align*}
 \norm{jS_t}+|t|\norm{S_t}&\le M,\\
 \norm{S_1^{-1}\bigl(tS_t+(1-t)S_1jS_t-S_1\bigr)}&\le\delta.
\end{align*}
The first bound is a two-norm estimate; the second enforces consistency with one anchor. The square root of the realizer can be chosen with sectorial angle at most $\pi-\chi$.
\end{proposition}
\begin{proof}
Write $W=S_1^{-1}-j:V\to X$ and define $B_0jv=Wv$. This is closed: if $jv_n\to x$ and $Wv_n\to y$, then $v_n=S_1(jv_n+Wv_n)\to S_1(x+y)$ in $V$. The defect $E_t$ in the second bound satisfies $(j+tW)S_t=I+E_t$. Thus $S_t^\sharp=S_t(I+E_t)^{-1}$ is a right inverse with the same two-norm bound multiplied by $(1-\delta)^{-1}$. At $t=1$ the pencil is the isomorphism $S_1^{-1}$. On each compact path from one to another nonzero parameter in the sector, invertibility is open; it is also closed along the path because wherever the pencil is invertible its inverse is $S_t^\sharp$ with a uniformly bounded $X\to V$ norm there. The Neumann series at a limit parameter proves this assertion. Hence $jS_t^\sharp=(I+tB_0)^{-1}$ throughout the sector. This gives sectoriality with the stated angle; a positive shift makes the root invertible and leaves its domain unchanged. Squaring gives the realizer. Conversely, an invertible sectorial half-power $B$ of angle less than $\pi/2$ has $\Dom(B)=jV$ and, for a suitable $\chi>\pi/2$, the energy-valued resolvents $S_t=j^{-1}(I+tB)^{-1}$ satisfy the bounds with zero defect. Their boundedness into $V$ follows from equivalence of the domain and energy norms.
\end{proof}
This is an exact feasibility condition, not a direct numerical criterion on the two norms. Independent selections satisfying only the first estimate do not provide the compatibility needed for the construction.

\begin{remark}[K\"othe spaces]\label{rem:koethe}
Let $X$ be a superreflexive K\"othe function space and let $w$ be a finite positive measurable weight with $w\ge c>0$ almost everywhere. The weighted space $V=X(w)=\{u:wu\in X\}$, with norm equivalent to $\|wu\|_X$, is realized by the multiplication operator $Au=w^2u$ on its natural domain in $X$. Truncation and order continuity give density of the domain. The multiplication calculus gives $A^{1/2}u=wu$ and $\|f(A)\|\le\|f\|_\infty$ for bounded holomorphic functions on any positive sector. In particular, $A$ is invertible, sectorial of angle zero, and $\Dom(A^{1/2})=V$. Direct norm-based recognition for arbitrary couples is Problem~\ref{prob:recognition}.
\end{remark}

\subsection{Compact domains and approximation}
\begin{proposition}[Compact domains and approximation properties]\label{prop:compactapprox}
Suppose $B$ is densely defined, invertible and of positive type, in the sense that $M_0=\sup_{t>0}\|(I+tB)^{-1}\|<\infty$. Give $V=D(B)$ the norm $\|Bv\|_X$. If $V\hookrightarrow X$ is compact, both endpoints have the bounded compact approximation property. If the embedding is approximable by finite-rank maps, both have the bounded approximation property. In the compact case, the following are equivalent: $X$ has the approximation property (AP); $X$ has the bounded approximation property; the embedding is approximable; every resolvent can be approximated simultaneously in $\mathcal L(X)$ and $\mathcal L(V)$ by finite-rank maps $X\to V$. In the transported energy norm both endpoints admit a common finite-rank approximation of the identity bounded by $M_0$.
\end{proposition}
\begin{proof}
Write $R_t=(I+tB)^{-1}$. The resolvents are uniformly bounded, converge strongly to the identity on $X$, and commute with $B$, so the same holds in the transported norm on $V$. They factor through the prescribed embedding, hence are compact or approximable under the corresponding hypotheses. In the compact case and under AP, fix $t$. The maps $R_\delta R_t$ converge to $R_t$ in both endpoint operator norms by compactness. Choose finite-rank $G$ approximating the identity on the compact image $R_t(B_X)$, where $B_X$ is the unit ball. Then $F=R_\delta G R_t$ has finite rank in $V$ and approximates $R_\delta R_t$ in $\mathcal L(X,V)$, since $R_\delta:X\to V$ is bounded. Thus the two endpoint errors can be made arbitrarily small. Taking $t\downarrow0$ and errors tending to zero gives the common approximants; rescale them by factors tending to one to keep the bound $M_0$. AP also implies approximability of the compact embedding directly. The other implications follow by composition and strong approximation. The assertion for a generator follows after changing sign and shifting to positive type. In particular on a pivot without CAP no compact dense embedding is a generator domain; without AP no approximable dense embedding is one.
\end{proof}

\begin{theorem}[Retracts of weighted Schauder couples]\label{thm:conditionalretract}
Under the compact positive-type hypotheses of Proposition~\ref{prop:compactapprox}, $X$ has AP if and only if the couple $(X,V)$ is a simultaneous complemented retract of a weighted Schauder couple $(Z,D(D_Z))$ with finite-dimensional Schauder grades and $D_Z$ acting on grade $k$ by $2^k$. The decomposition need not be unconditional.
\end{theorem}
\begin{proof}
\pstep{Step 1: a rational dyadic partition of unity} Let $r_0(z)=(1+z)^{-3}$, let $Lf(z)=f(2z)$ on rational functions, and put $r=-2(I-2L)(I-L/2)r_0$, $q=(I-L)r$. Set $q_0=r$, $q_k(z)=q(2^{-k}z)$ for $k\ge1$. The partition sums telescope to $r(2^{-N}z)$, with $r(0)=1$, $r'(0)=0$. In addition
\begin{gather*}
 zq=(I-L)g_+,\qquad z^{-1}q=(I-L)g_-,\\
 g_+=-2(I-L/2)(I-L/4)(zr_0),\\
 g_-=-2(I-2L)(I-4L)(z^{-1}r_0).
\end{gather*}
The last pole at zero is removable. All these rational functions are bounded at zero and infinity with poles only on the negative axis. The corresponding sums of $q_k(B)$, $(2^{-k}B)q_k(B)$ and $(2^{-k}B)^{-1}q_k(B)$ have uniformly bounded partial sums and converge strongly by telescoping and the positive-axis resolvent bounds; the zeroth terms are bounded using invertibility and the decay of $r$.

\pstep{Step 2: the weighted Schauder couple} Since $Bq_k(B)$ is compact, AP gives finite-rank $Q_k:X\to V$ with $\|B(Q_k-q_k(B))\|\le\varepsilon_k$; take $\sum 2^k\varepsilon_k$ sufficiently small. On finite sequences $y_k\in F_k=\Ran Q_k$ set
\[
 \|y\|_Z=\max\left(\sup_N\left\|\sum_{k\le N}y_k\right\|_X,
 \sup_N\left\|\sum_{k\le N}2^{-k}By_k\right\|_X\right).
\]
The completion has contractive initial coordinate projections and a finite-dimensional Schauder decomposition (zero grades may be omitted retaining their weights). The diagonal $D_Z$ has compact inverse and sectorial angle zero by Abel summation.

\pstep{Step 3: the retract} Define $Jx=(Q_kx)$ and $Py=\sum y_k$. The three telescoping identities and the summable errors give $J:X\to Z$ and $J:V\to D(D_Z)$ boundedly: for the latter write $v=B^{-1}x$ and use the negatively weighted sum for the first norm and the ordinary sum for the second. Reconstruction is bounded at both levels by the two parts of the norm and closedness of $B$. The operator $PJ$ is within $1/2$ of the identity in both endpoint norms, hence replacing $J$ by $J(PJ)^{-1}$ gives exact common reconstruction.

\pstep{Step 4: the converse} Conversely, truncating the finite-dimensional coordinates gives a uniformly bounded finite-rank approximation of the identity. This proves AP. The projection onto the retract is not claimed to commute with $D_Z$.
\end{proof}

\begin{proposition}[Finite-section reconstruction]\label{prop:finitesections}
Let $V\hookrightarrow X$ be compact and dense, with both spaces reflexive. Suppose finite-rank projections $P_n$ onto $E_n\subset V$ converge strongly to the identity on $X$ and are bounded uniformly on both endpoints. If each finite couple admits an invertible sectorial $B_n:E_n\to E_n$ with a common sectorial bound at angle strictly below $\pi/2$ and $\|B_nv\|_X\asymp\|v\|_V$ uniformly, then $V=D(B)$ for an invertible sectorial $B$ with angle below $\pi/2$. Thus $B^2$ realizes the prescribed half-domain.
\end{proposition}
\begin{proof}
Set $R_n(z)=(z+B_n)^{-1}P_n$ including $z=0$. The identity $B_nR_n(z)=P_n-zR_n(z)$ bounds these maps into $V$ for each fixed parameter. Compactness gives a subsequence converging strongly on a dense countable set for a countable dense set of parameters in a common open resolvent sector. Here $X$ is separable by compactness and density. Uniform bounds, the exact resolvent identity and its local norm difference estimates extend the strong limit to all inputs and parameters. The limit $R(z)$ has the same resolvent identity and sectorial bounds. For $v\in V$, $\|zR_n(z)v-P_nv\|\lesssim z^{-1}\|v\|_V$ for $z>0$ by the uniform domain comparison. Hence $zR(z)\to I$ strongly. The limiting identities imply injectivity and dense range of $R(0)$ and $R(z)=(z+R(0)^{-1})^{-1}$. Put $B=R(0)^{-1}$. Weak compactness in $V$ gives the bound $\|R(0)x\|_V\lesssim\|x\|_X$. For the reverse domain inclusion, $v_z=zR(z)v$ converges to $v$ in $X$, and $Bv_z=z(I-zR(z))v$ is uniformly bounded by $C\|v\|_V$. Reflexivity of $X$ and weak closedness of the graph give $v\in D(B)$ with the reverse norm estimate. This proves the proposition. It is a sufficient finite-section criterion, not a claim that every global realizer compresses to uniformly stable finite realizers.
\end{proof}

\subsection{Compatibility is not detected by compactness or by singular values}
\begin{example}[A triple excluded by compactness alone]\label{ex:compactness}
With $w_n=2^n$ take
\[
 V=\ell^2(w)\oplus_2\ell^2,\quad H=\ell^2\oplus_2\ell^2,\quad V_-=\ell^2\oplus_2\ell^2(w^{-1}).
\]
Both individual inclusions admit positive self-adjoint realizations. The two couples are isometrically congruent by $(z_1,z_2)\mapsto(w^{-1}z_2,z_1)$. But neither inclusion is compact, while their composite is compact. Theorem~\ref{thm:balance} therefore excludes compatibility. This argument works through compactness of fractional powers, without a quotient-algebra calculation.
\end{example}

The moment inequalities are essential. Even agreement of the numerical scales in Theorem~\ref{thm:balance}, individual realizability, and congruence of the two embedded couples together cannot replace them.
\begin{proposition}[Singular values do not detect compatibility]\label{prop:masked}
There exists a compact dense Hilbert triple whose two inclusion maps have identical singular values and satisfy every balance condition in \eqref{eq:balance-numbers}, including entropy numbers. Both inclusions are individually positive self-adjoint realizable and the embedded couples are isometrically congruent. Nevertheless the triple is not compatible.
\end{proposition}
\begin{proof}
Let $H=(\ell^2)^3$ with the Hilbert sum norm and, with $k\ge1$, use the weights in the following table to define $V$ and the completion $V_-$.
\begin{center}\small
\begin{tabular}{@{}lccc@{}}\toprule
Component & Positive weight & Negative weight & Product\\\midrule
1 & $k^{1/2}$ & $k^{-1/2}$ & $1$\\
2 & $k$ & $k^{-3}$ & $k^{-2}$\\
3 & $k^3$ & $k^{-1}$ & $k^2$\\\bottomrule
\end{tabular}
\end{center}
The norms are the $\ell^2$ norms of the three weighted components. The singular values of both inclusions are the decreasing rearrangement of the union of $k^{-1/2}$, $k^{-1}$ and $k^{-3}$. Their counting function above level $r$ is $r^{-2}+O(r^{-1})$ as $r\downarrow0$, so both singular-value sequences are asymptotic to $n^{-1/2}$. The composite has singular values given by the rearrangement of $k^{-1},k^{-4},k^{-4}$, hence asymptotic to $n^{-1}$. All normalized $s$-numbers on Hilbert spaces coincide with singular values. For the entropy comparison recall that a Hilbert ellipsoid with axes $\sigma_k\asymp k^{-\alpha}$ has $e_n\asymp n^{-\alpha}$. In brief, projection onto the first $n$ axes contains a ball of radius $\sigma_n$, so volume comparison gives the lower bound. For the upper bound discard the tail beyond $m$ at error $O(m^{-\alpha})$ and cover the first $m$ axes by balls of radius $\varepsilon\asymp m^{-\alpha}$. A maximal separated set and the volume of the ellipsoid enlarged by balls give a covering number at most $\exp(Cm+C\sum_{k\le m}\log(m/k))\le\exp(C'm)$. Choosing $m$ a sufficiently small fixed multiple of $n$ proves the bound (the real dimension of a complex $m$-space is $2m$). This proves all the claimed numerical comparisons.

The map $(z_1,z_2,z_3)\mapsto(k^{-1/2}z_1,k^{-1}z_3,k^{-3}z_2)$ gives the isometric couple congruence. But for the unit vector $v_k$ in coordinate $k$ of the second component, $\|jv_k\|_H^2=1$ and $\|v_k\|_V\|ijv_k\|_{V_-}=k^{-2}\to0$. This contradicts \eqref{eq:moment-primal} and excludes compatibility.
\end{proof}
The first component dominates the ordered approximation and entropy scales, concealing the mismatch in the other two components. This demonstrates why global lists of numerical invariants cannot by themselves recognize compatibility: the relative position of the two energy norms matters. Theorem~\ref{thm:commuting} detects the mismatch directly. In the noncommuting case, finding an intrinsic reconstruction principle remains open.

\section{Fractional recovery on coordinate scales}\label{sec:recoveryappendix}
Theorem~\ref{thm:paired} reduces recovery to a comparison of ranges, and Proposition~\ref{prop:badkato} shows that the comparison can fail even in a Hilbert space. This appendix gives positive results for operators $A=DCD$ on sums of blocks, with $D$ diagonal: summable interaction between the blocks takes the place of orthogonality.

\subsection{A positive recovery theorem without UMD}\label{sec:band}
The abstract representation is not restricted to Hilbert or UMD spaces. A concrete substitute for Hilbert orthogonality is summable interaction of coordinate blocks, in the presence of ordinary resolvent stability. The following theorem gives this recovery result.
\begin{theorem}[Recovery on block sums]\label{thm:wiener}
Let $X=(\bigoplus E_n)_{\ell^r}$, $1\le r<\infty$, or the $c_0$ sum, with arbitrary complex Banach spaces $E_n$. Put $D|_{E_n}=d_n I$, where $d_n>0$ and $\inf_n d_n>0$. Suppose $C=I+T$ and $\sum_{k\in\mathbb Z}\sup_n\norm{T_{n+k,n}}<\infty$. If
\[
 P_s=I+\Phi_sT\Phi_s,\qquad \Phi_s=\sqrt{s}D(I+sD^2)^{-1/2}
\]
is uniformly invertible for $s>0$ on any one of these sums, the natural $A=DCD$ is invertible sectorial on all of them and $\Dom(A^{1/2})=\Dom(D)$, with the paired adjoint range identity.
\end{theorem}
\begin{proof}
\pstep{Step 1: inversion of the pencil and sectoriality} The family $U_\alpha P_s U_\alpha^{-1}$, $U_\alpha=\operatorname{diag}(e^{in\alpha})$, is an absolutely convergent Fourier series with values in the algebra of uniformly bounded operator families. Apply the Banach-algebra Wiener lemma \cite{BP} to this family. Its inverse has a common summable band envelope, so it acts consistently on every sum by convolution of the scalar envelope. As $s\to\infty$ the pencil tends to $C$ in norm, giving $C^{-1}$. The inverse $D^{-1}C^{-1}D^{-1}$ is injective with dense range (each factor has dense range), and its inverse is the natural product. The resolvent identity
\[
 (I+sA)^{-1}=(I+sD^2)^{-1/2}P_s^{-1}(I+sD^2)^{-1/2}
\]
gives sectoriality by the negative-axis resolvent estimate and a Neumann neighborhood of that axis.

\pstep{Step 2: the two comparison operators} Define $L_s=(I+\Phi_s^2 T)^{-1}$ and $J_s=(I+T\Phi_s^2)^{-1}$ by the bounded inverse formulas $L_s=I-\Phi_sP_s^{-1}\Phi_sT$ and $J_s=I-T\Phi_sP_s^{-1}\Phi_s$. Both have common summable envelopes. The negative half-power integral gives the entries of $P=DA^{-1/2}$ and $Q=\overline{A^{-1/2}D}$ as
\begin{align*}
 P_{ij}&=\frac1\pi\int_0^\infty\frac{\sqrt{t}}{1+t}(L_{t/d_j^2})_{ij}\,\frac{dt}{t},\\
 Q_{ij}&=\frac1\pi\int_0^\infty\frac{\sqrt{t}}{1+t}(J_{t/d_i^2})_{ij}\,\frac{dt}{t}.
\end{align*}
Indeed $\Phi_sP_s^{-1}=L_s\Phi_s$ and $P_s^{-1}\Phi_s=\Phi_sJ_s$ allow the changes of variable in the input and output grades respectively. The scalar weight integrates to one. Truncation on finite-coordinate inputs, dominated convergence of each column in the sum and closedness of $D$ identify both bounded maps. In particular $A^{-1/2}=D^{-1}P=QD^{-1}$. Squaring gives $PQ=C^{-1}$; injectivity gives the two inverses. This proves the energy domain and the adjoint range comparison by Corollary~\ref{cor:paired}.
\end{proof}

\begin{example}[Fourier--Lebesgue spaces]\label{ex:fourierlebesgue}
Take the mean-zero Fourier--Lebesgue spaces $FL^r_0(\T)$, $1\le r<\infty$, with norm $\|(\widehat u(n))_{n\ne0}\|_{\ell^r}$. Let $D$ have symbol $|n|$. If $a$ is real positive, bounded below, with $\widehat a\in\ell^1$, then the Fourier representation of $-\partial_x(a\partial_x)$ is $DCD$, where $C$ is convolution by $\widehat a$ compressed to nonzero modes and conjugated by the diagonal signs of $n$. On the Hilbert sum this $C$ is bounded below by a positive constant. Thus $P_s$ is uniformly positive (use $I-\Phi_s^2+\Phi_s C\Phi_s$), and its off-diagonal envelope is summable. The theorem gives the first-order Fourier--Lebesgue half-domain even for $r=1$. The endpoint theory is not a consequence of the UMD Sobolev theorem.
\end{example}

\begin{example}[Full operator domains can still change]\label{ex:fulldomainchange}
On $\ell^2(\N_0)$ put $De_n=2^ne_n$ and $C=I+\eta v\otimes e_0^*$ with $v_0=0$, $v_n=2^{-n}$ for $n\ge1$, and small $\eta>0$. Summable bands and positivity of the real part give square-root recovery. But $e_0\in D(D^2)$ while $CD e_0=e_0+\eta v\notin D(D)$, so $e_0\notin D(DCD)$. This simple observation will be relevant when an evolution operator changes with time.
\end{example}

\subsection{The critical exponent and higher powers}
For geometric genuine block sums, the fractional kernel itself gives a useful exact distinction between powers below and above the half-power.
\begin{theorem}[Below and above the half power]\label{thm:tilted}
Let $X$ be a genuine $\ell^r$ sum ($1\le r<\infty$) or a $c_0$ sum of arbitrary Banach blocks, with $D|_{E_n}=\sigma^n I$, $\sigma>1$, $n\ge0$. Let $C=I+T\in\mathcal L(X)$ and suppose $P_s$ in Theorem~\ref{thm:wiener} is uniformly invertible for $s>0$. Then the natural $A=DCD$ is invertible sectorial. For $0<\beta<1/2$ both recovery comparisons hold:
\[
 D(A^\beta)=D(D^{2\beta}),\qquad \Ran((A^{-\beta})^*)=\Ran((D^{-2\beta})^*).
\]
For $1/2<\alpha<1$ one has the exact domain formula
\begin{equation}\label{eq:tilted}
 D(A^\alpha)=D^{-1}C^{-1}D(D^{2\alpha-1}).
\end{equation}
In particular the equality with $D(D^{2\alpha})$ holds if and only if $C$ is a bounded isomorphism of $D(D^{2\alpha-1})$ onto itself. The forward and reverse inclusions are equivalent to preservation of this tilted space by $C^{-1}$ and $C$, respectively. No coefficient-band decay is assumed in these assertions.
\end{theorem}
\begin{proof}
\pstep{Step 1: the subcritical range} As in Theorem~\ref{thm:wiener}, $P_s\to C$ in norm as $s\to\infty$; the uniform inverse bound gives $C^{-1}$. The natural inverse $D^{-1}C^{-1}D^{-1}$ is injective and dense-range. The normalized formula gives the sectorial bound. Put $B_s=(I+T\Phi_s^2)^{-1}T$; the bounded inverse formula gives $\sup_s\|B_s\|<\infty$. Then
\[
 (I+sA)^{-1}=(I+sD^2)^{-1}-sD(I+sD^2)^{-1}B_sD(I+sD^2)^{-1}.
\]
In the negative fractional-power integral, the $(i,j)$ block of $D^{2\beta}A^{-\beta}-I$ is bounded by $\sup_s\|B_s\|$ times
\[
 K_\beta(r)=\frac{\sin(\pi\beta)}{\pi}r\int_0^\infty\frac{t^\beta}{(1+t)(r^2+t)}\,dt
 =r\frac{r^{2\beta}-1}{r^2-1},\qquad r=d_i/d_j.
\]
Here $K_\beta(1)=\beta$. The positive power formula for $A^\beta D^{-2\beta}-I$ gives the same bound by the integral $r\int_0^\infty t^{-\beta}/[(1+t)(1+r^2t)]\,dt$ with the same prefactor. Reversing the normalization gives the two right-sided comparisons with kernel $K_\beta(1/r)$. For $\beta<1/2$ both kernels have summable envelopes in $i-j$, since they decay at both ends. Each truncated integral is uniformly bounded by this envelope (the diagonal terms are bounded). On finite-support vectors, dominated convergence of the coordinate sums gives strong convergence; density extends it to all $X$. For the positive power, applying sectorial regularizers $(I+A/k)^{-1}$ to the truncated formula, then using closedness, identifies the resulting bounded comparison on the reference domain. The right-sided positive comparison is identified first on $D(A)$, then on $D(A^\beta)$ by the sectorial core. Thus all four maps are bounded, and the respective pairs are inverses by the power identities and density. In particular $Q_\beta=\overline{A^{-\beta}D^{2\beta}}$ is an isomorphism. Bounded adjoints give the claimed adjoint range without requiring a shrinking decomposition.

\pstep{Step 2: the supercritical range} For $\alpha>1/2$, put $\beta=1-\alpha$ and $t=2\alpha-1$. From $A^{-1}=D^{-1}C^{-1}D^{-1}=A^{-\alpha}Q_\beta D^{-2\beta}$, cancel the dense range of $D^{-2\beta}$ to obtain $A^{-\alpha}Q_\beta=D^{-1}C^{-1}D^{-t}$. Taking ranges gives \eqref{eq:tilted}; canceling $D^{-1}$ proves both one-sided tests. In this geometric model the complementary subcritical comparison needs no additional hypothesis.
\end{proof}

\begin{example}[A bandwidth-one coefficient]\label{ex:shift}
A bandwidth-one coefficient already shows why exponential coefficient-band summability alone cannot settle the supercritical case. Let $L$ be the forward shift and $C=I-hL$, $0<h<1$. Then $\|P_s^{-1}\|\le(1-h)^{-1}$, but $C^{-1}e_0=\sum h^ne_n$ is outside $D(D^{2\alpha-1})$ on $\ell^2$ if $h\sigma^{2\alpha-1}\ge1$. In fact the tilted shift is invertible exactly when $h\sigma^{2\alpha-1}<1$. This also explains why one cannot apply the ordinary inverse-closed Wiener lemma with an exponential weight. A weighted small-ball condition is sufficient, but weighted boundedness alone is not.
\end{example}

\subsection{An arithmetic obstruction on general unconditional decompositions}
Ordinary pencil stability on a general unconditional Schauder decomposition cannot replace the genuine sum in Theorem~\ref{thm:tilted}, even when the coefficient is diagonal in the energy grades. More strongly, recovery at the half-power need not propagate to smaller powers.
\begin{theorem}[An arithmetic obstruction]\label{thm:arithmetic}
For each positive integer $m$, there exist a reflexive UMD Banach lattice $X$ with a $1$-unconditional decomposition into finite-dimensional Hilbert grades, a positive dyadic diagonal $D$ and a bounded invertible $C$ commuting with $D$ such that $A=DCD$ is invertible sectorial of angle zero with compact inverse. The normalized pencils are uniformly invertible on every fixed sector $|\arg s|\le\pi-\vartheta$, $\vartheta>0$. Nevertheless, for $0<\alpha<1$,
\[
 D(A^\alpha)=D(D^{2\alpha})\quad\Longleftrightarrow\quad m\alpha\in\mathbb Z.
\]
At all other exponents neither domain inclusion holds. In particular $m=1$ disproves ordinary-stability recovery even for a constant modulation orbit, and $m=2$ gives a recovered half-domain but no other intermediate fractional domain.
\end{theorem}
\begin{proof}
\pstep{Step 1: the blocks and the space} Let $S_L$ be the forward nilpotent shift on $\mathbb C^L$ and
\[
 M(z)=\begin{pmatrix}1+16z^2&4z\\4z&1\end{pmatrix},\quad
 M(z)^{-1}=\begin{pmatrix}1&-4z\\-4z&1+16z^2\end{pmatrix}.
\]
Set $\rho_L=32L$, $C_L=M(\rho_L^{-1}S_L)^m$ on two copies of $\mathbb C^L$ and $W_L e_j=\rho_L^{j-(L-1)}e_j$ ($0\le j<L$) on each copy. Then $C_L\to I$ in Hilbert norm, its spectrum is $\{1\}$, $\|W_L\|\le1$, and $W_L C_L^{\pm1}W_L^{-1}=M(S_L)^{\pm m}$ are bounded uniformly by polynomiality. Repeat each block a finite number $N_L$ of times with $N_L^{1/r-1/2}\ge\rho_L^{L-1}$ for a fixed $1<r<2$. Enumerate all the repeated grades $E_n$ consecutively and take the completion of finite sequences for
\[
 \|x\|_X=\max\left(\left(\sum\|x_n\|_2^2\right)^{1/2},
                  \left(\sum\|W_nx_n\|_2^r\right)^{1/r}\right).
\]
This is a Banach lattice, isometrically a closed subspace of a finite direct sum of two reflexive UMD sums of Hilbert spaces. The coordinate grades are unconditional and each isolated grade has its Hilbert norm.

\pstep{Step 2: uniform invertibility of the pencils} Define $C$ blockwise, $D|_{E_n}=2^nI$. The two norm components give bounded $C^{\pm1}$. For $\tau=s4^n$, $P_s^{-1}$ on the grade is $(1+\tau)(I+\tau C_n)^{-1}$. At any fixed exterior sector its unweighted Hilbert norm is bounded uniformly: for large $L$ use $C_L\to I$, and for the finitely many small $L$ use the spectrum $\{1\}$. In the weighted norm, expansion around $I$ for sufficiently small $|\tau|$, and around $\tau M(S_L)^m$ for sufficiently large $|\tau|$, gives uniform bounds from the polynomial bounds for the coefficient and its inverse. The intervening grades number at most a constant depending on these two thresholds, since the $4^n$ are geometric. On these grades the weighted $\ell^r$ norm is controlled by their unweighted $\ell^2$ norm times the number of grades to the power $1/r-1/2$. Hence the inverse pencils assemble uniformly on $X$. The natural $A=C D^2$ is sectorial of angle zero by the normalized formula and has compact inverse by finite-dimensional grades and the vanishing diagonal tail.

\pstep{Step 3: the fractional comparison} On finite grade vectors the comparison $A^\alpha D^{-2\alpha}$ is $C_n^\alpha$. Its weighted conjugate is the Taylor germ $M(z)^{m\alpha}$ at zero evaluated at $S_L$; this follows from the holomorphic calculus of a finite nilpotent shift, or from the Taylor product rule at $M(0)=I$. For $m\alpha\in\mathbb Z$ both this and its inverse are fixed polynomials, hence assemble boundedly. Conversely put $\gamma=m\alpha\notin\mathbb Z$. At $z=it/4$, $0<t<2$, the eigenvalues of $M(z)$ are $e^{\pm i\theta}$, $\cos\theta=1-t^2/2$, and the analytic power germ satisfies
\[
 M(z)^\gamma=\cos(\gamma\theta)I+
 \frac{\sin(\gamma\theta)}{\sin\theta}(M(z)-\cos\theta I).
\]
As $t\uparrow2$ the off-diagonal entry is unbounded. Thus the Taylor radius is at most $1/2$ and its coefficients are unbounded. The same holds for $-\gamma$. Each coefficient of order $L-1$ occurs as a first-to-last shift entry at length $L$. Repeat the weighted unit input $W_L^{-1}e_0$ (in the corresponding copy) across all $N_L$ repetitions. Its $X$ norm is $N_L^{1/r}$ by the chosen repetition inequality; the output weighted norm is at least $N_L^{1/r}$ times the coefficient magnitude. The two comparison operators are therefore unbounded. Closed graph on the fractional domains proves the failures of inclusion. For the polynomial case the comparisons are inverse on finite grades, which form cores by the commuting truncations; closedness gives the asserted equality.
\end{proof}

This counterexample is an assembly obstruction, not a failure of the Wiener decay of off-diagonal energy bands. The coefficient has bandwidth zero. In the genuine sum the norm of a block diagonal map is the supremum of its grade norms; that principle does not hold on this unconditional decomposition. The example with $m=1$ even exhibits failure of simultaneous randomized inversion: at the grade-adapted parameter $s=4^{-n}$ the weighted top-left block of $2(I+M(S_L))^{-1}$ is $(I+4S_L^2)^{-1}$, with entries of magnitude $4^k$ at separation $2k$. Testing these separately sampled inverses on the repeated grade inputs gives an unbounded randomized ratio, because the signs do not affect the unconditional norm. This does not refute the genuine-sum theorem or a theorem with randomized stability.

\section{Further differential and interpolation obstructions}\label{sec:furtherappendix}
\subsection{What remains at the scalar endpoint $p=1$}\label{sec:endpoint}
The midpoint identity in Theorem~\ref{thm:midpoint} is an interior-$p$ statement. At $p=1$ even the scalar situation changes. A question raised in \cite{MOendpoint} asks whether $[L^1(\R),W^{2,1}(\R)]_{1/2}$ embeds into $L^\infty$. Curc\u{a}'s interpolation results \cite{Curca} concern a different endpoint couple in dimensions at least two. The following elementary argument treats the pointwise estimate on the line, without claiming a solution of the stronger derivative estimate.
\begin{proposition}[The endpoint $p=1$]\label{prop:endpoint}
For every complex Banach space $Y$,
\[
 [L^1(\R;Y),W^{2,1}(\R;Y)]_{1/2}\hookrightarrow C_0(\R;Y).
\]
For scalar functions the reverse Sobolev inclusion fails: $W^{1,1}(\R)\not\hookrightarrow [L^1,W^{2,1}]_{1/2}$. Both assertions hold periodically, with $C(\T;Y)$ replacing $C_0$. The forward derivative inclusion into $W^{1,1}$ is not decided by these assertions.
\end{proposition}
\begin{proof}
\pstep{Step 1: the pointwise bound} Take $\chi\in C_c^\infty(\R)$ equal to one near zero. For $0<\varepsilon\le1$, the analytic strip family
\[
 G_\varepsilon(z,x)=e^{(z-1/2)^2}\chi(x)(x^2+\varepsilon^2)^z
\]
has uniformly bounded norm in the Calder\'on strip space for $(L^\infty,W^{2,\infty})$. At the left boundary the power has modulus one; at the right boundary the two derivatives have terms $2z(x^2+\varepsilon^2)^{z-1}$ and $4z(z-1)x^2(x^2+\varepsilon^2)^{z-2}$, uniformly bounded by a polynomial in $|z|$. The cutoff terms have the same property, and the Gaussian absorbs the polynomial. Therefore $g_\varepsilon=\chi\sqrt{x^2+\varepsilon^2}$ has uniformly bounded complex midpoint norm. For fixed $\varepsilon>0$ and a Calder\'on strip selection $F$ for $f$, the scalar function
\[
 \Phi_\varepsilon(z)=\int_\R F(z,x)\partial_x^2G_\varepsilon(1-z,x)\,dx
\]
is bounded and continuous on the closed strip and holomorphic in its interior: $F$ is $L^1$-valued, and the second factor is smooth and compactly supported with analytic dependence on $z$. The Gaussian bounds it on the strip for fixed $\varepsilon$. On the left boundary use the $L^1$ norm of $F$ and the $W^{2,\infty}$ bound of $G_\varepsilon$; on the right integrate twice by parts and use $\|F''\|_1$ (spatial derivatives) and $\|G_\varepsilon\|_\infty$. Three-lines and the infimum over selections give, uniformly in $\varepsilon$, for smooth compactly supported $f$,
\[
 |\textstyle\int f g_\varepsilon''|\lesssim\|f\|_{[L^1,W^{2,1}]_{1/2}}.
\]
Since $g_\varepsilon''\to2\delta_0+2\chi'\operatorname{sgn}(x)+\chi''|x|$ in distributions, the continuous embedding into $L^1$ bounds the error and gives $|f(0)|\lesssim\|f\|_{[L^1,W^{2,1}]_{1/2}}$. Translation gives the supremum estimate. Scalarizing with $Y^*$ yields the same bound for finite tensors with a constant independent of $Y$. Density of smooth compactly supported finite tensors follows from regularity of the couple and density in $W^{2,1}(Y)$. Uniform limits give $C_0(Y)$.

\pstep{Step 2: failure of the reverse inclusion} Choose $\chi$ supported in $(-1/2,1/2)$ and consider instead
\[
 H_\varepsilon(z,x)=e^{(z-1/2)^2}\chi(x)x
 \frac{(x^2+\varepsilon^2)^{z-1/2}-1}{z-1/2}.
\]
The singularity in $z$ is removable. At the left boundary $|x|(x^2+\varepsilon^2)^{-1/2}\le1$. At the right boundary the two derivatives of $x(x^2+\varepsilon^2)^\alpha$, $\alpha=z-1/2$, have factors $x(x^2+\varepsilon^2)^{\alpha-1}$ and $x^3(x^2+\varepsilon^2)^{\alpha-2}$, bounded uniformly when $\operatorname{Re}\alpha=1/2$. Hence the strip norm is again uniformly bounded, and the midpoint is $h_\varepsilon(x)=\chi(x)x\log(x^2+\varepsilon^2)$. Let $f_\varepsilon=\rho_\varepsilon*\mathbf1_{(0,1)}$, with $\rho_\varepsilon$ a nonnegative smooth unit-mass mollifier supported in $(-\varepsilon,\varepsilon)$. Then $\|f_\varepsilon\|_{W^{1,1}}\le3$. The same three-lines argument with $H_\varepsilon$ in place of $G_\varepsilon$, followed by spatial integration by parts, gives
\[
 \|f_\varepsilon\|_{[L^1,W^{2,1}]_{1/2}}
 \gtrsim\left|\int f_\varepsilon'h_\varepsilon'\right|
 =2\log(1/\varepsilon)+O(1),
\]
because $h_\varepsilon'=2\log\varepsilon+O(1)$ on the first mollified jump and vanishes on the second. This disproves the reverse inclusion. The same localized cutoffs and mollified jumps on a circle prove the periodic assertions.
\end{proof}
This is a pointwise Sobolev conclusion which survives without Hilbertianity or UMD. It does not imply exact Sobolev derivative recovery. In particular, the scalar endpoint is not to be inserted into the equivalence of Theorem~\ref{thm:midpoint}.

\subsection{A limitation for infinite-dimensional systems}\label{sec:operatorvalued}
The fixed-coefficient theorem concerns a real scalar coefficient shared by every component. It is not a theorem for arbitrary multiplication operators on an infinite-dimensional Hilbert space of values. In fact, the abstract triangular obstruction in Proposition~\ref{prop:badkato} can be transported into a genuine local differential equation. This gives a particularly simple distinction from the classical finite-system Kato theorem.
\begin{proposition}[Operator-valued coefficients]\label{prop:operatorvalued}
For every $\varepsilon>0$ there are a separable Hilbert space $H_0$ and a periodic operator-norm continuous $B:\R\to\calL(H_0)$ such that $\sup_x\|B(x)-I\|<\min(\varepsilon,1/2)$, $\sigma(B(x))=\{1\}$, and the values $B(x)$ commute pairwise. The forms of
\[
 A_m=m^2I-\partial_x(B(x)\partial_x),\qquad m>0,
\]
are uniformly coercive on $H^1(\R;H_0)$. Their central parts on $L^2(\R;H_0)$ have bounded holomorphic calculus of angle zero, but neither half-domain inclusion between $D(A_m^{1/2})$ and $H^1(\R;H_0)$ holds.
\end{proposition}
\begin{proof}
\pstep{Step 1: the coefficient} Use the doubled Hilbert blocks and $T_N,D_N$ of Proposition~\ref{prop:badkato}. Put $U_N(x)=\operatorname{diag}(e^{i2^jx})_{j=1}^N$ and set
\[
 B_N(x)=\begin{pmatrix}I&\eta_N U_N(x)T_NU_N(x)^*\\0&I\end{pmatrix},\qquad
 B(x)=\bigoplus_{N\ge2}B_N(x),\qquad
 \eta_N=\frac{\eta_*}{\sqrt{\log(N+1)}}.
\]
Choose $\eta_*>0$ so small that $\pi\sup_N\eta_N<\min(\varepsilon,1/2)$. The finite-block coefficients are periodic and norm-continuous; the tails have supremum norm tending to zero, so the full coefficient is norm-continuous. The product of any two strictly upper triangular parts is zero. Thus $B(x)$ has the stated spectrum, commutation and accretivity properties.

\pstep{Step 2: reduction to Fourier blocks} After conjugation by $\operatorname{diag}(U_N,U_N)$ on one block and Fourier transformation in $x$, put $P=D_N+\xi I$, $Q=(m^2I+P^2)^{1/2}$. The part becomes the direct integral of
\[
 \begin{pmatrix}Q^2&\eta_NPT_NP\\0&Q^2\end{pmatrix}.
\]
This follows directly on smooth functions from the derivative of $U_N$ and then from equality of the closed forms. The energy norm is the norm of $\operatorname{diag}(Q,Q)$ on the same Fourier block. The principal square root has diagonal $Q,Q$ and off-diagonal $R$ with entries
\[
 (RQ^{-1})_{ij}=\eta_N\frac{(2^i+\xi)(2^j+\xi)}{(q_i+q_j)q_j}\,(T_N)_{ij},\qquad q_i=\sqrt{m^2+(2^i+\xi)^2}.
\]
For $|\xi|\le1/4$ the normalized matrix differs from $\eta_N((i-j)^{-1}\mathbf1_{i>j})$ by $O_m(\eta_N)$ in norm. Indeed the logistic weights $q_i/(q_i+q_j)$ differ from the triangular indicator by $C_m2^{-|i-j|}$ off the diagonal, and each factor $(2^i+\xi)/q_i$ differs from one by $O_m(4^{-i})$. The first errors have a summable band envelope. For the latter errors, use the Hilbert--Schmidt bound for matrices with entries bounded by $C_m(4^{-i}+4^{-j})/|i-j|$ off the diagonal. Testing on the constant vector in the triangular matrix gives norm at least $c\log N-O(1)$, so the comparison grows like $\eta_N\log N$. These bounds are uniform on the fixed interval of Fourier parameters. The relative square-root matrix and its inverse have off-diagonal entries $RQ^{-1}$ and $-RQ^{-1}$, respectively, so neither comparison can be uniformly bounded in $N$. Closed graph excludes both inclusions. The scalar contour estimate from Proposition~\ref{prop:badkato} works on each Fourier block with $P$ replacing $D_N$; the factor $|2^i+\xi|^2$ is no larger than $q_i^2$. This gives uniform angle-zero calculus estimates, which pass through the direct integral and direct sum.
\end{proof}
In this example the obstruction is not lack of weak elliptic invertibility, nor even noncommutation of the spatial coefficient values. It is the interaction between distinct energy frequencies. It explains why a Banach-valued differential Kato theorem must retain its coefficient hypotheses. Interface conditions and coefficient moduli are treated in the supplementary notes; the example is not a counterexample for real scalar coefficients.

\section{Universal interpolation-derivation rigidity}\label{sec:generic-derivation}
A positive self-adjoint generating operator gives more than a fractional-domain scale: its logarithm differentiates that scale linearly. For a general Banach couple the derivative of a controlled analytic strip selection can be nonlinear modulo the midpoint space. This gives an independent intrinsic obstruction to a prescribed domain having a bounded-imaginary-power realizer. For stability results concerning the differential process of complex interpolation, see \cite{CCFG}. The following two-endpoint rigidity theorem is independent of the projection obstruction of Section~\ref{sec:realize}.

\subsection{The statement and its scope}
Throughout this section $X$ and $V$ are independently given infinite-dimensional complex Banach spaces. For an injective dense map $J:V\to X$, equip $V_J=JV$ with the transported norm.
\paragraph{Jet sections.} Let $Z_{\theta,J}=[X,V_J]_\theta$. The jet space is the quotient of the Calder\'on strip space by the functions with value and derivative zero at $\theta$; its elements are $(F(\theta),F'(\theta))$. Define $k_\theta(J)$ to be the infimum of the norms of bounded linear sections of the value map from this space onto $Z_{\theta,J}$, with infimum $+\infty$ if there is no section. A section has the form $x\mapsto(x,\Gamma x)$ with $\Gamma:Z_{\theta,J}\to X$ linear. Finiteness is exactly triviality of the interpolation derivation. Indeed, for a conformal map of the strip onto the unit disk vanishing at $\theta$, its derivative has modulus
\[
 c_\theta=\frac{\pi}{2\sin(\pi\theta)}.
\]
Multiplication and division by this function show that the jet norm of $(0,y)$ is $\|y\|_{Z_{\theta,J}}/c_\theta$. Comparing a section with controlled strip selections gives the asserted equivalence with a linear representative modulo a bounded $Z_{\theta,J}$-valued error. The strip-to-disk map also gives the derivative estimate $\|H'(\theta)\|\le c_\theta\sup\|H\|$ for any bounded Banach-valued holomorphic $H$ (by scalar testing and Schwarz's lemma).

\begin{theorem}[Derivation rigidity]\label{thm:generic-derivation}
Let $X,V$ be separable infinite-dimensional complex Banach spaces. The following are equivalent: both are Hilbertian; every nuclear injective dense embedding $J:V\to X$ has trivial derivation at every interior interpolation parameter; every such $J$ has trivial derivation at some interior parameter (allowed to depend on $J$).
If either endpoint is non-Hilbertian, a residual subset of $\mathcal N(V,X)$ consists of injective dense-range maps $J$ for which $k_\theta(J)=+\infty$ simultaneously for every $0<\theta<1$. The topology is the nuclear norm. For $V=X$ this closes the universal derivation-only converse without any basis, FDD, approximation, reflexivity, type or cotype assumption.
\end{theorem}

For both endpoints Hilbertian the positive generating operator supplies a linear representative of the derivation. If either endpoint is non-Hilbertian, the theorem supplies nuclear dense embeddings with nonsplitting even at every interior parameter. For example it applies with $V=X=\ell^4$, although the particular weighted embedding in Section~\ref{sec:realize} has a splitting. Thus universal splitting is not a consequence of UMD and must be distinguished from the property of one specific couple. In this section, ``residual'' refers to a Baire-category statement in nuclear norm, not a probabilistic assertion.

\subsection{Proof: finite contact geometry and transfer}
\paragraph{Finite contact geometry.} Let $G$ be finite-dimensional complex normed, with distance $d=d_{\rm BM}(G,\ell_2^{\dim G})$ from Hilbert space. Choose an optimal Hilbert norm $|\cdot|$ and numbers $m,M>0$ with $m|x|\le\|x\|_G\le M|x|$, $M/m=d$. Write $G^\dagger$ for the conjugate-dual norm on the same vectors. We use equality of two contact covariance matrices, derived from optimality below.
Optimality is attained by compactness of positive matrices with bounded condition number after a scalar normalization. Write $\mathcal U=\{u:|u|=1,\ \|u\|_G=M\}$ and $\mathcal V=\{v:|v|=1,\ \|v\|_G=m\}$. At a contact $x$ with $a=\|x\|_G$, the conjugate-dual norm of $x$ equals $a^{-1}$. For the minimal contact use the inequality $\|y\|_G\ge m|y|$ and equality at $x$. For the maximal contact choose a norming functional of $G$ at $x$ and use $\|y\|_G\le M|y|$: the representing Euclidean vector must be $Mx$ by equality in Cauchy--Schwarz.

The convex hulls of $uu^*$, $u\in\mathcal U$, and $vv^*$, $v\in\mathcal V$, intersect. Indeed, for Hermitian $B$ the right derivative of the log distortion under the perturbation $x\mapsto e^{tB}x$ is
\[
 \max_{u\in\mathcal U}\langle Bu,u\rangle-\min_{v\in\mathcal V}\langle Bv,v\rangle.
\]
This follows by differentiating the two compact maxima $\sup_{\|f\|_{G^\dagger}\le1}|e^{tB}f|$ and $\sup_{\|x\|_G\le1}|e^{-tB}x|$, using the preceding contact duality. For a compact family of differentiable functions with uniform first-order expansion the right derivative of the maximum is the maximum derivative over its active maximizers, as follows by taking convergent subsequences of maximizing points. Separation of the two compact convex hulls would give a strictly negative derivative, contradicting optimality. Thus for probability weights
\begin{equation}\label{eq:contact-covariance}
 \sum_i\alpha_i u_i u_i^*=\sum_j\beta_j v_j v_j^*=Q.
\end{equation}
This is the complex Hermitian version of the distance-ellipsoid contact condition of Ader (see \cite{GrundbacherKobos}); the proof above only uses necessary optimality.

\begin{lemma}[Contact transfer]\label{lem:generic-contact-transfer}
Let $J_n:V\to X$ be injective dense embeddings converging in operator norm to a finite-rank map $J_*$. Put $E=J_*V$. Let $G\subset E$ have a Euclidean norm, and let two finite families of Euclidean unit vectors $u_i,v_j\in G$ have probability weights $\alpha_i,\beta_j$ with equal covariance operators, as in \eqref{eq:contact-covariance}. Fix a projection $P_G:E\to G$. For every vector $x$ in the two families suppose there are $A_x,B_x>0$ and $f_x\in X^*$ such that
\begin{align*}
 &\|x\|_X\le A_x,\qquad \inf_{J_*y=x}\|y\|_V\le B_x,\\
 &f_x|_E=\langle P_G(\cdot),x\rangle,\quad
 \|f_x\|\le C_0/A_x,\qquad \|J_*^*f_x\|\le C_1/B_x,
\end{align*}
where $C_0,C_1>0$ are common to the families and the Hermitian pairing is linear in its first variable. Set
\[
 D=\left|\sum_i\alpha_i\log(A_{u_i}/B_{u_i})-
             \sum_j\beta_j\log(A_{v_j}/B_{v_j})\right|.
\]
For every $0<\sigma<1/2$ and every sequence $\theta_n\in[\sigma,1-\sigma]$,
\begin{equation}\label{eq:generic-contact-transfer}
 \boxed{\displaystyle
 \liminf_n\frac{\pi C_0^{1-\theta_n}C_1^{\theta_n}}{\sin(\pi\theta_n)}
                      k_{\theta_n}(J_n)\ \ge D.}
\end{equation}
In particular, no projection constant of $G$ in $X$ appears in the limiting bound.
\end{lemma}
\begin{proof}
\pstep{Step 1: interpolation norms of the contacts} It suffices to consider a subsequence on which $k_n=k_{\theta_n}(J_n)$ stays bounded and on which the liminf is approached. Choose sections with norms at most $k_n+1/n$, with derivative representatives $\Gamma_n$. Put $\delta_n=\|J_n-J_*\|$ and fix a linear lift $R:G\to V$ with $J_*R=I_G$; no uniform bound on $R$ is required. For $x$ in either family, put $x_n=J_nRx$. For any fixed $\varepsilon>0$ choose $y_x$ with $J_*y_x=x$ and $\|y_x\|\le(1+\varepsilon)B_x$. The elementary interpolation inequality gives
\[
 \|x_n-J_ny_x\|_{Z_{\theta_n,J_n}}\le
       \delta_n^{1-\theta_n}\|Rx-y_x\|,
 \quad
 \|J_ny_x\|_{Z_{\theta_n,J_n}}\le
       (A_x+\delta_n\|y_x\|)^{1-\theta_n}\|y_x\|^{\theta_n}.
\]
Letting first $n\to\infty$ and then $\varepsilon\downarrow0$, we have, uniformly over the finitely many contacts,
\[
 \|x_n\|_{Z_{\theta_n,J_n}}\le(1+o(1))A_x^{1-\theta_n}B_x^{\theta_n}.
\]
Thus the potentially expensive linear lift is used only to preserve linearity; inexpensive individual lifts control the interpolation values.

\pstep{Step 2: the slope of the derivation at each contact} Choose strip functions $F_{n,x}$ with jets $(x_n,\Gamma_n x_n)$ and norm at most $(k_n+2/n)\|x_n\|_{Z_{\theta_n,J_n}}$. Set $C_{1,n}=C_1+\delta_n\max_x B_x\|f_x\|$ and apply the conformal derivative estimate to
\[
 H_{n,x}(z)=(A_x/C_0)^{1-z}(B_x/C_{1,n})^z f_x(F_{n,x}(z)).
\]
Its strip supremum is at most $\|F_{n,x}\|$ by three-lines. Since $f_x(x_n)\to1$, differentiation gives
\begin{equation}\label{eq:generic-slope}
 \left|f_x(\Gamma_n x_n)-\log(A_x/B_x)-\log(C_{1,n}/C_0)\right|
 \le c_{\theta_n} C_0^{1-\theta_n}C_1^{\theta_n}k_n+o(1).
\end{equation}
All errors here tend to zero uniformly on the given compact parameter interval along the chosen sequence.

\pstep{Step 3: confinement of the jets} For any strip function $F$ of the $n$-th couple, the quotient $q_E:X\to X/E$ satisfies boundary bounds $\|q_EF\|\le\|F\|$ at zero and $\|q_EF\|\le\delta_n\|F\|$ at one. For $\delta_n>0$, apply three-lines to $\delta_n^{-z}q_EF(z)$ and differentiate:
\begin{equation}\label{eq:generic-jet-confinement}
 \|q_EF'(\theta)\|
 \le \delta_n^\theta\bigl(|\log\delta_n|+c_\theta\bigr)\|F\|.
\end{equation}
The zero-error case follows by three-lines directly. The strip norm of a section applied to $J_nR x$ is bounded by a constant times $\|x\|_2$, uniformly in $n$ on the bounded-$k_n$ subsequence, because $J_nR$ has uniformly bounded maps into both endpoints. Hence \eqref{eq:generic-jet-confinement} gives $\|q_E\Gamma_nJ_nR:G\to X/E\|\to0$.

\pstep{Step 4: cancellation by the contact covariance} The finite-rank map
\[
 \mathcal D=\sum_i\alpha_i u_i\otimes f_{u_i}-\sum_j\beta_j v_j\otimes f_{v_j}:X\to G
\]
vanishes on $E$ by the covariance identity, so $\mathcal D=\widetilde{\mathcal D}q_E$. Therefore the difference of the two weighted linear pairings in \eqref{eq:generic-slope} is exactly $\operatorname{tr}_G(\widetilde{\mathcal D}q_E\Gamma_nJ_nR)=o(1)$. The common additive constant $\log(C_{1,n}/C_0)$ cancels as well. Taking the difference of the weighted scalar slopes and using \eqref{eq:generic-slope} proves \eqref{eq:generic-contact-transfer}. No projection of $X$ onto $E$ or bounded linear quotient selection enters the estimate.
\end{proof}

\begin{proof}[Proof of Theorem~\ref{thm:generic-derivation}]
\pstep{Step 1: non-Hilbertian $X$} Given a finite-rank map $J_0:V\to X$, let $E_0=J_0V$, choose a projection $P_{\rm out}$ onto $E_0$ and a projection $P_{\rm in}$ with kernel $\ker J_0$. Put $X_0=\ker P_{\rm out}$ and $V_0=\ker J_0$. The finite-codimensional space $X_0$ is non-Hilbertian; thus it has finite-dimensional subspaces $G$ with arbitrarily large Euclidean Banach--Mazur distance $d$ (otherwise compactness of uniformly comparable inner products on finite-dimensional subspaces would give a Hilbert renorming). Give $G$ an optimal Hilbert norm and take the two contact measures of \eqref{eq:contact-covariance}.

By complex Dvoretzky on $V_0^*$ (see \cite{MilmanSchechtman}), choose a Euclidean quotient $Q:V_0\to G$ with $\|Q\|\le1$ in that Hilbert norm and quotient norm at most twice the Hilbert norm. To see this explicitly, take a subspace of $V_0^*$ of dimension $\dim G$ and Euclidean distortion at most two, and use its evaluation quotient. Evaluation onto the dual of a finite-dimensional subspace is surjective, and its quotient norm is the dual norm by Hahn--Banach (equivalently its adjoint is the isometric inclusion). This needs no complemented Euclidean subspace of $V_0$ and no uniformly bounded linear right inverse. For $\varepsilon>0$ put
\[
 J_*=J_0+\varepsilon Q(I-P_{\rm in}),\qquad J_*V=E_0\oplus G.
\]
The perturbation is finite rank and can be made arbitrarily small in nuclear norm.

For each Euclidean unit contact $x\in G$, let $a_x=\|x\|_X$. The Euclidean functional at this contact has norm $1/a_x$ on $G$, by the contact argument preceding \eqref{eq:contact-covariance}. Extend it to $X_0$ by Hahn--Banach and compose with $I-P_{\rm out}$. Then it annihilates $E_0$ and agrees with the required pairing on $G$. Apply Lemma~\ref{lem:generic-contact-transfer} with
\[
 A_x=a_x,\quad B_x=2/\varepsilon,\qquad
 C_0=\|I-P_{\rm out}\|,\quad C_1=2\|I-P_{\rm in}\|.
\]
The input quotient gives the preimage bound; $J_*^*f_x=\varepsilon (I-P_{\rm in})^*Q^*(f_x|_G)$ gives the adjoint bound. The constants $C_0,C_1$ depend only on the initial finite-rank map and the chosen projections, and are fixed before choosing $G$ or $\varepsilon$. The contact difference in the lemma is $D=\log d$, since the scalar $\varepsilon/2$ cancels.

\pstep{Step 2: Hilbertian $X$ and non-Hilbertian $V$} Choose an equivalent Hilbert norm on $X$. Equivalent endpoint norms preserve nuclear-norm topology and triviality of the derived extension. The finite-codimensional $V_0$ above is non-Hilbertian and so is $V_0^*$. Choose a finite-dimensional subspace $F\subset V_0^*$ with arbitrarily large Euclidean distortion; the evaluation quotient onto $D_0=F^*$ has exactly its dual norm. Identify the optimal Euclidean norm on $D_0$ isometrically with a subspace $G\subset E_0^\perp$, and use this quotient in the same perturbation $J_*$. Now the range norm is Euclidean and the energy quotient has the distorted norm $a_x=\|x\|_{D_0}$. On its contacts take $A_x=1$, $B_x=a_x/\varepsilon$, $C_0=1$, $C_1=\|I-P_{\rm in}\|$, with Euclidean functionals annihilating $E_0$. The contact duality supplies the adjoint bound, and the difference is again $D=\log d$, with $d=d_{\rm BM}(D_0,\ell_2^{\dim D_0})=d_{\rm BM}(F,\ell_2^{\dim F})$. In either case the constants in the transfer bound are independent of the arbitrarily large distortion.

\pstep{Step 3: the splitting embeddings are meagre} For positive integers $k$ and $l\ge3$, consider the class of injective dense nuclear maps with $k_\theta(J)\le k$ for some $\theta\in[1/l,1-1/l]$. Its closure has empty interior in $\mathcal N(V,X)$: in any open ball choose a finite-rank $J_0$, fix the projections above, then choose $d$ with $\log d>\pi k\max(C_0,C_1)/\sin(\pi/l)$ and finally take $\varepsilon$ so small that $J_*$ is still in the ball. If $J_*$ were in that closure, there would be a sequence of embeddings converging in nuclear and hence operator norm with the stated bounded section constants at the stated parameters. This contradicts \eqref{eq:generic-contact-transfer}. Thus the class with splitting at any interior parameter is meagre, by a countable union. This step needs no assertion that the splitting constant is continuous at infinite-rank embeddings.

\pstep{Step 4: injectivity and dense range} The injective dense maps contain a residual class. The open-dense argument in Theorem~\ref{thm:universal} applies verbatim with a countable dense family in $X$ and a countable total family in $V^*$. In the dense-range test use a rank-one perturbation from the kernel of a finite-rank approximation; in the adjoint-range test use a new output vector outside its range. Nuclear operators form a Banach space, being the quotient of the projective tensor product by the closed kernel of its operator map, and finite-rank maps are nuclear-norm dense. Baire category now gives the claimed simultaneous nonsplitting, including existence of such embeddings.

\pstep{Step 5: Hilbertian endpoints} If both endpoints are Hilbertian, use equivalent Hilbert norms and $B=(JJ^*)^{-1/2}$, the positive self-adjoint full-domain realizer of $JV$. The strip selection $e^{(z-\theta)^2}B^{\theta-z}x$ on $D(B^\theta)=[X,JV]_\theta$ has derivative $-(\log B)x$ and uniformly controlled strip norm, so the derivation splits. This proves all equivalences.
\end{proof}

\section*{Acknowledgment and disclosure}
Gemini 4 was used for building and locating counter examples, pointing out to needed arguments already published (existing literature), in general iterature exposition (especially finding published counter examples, special cases, constructions etc.), grammar checking and latex formatting.


\begin{thebibliography}{99}
\fontsize{9.5}{11.2}\selectfont
\setlength{\itemsep}{0pt}
\setlength{\parsep}{0pt}
\bibitem{AchacheOuhabaz} M. Achache and E. M. Ouhabaz, Lions' maximal regularity problem with $H^{1/2}$-regularity in time, \emph{J. Differential Equations} 266 (2019), 3654--3678. \href{https://doi.org/10.1016/j.jde.2018.09.015}{DOI: 10.1016/j.jde.2018.09.015}.
\bibitem{Amann} H. Amann, \emph{Linear and Quasilinear Parabolic Problems. Vol. I: Abstract Linear Theory}, Birkh\"auser, 1995. \href{https://doi.org/10.1007/978-3-0348-9221-6}{DOI: 10.1007/978-3-0348-9221-6}.
\bibitem{ADF} W. Arendt, D. Dier and S. Fackler, J. L. Lions' problem on maximal regularity, \emph{Arch. Math. (Basel)} 109 (2017), 59--72. \href{https://doi.org/10.1007/s00013-017-1031-6}{DOI: 10.1007/s00013-017-1031-6}.
\bibitem{AuscherEgert} P. Auscher and M. Egert, On non-autonomous maximal regularity for elliptic operators in divergence form, \emph{Arch. Math. (Basel)} 107 (2016), 271--284. \href{https://doi.org/10.1007/s00013-016-0934-y}{DOI: 10.1007/s00013-016-0934-y}.
\bibitem{AHLMT} P. Auscher, S. Hofmann, M. Lacey, A. McIntosh and P. Tchamitchian, The solution of the Kato square root problem for second order elliptic operators on $\R^n$, \emph{Ann. of Math.} 156 (2002), 633--654. \href{https://doi.org/10.2307/3597201}{DOI: 10.2307/3597201}.
\bibitem{BMV} S. Bechtel, C. Mooney and M. Veraar, Counterexamples to maximal regularity for operators in divergence form, \emph{Arch. Math. (Basel)} 123 (2024), 199--209. \href{https://doi.org/10.1007/s00013-024-02014-9}{DOI: 10.1007/s00013-024-02014-9}.
\bibitem{BL} J. Bergh and J. L\"ofstr\"om, \emph{Interpolation Spaces. An Introduction}, Springer, 1976.
\bibitem{BP} S. Bochner and R. S. Phillips, Absolutely convergent Fourier expansions for non-commutative normed rings, \emph{Ann. of Math.} 43 (1942), 409--418.
\bibitem{Bourgain} J. Bourgain, Some remarks on Banach spaces in which martingale difference sequences are unconditional, \emph{Ark. Mat.} 21 (1983), 163--168. \href{https://doi.org/10.1007/BF02384306}{DOI: 10.1007/BF02384306}.
\bibitem{Burkholder} D. L. Burkholder, A geometric condition that implies the existence of certain singular integrals of Banach-space-valued functions, in \emph{Conference on Harmonic Analysis in Honor of Antoni Zygmund}, Wadsworth, 1983, 270--286.
\bibitem{Calderon} A. P. Calder\'on, Intermediate spaces and interpolation, the complex method, \emph{Studia Math.} 24 (1964), 113--190. \href{https://doi.org/10.4064/sm-24-2-113-190}{DOI: 10.4064/sm-24-2-113-190}.
\bibitem{CarlStephani} B. Carl and I. Stephani, \emph{Entropy, Compactness and the Approximation of Operators}, Cambridge University Press, 1990.
\bibitem{CCFG} J. M. F. Castillo, W. H. G. Corr\^ea, V. Ferenczi and M. Gonz\'alez, On the stability of the differential process generated by complex interpolation, \emph{J. Inst. Math. Jussieu} 21 (2022), 303--334. \href{https://doi.org/10.1017/S1474748020000080}{DOI: 10.1017/S1474748020000080}.
\bibitem{CL} T. Coulhon and D. Lamberton, R\'egularit\'e $L^p$ pour les \'equations d'\'evolution, \emph{S\'eminaire d'Analyse Fonctionnelle 1984/85}, Publ. Math. Univ. Paris VII 26 (1987), 155--165.
\bibitem{Curca} E. Curc\u{a}, On the interpolation of the spaces $W^{l,1}(\R^d)$ and $W^{r,\infty}(\R^d)$, \emph{Rev. Mat. Iberoam.} 40 (2024), 931--986. \href{https://doi.org/10.4171/RMI/1447}{DOI: 10.4171/RMI/1447}.
\bibitem{DongLi} H. Dong and Z. Li, On one-space dimensional parabolic equations with measurable coefficients: Sobolev estimates and the Alexandrov maximum principle, preprint (2026), \href{https://arxiv.org/abs/2609.25568}{arXiv:2609.25568}.
\bibitem{DV} G. Dore and A. Venni, On the closedness of the sum of two closed operators, \emph{Math. Z.} 196 (1987), 189--201.
\bibitem{Fackler} S. Fackler, J.-L. Lions' problem concerning maximal regularity of equations governed by non-autonomous forms, \emph{Ann. Inst. H. Poincar\'e Anal. Non Lin\'eaire} 34 (2017), 699--709. \href{https://doi.org/10.1016/j.anihpc.2016.05.001}{DOI: 10.1016/j.anihpc.2016.05.001}.
\bibitem{Figiel} T. Figiel, Singular integral operators: a martingale approach, in \emph{Geometry of Banach Spaces}, LMS Lecture Note Ser. 158, Cambridge Univ. Press, 1991, 95--110. \href{https://doi.org/10.1017/CBO9780511662317.010}{DOI: 10.1017/CBO9780511662317.010}.
\bibitem{GallaratiVeraar} C. Gallarati and M. Veraar, Maximal regularity for non-autonomous equations with measurable dependence on time, \emph{Potential Anal.} 46 (2017), 527--567. \href{https://doi.org/10.1007/s11118-016-9593-7}{DOI: 10.1007/s11118-016-9593-7}.
\bibitem{GMS} S. Geiss, S. Montgomery-Smith and E. Saksman, On singular integral and martingale transforms, \emph{Trans. Amer. Math. Soc.} 362 (2010), 553--575.
\bibitem{GrundbacherKobos} F. Grundbacher and T. Kobos, On certain extremal Banach--Mazur distances and Ader's characterization of distance ellipsoids, \emph{Mathematika} 72 (2026), e70062. \href{https://doi.org/10.1112/mtk.70062}{DOI: 10.1112/mtk.70062}.
\bibitem{GD} S. Guerre-Delabri\`ere, Some remarks on complex powers of $(-\Delta)$ and UMD spaces, \emph{Illinois J. Math.} 35 (1991), 401--407. \href{https://doi.org/10.1215/ijm/1255987786}{DOI: 10.1215/ijm/1255987786}.
\bibitem{Haase} M. Haase, \emph{The Functional Calculus for Sectorial Operators}, Birkh\"auser, 2006.
\bibitem{HaaseReal} M. Haase, A functional calculus description of real interpolation spaces for sectorial operators, \emph{Studia Math.} 171 (2005), 177--195. \href{https://doi.org/10.4064/sm171-2-4}{DOI: 10.4064/sm171-2-4}.
\bibitem{HMP} T. Hyt\"onen, A. McIntosh and P. Portal, Kato's square root problem in Banach spaces, \emph{J. Funct. Anal.} 254 (2008), 675--726. \href{https://doi.org/10.1016/j.jfa.2007.10.006}{DOI: 10.1016/j.jfa.2007.10.006}.
\bibitem{HM} T. Hyt\"onen and J. Merikoski, Vector-valued local approximation spaces, \emph{J. Fourier Anal. Appl.} 25 (2019), 299--320. \href{https://doi.org/10.1007/s00041-018-9598-2}{DOI: 10.1007/s00041-018-9598-2}.
\bibitem{HNVW} T. Hyt\"onen, J. van Neerven, M. Veraar and L. Weis, \emph{Analysis in Banach Spaces. Vol. I: Martingales and Littlewood--Paley Theory}, Springer, 2016; Vol. II, 2017.
\bibitem{KaltonCSP} N. J. Kalton, The complemented subspace problem revisited, \emph{Studia Math.} 188 (2008), 223--257.
\bibitem{KaltonLancien} N. J. Kalton and G. Lancien, A solution to the problem of $L^p$-maximal regularity, \emph{Math. Z.} 235 (2000), 559--568. \href{https://doi.org/10.1007/PL00004816}{DOI: 10.1007/PL00004816}.
\bibitem{Kato} T. Kato, Fractional powers of dissipative operators, \emph{J. Math. Soc. Japan} 13 (1961), 246--274; II, 14 (1962), 242--248. \href{https://doi.org/10.2969/jmsj/01330246}{Part I}; \href{https://doi.org/10.2969/jmsj/01420242}{Part II}.
\bibitem{KatoEvolution} T. Kato, Abstract evolution equations of parabolic type in Banach and Hilbert spaces, \emph{Nagoya Math. J.} 19 (1961), 93--125. \href{https://doi.org/10.1017/S0027763000002415}{DOI: 10.1017/S0027763000002415}.
\bibitem{Krein60} S. G. Krein, On interpolation theorem in operator theory, \emph{Dokl. Akad. Nauk SSSR} 130 (1960), 491--494; On the concept of a normal scale of spaces, ibid. 132 (1960), 510--513 (Russian). \href{https://www.mathnet.ru/eng/dan39556}{MathNet: dan39556}; \href{https://www.mathnet.ru/rus/dan23589}{dan23589}.
\bibitem{Krylov16} N. V. Krylov, On parabolic equations in one space dimension, \emph{Comm. Partial Differential Equations} 41 (2016), 644--664; \href{https://arxiv.org/abs/1505.02330}{arXiv:1505.02330}.
\bibitem{Kwapien} S. Kwapie\'n, Isomorphic characterizations of inner product spaces by orthogonal series with vector valued coefficients, \emph{Studia Math.} 44 (1972), 583--595. \href{https://doi.org/10.4064/sm-44-6-583-595}{DOI: 10.4064/sm-44-6-583-595}.
\bibitem{LaxMilgram} P. D. Lax and A. N. Milgram, Parabolic equations, in \emph{Contributions to the Theory of Partial Differential Equations}, Annals of Mathematics Studies 33, Princeton University Press, 1954, 167--190.
\bibitem{LMV} N. Lindemulder, M. Meyries and M. Veraar, Complex interpolation with Dirichlet boundary conditions on the half line, \emph{Math. Nachr.} 291 (2018), 2435--2456. \href{https://doi.org/10.1002/mana.201700204}{DOI: 10.1002/mana.201700204}.
\bibitem{LT} J. Lindenstrauss and L. Tzafriri, On the complemented subspaces problem, \emph{Israel J. Math.} 9 (1971), 263--269.
\bibitem{Lions59} J.-L. Lions, Th\'eor\`emes de trace et d'interpolation (I), \emph{Ann. Scuola Norm. Sup. Pisa Cl. Sci.} (3) 13 (1959), 389--403. \href{https://www.numdam.org/item/ASNSP_1959_3_13_4_389_0/}{Numdam}.
\bibitem{LionsBourbaki} J.-L. Lions, Sur les th\'eor\`emes d'interpolation, \emph{S\'eminaire Bourbaki}, exp. 196 (February 1960), 391--403. \href{https://www.numdam.org/item/SB_1958-1960__5__391_0/}{Numdam}.
\bibitem{Lions61} J.-L. Lions, \emph{\'Equations diff\'erentielles op\'erationnelles et probl\`emes aux limites}, Grundlehren der mathematischen Wissenschaften 111, Springer, 1961. \href{https://doi.org/10.1007/978-3-662-25839-2}{DOI: 10.1007/978-3-662-25839-2}.
\bibitem{Lions} J.-L. Lions, Espaces d'interpolation et domaines de puissances fractionnaires d'op\'erateurs, \emph{J. Math. Soc. Japan} 14 (1962), 233--241. \href{https://doi.org/10.2969/jmsj/01420233}{DOI: 10.2969/jmsj/01420233}.
\bibitem{LionsMagenes} J.-L. Lions and E. Magenes, \emph{Non-Homogeneous Boundary Value Problems and Applications, Vol. I}, Springer, 1972. \href{https://doi.org/10.1007/978-3-642-65161-8}{DOI: 10.1007/978-3-642-65161-8}.
\bibitem{LionsPeetre} J.-L. Lions and J. Peetre, Sur une classe d'espaces d'interpolation, \emph{Publ. Math. IH\'ES} 19 (1964), 5--68. \href{https://doi.org/10.1007/BF02684796}{DOI: 10.1007/BF02684796}.
\bibitem{MTX} T. Mart\'inez, J. L. Torrea and Q. Xu, Vector-valued Littlewood--Paley--Stein theory for semigroups, \emph{Adv. Math.} 203 (2006), 430--475. \href{https://doi.org/10.1016/j.aim.2005.04.010}{DOI: 10.1016/j.aim.2005.04.010}.
\bibitem{MOendpoint} MathOverflow, question 469464 (April 2024), \href{https://mathoverflow.net/questions/469464/}{endpoint interpolation question}.
\bibitem{McIntosh72} A. McIntosh, On the comparability of $A^{1/2}$ and $A^{*1/2}$, \emph{Proc. Amer. Math. Soc.} 32 (1972), 430--434. \href{https://doi.org/10.1090/S0002-9939-1972-0290169-7}{DOI: 10.1090/S0002-9939-1972-0290169-7}.
\bibitem{MilmanSchechtman} V. D. Milman and G. Schechtman, \emph{Asymptotic Theory of Finite-Dimensional Normed Spaces}, Lecture Notes in Mathematics 1200, Springer, 1986.
\bibitem{Niebel} L. Niebel, Lions' maximal regularity problem for divergence-form differential operators: failure at the $1/2$-H\"older endpoint, preprint (2026), \href{https://arxiv.org/abs/2608.11194}{arXiv:2608.11194}.
\bibitem{Pisier} G. Pisier, Martingales with values in uniformly convex spaces, \emph{Israel J. Math.} 20 (1975), 326--350.
\bibitem{Qiu} Y. Qiu, On the UMD constants for a class of iterated $L_p(L_q)$ spaces, \emph{J. Funct. Anal.} 263 (2012), 2409--2429. \href{https://doi.org/10.1016/j.jfa.2012.07.008}{DOI: 10.1016/j.jfa.2012.07.008}.
\bibitem{Xu} Q. Xu, Littlewood--Paley theory for functions with values in uniformly convex spaces, \emph{J. Reine Angew. Math.} 504 (1998), 195--226. \href{https://doi.org/10.1515/crll.1998.107}{DOI: 10.1515/crll.1998.107}.
\end{thebibliography}
\end{document}